\documentclass[a4paper,11pt,reqno]{amsart}
\usepackage[utf8]{inputenc}
\usepackage{mathtools}
\usepackage{amssymb}
\usepackage{amsfonts}
\usepackage{amsthm}
\usepackage{bbm}
\usepackage{fullpage}
\usepackage{xcolor}
\usepackage{hyperref}
\usepackage{stmaryrd}
\usepackage{enumitem}
\usepackage{accents}
\usepackage[normalem]{ulem}
\mathtoolsset{showonlyrefs}
\newcommand{\N}{\mathbb N}
\newcommand{\Z}{\mathbb Z}

\newcommand{\eps}{\varepsilon}
\renewcommand{\P}{\mathbb P}
\newcommand{\E}{\mathbb E}
\newcommand{\1}{\mathbbm 1}

\newcommand{\ind}{\mathbbm 1}

\newcommand{\collHit}[1]{\mathrm{Coll}_{#1}}
\newcommand{\collMiss}[1]{\collHit{#1}^{c}}
\newcommand{\collFew}{\mathrm{Coll}_{\le\frac12}}
\newcommand{\collMany}{\mathrm{Coll}_{>\frac12}}
\newcommand{\collMisset}[1]{\overline{\mathrm{Coll}}_{#1}}

\numberwithin{equation}{section}

\newtheorem{theorem}{Theorem}[section]
\newtheorem{lemma}[theorem]{Lemma}
\newtheorem{proposition}[theorem]{Proposition}
\newtheorem{corollary}[theorem]{Corollary}
\newtheorem*{conjecture}{Conjecture}

\newtheorem{remark}[theorem]{Remark}

\theoremstyle{definition}

\newcommand{\dd}{\text{d}}

\newcommand{\p}{{p^*}}
\newcommand{\f}{\mathfrak{f}}

\newcommand{\esssup}{\operatorname{ess\,sup}}

\renewcommand{\tilde}{\widetilde}

\newcommand{\bbB}{{\ensuremath{\mathbb B}} }

\newcommand{\bbE}{{\ensuremath{\mathbb E}} }

\newcommand{\bbN}{{\ensuremath{\mathbb N}} }

\newcommand{\bbP}{{\ensuremath{\mathbb P}} }

\newcommand{\bbR}{{\ensuremath{\mathbb R}} }

\newcommand{\bbZ}{{\ensuremath{\mathbb Z}} }

\renewcommand{\epsilon}{\varepsilon}

\newcommand{\gep}{\varepsilon}       

\newcommand{\gG}{\Gamma}

\newcommand{\go}{\omega}

\newcommand{\gl}{\lambda}

\newcommand{\cG}{{\ensuremath{\mathcal G}} }

\newcommand{\cA}{{\ensuremath{\mathcal A}} }
\newcommand{\cB}{{\ensuremath{\mathcal B}} }
\newcommand{\cF}{{\ensuremath{\mathcal F}} }

\newcommand{\cH}{{\ensuremath{\mathcal H}} }

\newcommand{\cN}{{\ensuremath{\mathcal N}} }

\newcommand{\cT}{{\ensuremath{\mathcal T}} }

\newcommand{\cZ}{{\ensuremath{\mathcal Z}} }
\newcommand{\cI}{{\ensuremath{\mathcal I}} }
\newcommand{\cK}{{\ensuremath{\mathcal K}} }
\newcommand{\cM}{{\ensuremath{\mathcal M}} }

\newcommand{\bP}{{\ensuremath{\mathbf P}} }

\newcommand{\bE}{{\ensuremath{\mathbf E}} }

\newcommand{\lint}{\llbracket}
\newcommand{\rint}{\rrbracket}

\newcommand{\suptwo}[2]{\sup_{\substack{#1 \\ #2}}} 
\newcommand{\inftwo}[2]{\inf_{\substack{#1 \\ #2}}} 

\definecolor{darkred}{rgb}{0.7,0.1,0.1}
\definecolor{orange}{rgb}{1,0.5,0}
\renewcommand{\hat}{\widehat}

\newcommand{\tf}{\textsc{f}}
\newcommand{\tg}{\textsc{g}}

\newcommand{\Var}{\text{Var}}

\title{The Near-Critical behavior for directed polymers in dimensions $d\ge 3$}

\author{Stefan Junk}
\address{Gakushuin University, 1-5-1 Mejiro, Toshima-ku, Tokyo 171-8588 Japan}
\email{sjunk@math.gakushuin.ac.jp}
\author{Hubert Lacoin}

\address{IMPA, Estrada Dona Castorina 110,
Rio de Janeiro RJ-22460-320- Brasil \newline
Università Roma Tre,
Largo San Murialdo 1, 00146 Roma - Italia}
\email{lacoin@impa.br}

\colorlet{red}{black}

\begin{document}

\maketitle

\begin{abstract}
	For the directed polymer model in dimensions $d\geq 3$, we establish bounds on the free energy near criticality: as $u\downarrow 0$,$$\exp\left(-\frac{C|\log u|^3}{u}\right)\leq |f(\beta_c+u)|\leq\exp\left(-\frac{c}{(u|\log u|)^{1/3}}\right),$$ where for the lower bound we  assume Gaussian disorder. These bounds are used to give upper and lower bounds for the rate at which $\beta_n$ should converge to $\beta_c$ for an eventual intermediate disorder regime to appear.

We also determine the growth exponents of critical and near-critical partition function moments. In the subcritical weak disorder regime, i.e.\ when $\beta<\beta_c$, the critical $L^p$ moment, $p=\p(\beta)$, grows as $n^{\alpha(p)}$ with an explicit exponent $\alpha$. The associated Lyapunov exponent has critical exponent $\frac{1}{\alpha(p)}$ as the moment parameter approaches $\p(\beta)$ from above. For Gaussian disorder, the same exponent governs variation of the inverse temperature $\beta$. These estimates hold up to multiplicative constants except at $\beta_{1+4/d}$, where a logarithmic gap remains. At $\beta_c$, we obtain subpolynomial upper bounds and a lower bound of order $\frac{\log n}{\log\log n}$ on the critical moments, together with corresponding bounds on the Lyapunov exponent.
As a technical tool, we prove strict monotonicity  and estimates for the modulus of continuity of $\beta\mapsto p^*(\beta)$.

\end{abstract}

\tableofcontents

\section{Introduction}

\subsection{Brief motivation}

We study the directed polymer model, which is a statistical mechanics model for random paths influenced by space-time disorder. A detailed definition is given below, but a central feature is that in spatial dimensions $d\geq 3$ it undergoes a phase transition from a diffusive (delocalized) high-temperature phase to a localized low-temperature phase as the disorder intensity $\beta$ (the inverse temperature) crosses a critical threshold $\beta_c$. Recent results have shown that the phase transition is sharp -- in the sense that the renormalized partition function of the model either converges to a positive limit or decays exponentially -- and that the diffusive behavior persists at the critical point.
These results provide both technical tools and motivation to
understand better how localization emerges when $\beta$ moves slightly beyond the critical value $\beta_c$.

\smallskip Since the localization properties of the polymer are quantified by the free energy $\f(\beta)$ -- as exemplified by \cite[Lemma~7.1]{CH02}  and \cite[Theorem~C]{L25b} -- a natural approach is to look at the behavior of $|\f(\beta_c+u)|$ when $u\downarrow 0$. In this work, we establish upper and lower bounds of the form $\exp\left(- u^{-\gamma+o(1)}\right)$ with $\gamma=1$ in the lower bound (under the assumption that the environment is Gaussian) and $\gamma=1/3$ for the upper bound.
The upper bound significantly improves the previously best known result ($|\f(\beta_c+u)|$ is smaller than any power of $u$ \cite[Theorem 2.1]{L25b}). The lower bound is the first of its kind. The techniques we develop to obtain these results bring new insight about the emergence of the localized phase.

\medskip

We complete this picture by a thorough study of the Lyapunov moment exponents $\tf(p,\beta)$ defined as the exponential rate of divergence  of $\bbE[(W^{\beta}_n)^p]$. More precisely, it is known that there exists a critical curve $(p,\beta_p)_{p\in [1+\frac{2}{d},\infty)}$ which separates the two regimes $\tf(p,\beta)=0$ and $\tf(p,\beta)>0$.
We show that the critical exponent encountered when crossing the critical curve varies with the value of $p$ and explodes when $p$ reaches $1+\frac{2}{d}$ (which corresponds to $\beta=\beta_c$). Intuitively, the mechanism that makes $\E[(W_n^{\beta_p})^q]$ diverge for $q>p$ is similar to the emergence of localized behavior beyond $\beta_c$. Studying the Lyapunov exponent thus allows us to develop tools in the interior of the weak disorder phase (which is technically easier) before attacking the critical regime using a similar strategy.

\medskip

Finally let us mention that our results brings us somewhat closer to identifying an intermediate regime which interpolates between the weak disorder phase $\beta\in [0,\beta_c]$ and strong disorder phase $\beta>\beta_c$, although significant work remains to be done towards that aim.
Such a regime should be obtained by tuning the disorder intensity $\beta_n$ -- which is allowed to depend on the system size $n$ -- in such a way that the field of shifted partition functions $(\theta_x W^{\beta_n}_n)_{x\in \bbZ^d}$ has as nondegenerate scaling limit. {\color{red}In principle, we can choose an abstract definition}, such as 
	\begin{align}\label{abstractdef}
		\beta_n=\sup\left\{\beta\colon  \E\left[\bigg( \sum_{|x|_{\infty}\le \sqrt{n}}  \frac{\theta_x W_n^\beta}{(2\sqrt{n}+1)^d}\bigg)^{1/2}\right]\geq \frac 12 \right\}.
	\end{align}
{\color{red}The motivation for taking an} average over $x$ is dictated by the fact that when $d=2$, the partition function starting from a single point converges to zero in the intermediate disorder regime see \cite{CSZ17,CSZ23} and we might expect a similar behavior when $d\ge 3$. However, to be useful in applications we need to define $\beta_n$ concretely, prove convergence of $(\theta_x W^{\beta_n}_n)_{x\in \bbZ^d}$ under diffusive {\color{red}averaging} and provide evidence for the sharpness of that definition.

\medskip

Heuristically \eqref{abstractdef} should correspond to tuning $\beta_n$ in such a way that $|\f(\beta_n)|\asymp n^{-1}$. In other words, the correlation length of the system -- on which disorder effects start to appear -- should be  given by $|\f(\beta)|^{-1}$.
This has been rigorously verified in dimensions $1$  and $2$ where the convergence of the polymer model to a nontrivial scaling limit has been established in \cite{AKQ14} and \cite{CSZ23}.
This requires in particular to be able to identify -- at least on the heuristic level -- the asymptotic of  $|\f(\beta_c+u)|$
up to constant order.

\subsection{The model}

We consider the standard model of Directed Polymer in a Random Environment (DPRE). Let $(X_n)_{n\ge 0}$ be a nearest neighbor simple random walk on $\bbZ^d$ starting from the origin, $P(X_0=0)=1$, and let $P$ denote its law, such that $(X_n)_{n\ge 0}$ has i.i.d.\ increments with distribution $P(X_1=x)=\frac{1}{2d}\ind_{|x|=1}$.
Moreover, let $\go:=(\go_{n,x})_{n\ge 0,x\in \bbZ^d}$ be a collection of i.i.d.\ random variables with distribution $\bbP$. We assume that $\go_{n,x}$ possesses finite exponential moments of all orders,
\begin{equation}\label{allmoments}
 \forall \beta\in \bbR, \quad \gl(\beta):=\log \bbE\left[ e^{\beta \go_{1,0}}\right]<\infty,
\end{equation}
and (to simplify some calculations) that
\begin{align}\label{normalized}
	\bbE[\go_{1,0}]=0\quad\text{ and }\quad\bbE\left[ (\go_{1,0})^2\right]=1.
\end{align}
For a fixed realization of $\go$ and given a parameter $\beta\ge 0$, the directed polymer of length $n$ in the environment $\go$ at inverse temperature $\beta$ is a random path in the set of random walk trajectories whose law $P_n^{\beta,\omega}$ is absolutely continuous w.r.t.\ $P$ with density
\begin{equation}
 \frac{\dd P^{\beta,\go}_{n}}{\dd P}:= \frac{1}{W^{\beta}_n} e^{\beta H^{\go}_n(X)-n\gl(\beta)} \quad \text{ with } \quad W^{\beta}_n:=  E \left[ e^{\beta H^{\go}_n(X)-n\gl(\beta)}\right] = E \left[ e^{ \sum_{j=1}^n (\beta \go_{j,X_j}-\gl(\beta))}\right],
\end{equation}
where $H^{\go}_n(X):= \sum_{j=1}^n \go_{j,X_j}$. The term $-n\gl(\beta)$ in the exponential does not affect the definition, but is convenient since it entails that
 $\bbE[ W^{\beta}_n]=1$.


 \subsection{The phase transition}
Much information about the asymptotic behavior (as $n\to \infty$) of the walk $(X_j)^n_{j=0}$ under $P^{\beta,\go}_n$ can be obtained by investigating the limiting behavior of the partition function $W^{\beta}_n$. For this purpose, two important quantities are the \textit{free energy}
\begin{equation}
 \f(\beta):=\lim_{n\to \infty}  \frac{1}{n} \bbE\left[ \log W^{\beta}_n\right]=\lim_{n\to \infty}  \frac{1}{n} \log  W^{\beta}_n,
\end{equation}
and the \textit{infinite volume} partition function
\begin{equation}
W^{\beta}_{\infty}=\lim_{n\to \infty} W^{\beta}_{n}.
\end{equation}
The convergence of $W^{\beta}_n$ follows from the fact that $(W^{\beta}_n)_{n\ge0}$ is a martingale (see \cite{B89}) with respect to the filtration $\cF_n=\sigma(\omega_{t,x}\colon t\leq n)$.
The existence and continuity of $\f(\beta)$ were established in \cite{CH02,CSY03}. Jensen's inequality implies that $\f(\beta)\le 0$ and it was further shown in \cite{CY06} that $\f$ is nonincreasing in $\beta$. This implies in particular that there exists $\beta_c=\beta_c(d)\in [0,\infty]$ such that
\begin{equation}
\f(\beta)=0  \quad \Leftrightarrow  \quad \beta \in [0,\beta_c].
\end{equation}
We have $\beta_c>0$ if and only if $d\ge 3$ \cite{B89,CV06,L10}. For generic environments  we have $\beta_c<\infty$ (a sufficient condition to have $\beta_c<\infty$ is that the environment is unbounded above or that $\bbP(\go_{1,0}=\esssup(\go_{1,0}))< \frac 1{2d}$, see \cite[Corollary 2.1]{Com17}).
It is immediate to check that $\f(\beta)<0$ implies that $W^{\beta}_\infty=0$. It has been conjectured \cite{CY06} and recently proved \cite{JL_ORB,JL_ASENS} that the converse is true, more precisely we have
\begin{equation}
	\forall \beta\in [0,\beta_c], \quad   W^{\beta}_{\infty} >0, \quad  \bbP\text{-almost surely}.
\end{equation}
When $d=1$ and $d=2$, the behavior of $\f(\beta)$ when $\beta \downarrow \beta_c=0$ is rather well understood. When $d=1$, it has been established in \cite{N19} that $\f(\beta)= -\frac{\beta^4}{6}(1+o(1))$ as $\beta\downarrow 0$, while when $d=2$ it has been shown \cite{BCT25, BN26} that the free energy is much smoother, namely
\begin{equation}\label{2dregu}
	|\f(\beta)|\asymp \exp\left(- \frac{\pi}{\sigma^2(\beta)}\right) \quad \text{ where } \quad  \sigma^2(\beta):= e^{\gl(2\beta)-2\gl(\beta)}-1=\beta^2(1+o(1)).
\end{equation}
When $d\ge 3$, on the other hand, the study of the regularity of the phase transition started much more recently in \cite{L25} where it was proved that the phase transition is smooth in the sense that
\begin{equation}\label{smooth}
\lim_{\beta \downarrow \beta_c }\frac{\log |\f(\beta)|}{\log(\beta-\beta_c)}=\infty.
\end{equation}
One of the main achievements of the present study is to provide a much more precise description of the critical behavior of $\f(\beta)$ for $d\ge 3$.
Our proof relies on recent developments concerning directed polymer for $d\ge 3$. In particular a series of works including
\cite{J20, J22,J_JEMS,JL_ASENS, JL_CIMP} allowed to identify the tail distribution of the infinite volume partition function at infinity,
\begin{equation}
	\bbP\left( W^{\beta_c}_\infty\ge u\right)\asymp u^{-1-\frac{2}{d}}\qquad\text{ as }u\to\infty.
\end{equation}
The present paper allows us to understand how the phase transition at $\beta_c$ is related to the explosion of moments $\E[(W_n^\beta)^p]$ as $\beta$ crosses $\beta_c$, for $p\in(1,1+\frac 2d)$.

\medskip While some of the results presented below are also valid in the case where $\beta_c=\infty$
(for instance Theorems \ref{criticalmomentheo}, \ref{pandq} and \ref{critinbeta} hold when $\beta_p<\infty$) we prefer to assume, for the ease of exposition, that in the remainder of the paper, $\go$ is such that
\begin{align}
	\beta_c<\infty.
\end{align}

\subsection{$L^p$-Lyapunov exponents and the associated critical curve}

We introduce now an analogue of the free energy that describes the exponential growth of the $L^p$-moments of the partition function by setting, for $p\in [1,\infty)$ and $\beta\in [0,\infty)$,
\begin{equation}
 \tf(p,\beta):= \lim_{n\to \infty} \frac{1}{n} \log \bbE\left[ (W^\beta_n)^p \right].
\end{equation}
The existence of this limit follows from subadditivity of the sequence $\log \bbE[ (W^\beta_n)^p ]$ (we refer to \cite[Proposition 2.1]{J22} for a detailed proof).
Moreover, $(p,\beta)\mapsto \tf(p,\beta)+p \gl(\beta)$ is nonnegative and convex in each of the variables $\beta$ and $p$, hence $\tf(p,\beta)$ is continuous in $\beta$ and $p$ (see Lemma~\ref{lyapunov_convex} in Appendix~\ref{appendix_lyapunov}). Note that these properties, together with $\tf(p,0)=0$, imply that $\tf(p,\beta)$ is nondecreasing in $p$. Moreover, it can be proved using soft arguments that $\tf(p,\beta)$ is also nondecreasing in $\beta$ (see Lemma~\ref{monoconvex}), thus there exists a critical curve which separates the regions $\{ (p,\beta) \colon \tf(p,\beta)>0 \}$ and $\{ (p,\beta) \colon \tf(p,\beta)=0 \}$. For the separating curve, we set
\begin{equation}\label{lesupremi}
	p^*(\beta):=\sup\left\{ p \colon \sup_{n\ge 1}\bbE\left[ (W^{\beta}_n)^{p} \right]<\infty \right\}= \sup \left\{ p \colon \tf(p,\beta)\ = \ 0 \right\}.
 \end{equation}
 The fact that the two suprema coincide has been established in \cite[Corollary 2.11]{JL_CIMP}. We have $p^*(\beta)=1$ for $\beta>\beta_c$ (since in that case $W^{\beta}_n$ is a martingale but does not converge in $L^1$).
It was proved in \cite[Corollary 2.8]{JL_CIMP} and \cite[Corollary 2.5]{JL_ORB}  that  $p^*(\beta_c)= 1+\frac{2}{d}$ and that $p^*(\beta)\ge 1+\frac{2}{d}$ for $\beta\leq \beta_c$.
 In preparation for the analysis of the phase transition for the Lyapunov exponent and at $\beta_c$, we present a couple of important properties of the critical curve $(p^*(\beta),\beta)_{\beta\in(0,\beta_c]}$ which imply in particular that it does not have any jumps nor horizontal portions.
 \begin{proposition}\label{strimono}
The function $\beta \mapsto p^*(\beta)$ is strictly decreasing and continuous on $(0,\beta_c]$. It induces a bijection from $(0,\beta_c]$ to $[1+\frac{2}{d},\infty)$.
Furthermore, it is Lipschitz continuous on any compact subset of $(0,\beta_c)$ and at $\beta_c$ the left H\"older continuity exponent is at least $\frac 13$.
 \end{proposition}
A more precise statement  of known properties together with references is given in Section~\ref{basic_p}. Versions of Proposition \ref{strimono} have been established in \cite{J22,J_JEMS,JL_ORB}, with technical restrictions on the distribution of $\go$ and/or on the range considered for $\beta$ (see for instance \cite[Corollary 1.5]{J_JEMS}). One benefit of the previous result is that it allows us to parametrize the weak disorder phase by either $\beta\in(0,\beta_c]$ or by the critical exponent $p\in[1+\frac 2d,\infty)$ by introducing the inverse of $\beta\mapsto p^*(\beta)$. More precisely, for $p\ge  1+\frac{2}{d}$, let
\begin{equation}\label{defofbetap}
	\beta_p:= \sup\left\{ \beta  \colon \sup_{n\ge 1}\bbE\left[ (W^{\beta}_n)^{p} \right]<\infty \right\}=\sup \left\{ \beta \colon \tf(p,\beta)\ =\ 0 \right\}.
  \end{equation}
  By Proposition~\ref{strimono}, we have $\p(\beta_p)=p$ for all $p\in[1+\frac{2}{d},\infty)$ and $\beta_{\p(\beta)}=\beta$ for all $\beta\in(0,\beta_c]$.
Note that the definition \eqref{defofbetap} can also be extended to $p\in (1,1+\frac{2}{d})$ and that $\beta_p=\beta_c$ in this range.

\medskip
 
To illustrate the connection between $\tf(p,\beta)$ and the free energy, let us mention that when $d=1$ or $d=2$, we have
$\tf(2,\beta)\asymp |\f(\beta)|$ in the $\beta \downarrow 0$ limit. This asymptotic equivalence was established in \cite[Theorem 1.3]{AY15} for $d=1$ and \cite{BN26}, but the connection between the free energy and the second moment dates back to earlier work, see for instance  \cite[Sections 5--7]{L10}. When $d=3$, such a connection is lost because $\tf(2,\cdot)$ and $\f(\cdot)$ have difference critical points ($\beta_c>\beta_2$ is established in \cite{BT10,BS10,BS11}).
However, since $\tf(p,\cdot)$ and $\f(\cdot)$ share the same critical point for $p\in (1,1+\frac{2}{d})$, we may expect that for such exponents
\begin{equation}\label{equivaliss}
\tf(p,\beta_c+u)\stackrel{u\downarrow 0}{\asymp} |\f(\beta_c+u)|.
\end{equation}
While we are not able to prove \eqref{equivaliss}, we use rougher comparisons (see Proposition \ref{comparisionprim}) to deduce free energy bounds from the study of the Lyapunov exponent.



\section{Results}\label{results}

\subsection{Results about moment growth of the partition function}

It has been established in \cite[Corollary 2.14]{JL_CIMP} that for $\beta\in (0,\beta_c]$, we have 
\begin{equation}\label{japrouve}
 \lim_{n\to \infty}\bbE\left[(W^\beta _{n})^{{p^{*}(\beta)}}\right]=\infty \quad \text{ and } \quad \limsup_{n\to \infty}\frac{1}{n}\bbE\left[(W^\beta_n)^{p^{*}(\beta)}\right]<\infty,
\end{equation}
leading to the conjecture that $\bbE[(W^\beta _{n})^{{p^{*}(\beta)}}]$ diverges like a power of $n$. 
More precisely (see \cite[Conjecture 2.15 and display (2.19)]{JL_CIMP} for $\beta\in (0,\beta_c)$ there should exist an exponent $\chi(\beta)>0$ such that asymptotically when $n\to \infty$ and $u\downarrow 0$ we have
\begin{itemize}
 \item [(a)] $\bbE[(W^\beta _{n})^{{p^{*}(\beta)}}]=n^{\chi(\beta)+o(1)}$,
 \item [(b)]  $\tf(p^*(\beta),\beta+u)= u^{\frac{1}{\chi(\beta)}+o(1)}$.
\end{itemize}
The conjecture also extends to $\beta=\beta_c$ but with  $\chi(\beta_c)=0$ (where $(b)$ predicts that $\tf(1+\frac 2d,\beta_c+u)$ decays faster than every power of $u$).
For $\beta<\beta_c$, we prove both $(a)$ and $(b)$ and when $\beta\notin \{ \beta_c, \beta_{1+\frac{4}{d}}\}$ we identify the critical behavior of both $\bbE[(W^\beta _{n})^{{p^{*}(\beta)}}]$ and $\tf(p^*(\beta),\beta+u)$ up to multiplicative constants. For $(b)$, one of the bounds is restricted to Gaussian disorder and when $\beta= \beta_{1+\frac 4 d}$ the two bounds we obtain differ by  a $\log$ factor.
In the  case $\beta=\beta_c$, while we cannot identify the exact critical behavior, we obtain quantitative bounds which indicate a much smoother transition.

\subsubsection*{Growth of critical $L^p$-moments}
Let us start with part (a) of the previous discussion. For a more convenient presentation, we fix $p$ rather than $\beta$ and, for $p\ge 1+\frac{2}{d}$ and $\beta\in (0,\beta_c]$, we define, with some abuse of notation
\begin{equation}\label{defkappa}
\kappa(p):=\frac{d}{2}(p-1)-1    \quad \text{ and } \quad  \kappa(\beta):=\frac{d}{2}(\p(\beta)-1)-1.
\end{equation}
In view of Proposition~\ref{strimono}, the model is uniquely defined by specifying either $\beta$ or the critical moment exponent $p$, so the meaning of $\kappa$ will be clear from context.

\begin{theorem}\label{criticalmomentheo}
Given $p>1+\frac{2}{d}$, there exist constants $C_p,c_p>0$ such that for all $n\ge 1$
\begin{equation}\label{kot}
 c_p n^{\kappa(p)\wedge 1} (\log n+1)^{-\ind_{\{\kappa(p)=1\}}}\le \bbE\left[ (W^{\beta_p}_n)^{p} \right] \le C_p n^{\kappa(p)\wedge 1}.
\end{equation}

\end{theorem}

\begin{remark}\label{rem1}
	Together with Theorem~\ref{critinbeta} below, this result shows that the critical exponent $\chi$ from the previous discussion is given by $\chi(\beta)=\kappa(\beta)\wedge 1$.
When $\kappa=1$ (that is $p=1+\frac{4}{d}$) we expect the lower bound in \eqref{kot} to be sharp. When $\kappa(p)\ge 1$, the upper bound corresponds to the upper bound in \eqref{japrouve} and is proved in \cite[Corollary 2.14]{JL_CIMP}   (it can also be obtained by applying  Proposition~\ref{soumulti} below with $N=1$).
\end{remark}

At $\beta_c$, the situation is more delicate and we obtain the following.

\begin{theorem}\label{criticriti}
 For any $d\ge 3$, there exist constants $C,c>0$ such that for all $n\ge 3$

 \begin{equation}\label{criticriti_display}
	 \frac{c \log n}{ \log \log n}\le  \bbE\left[  (W^{\beta_c}_n)^{1+\frac{2}{d}}\right] \le e^{C(\log\log  n)^2}.
 \end{equation}
 Moreover there exist infinitely many $n$ such that 
 \begin{equation}\label{infmany}
   \bbE\left[  (W^{\beta_c}_n)^{1+\frac{2}{d}}\right]\le C \log n.
 \end{equation}
\end{theorem}

We conjecture that the bound \eqref{infmany} is valid for all $n$  and that the $\log\log n$-factor in the lower bound of \eqref{criticriti_display} is unnecessary.

\subsubsection*{Growth of $L^p$-moments above the critical curve}
Let us now turn to the growth of the Lyapunov exponents near $(\beta,\p(\beta))_{\beta\in(0,\beta_c]}$, including part (b) from the discussion above.

\begin{theorem}\label{pandq}
There exist constants $C_p,c_p>0$  such that the following holds: if $\kappa\in (0,\infty)\setminus\{1\}$, then for every $q\in (p,p+ 1)$
\begin{equation}\label{klcw}
c_p (q-p)^{\frac{1}{\kappa(p)\wedge 1}}\le \tf(q,\beta_p) \le C_p (q-p)^{\frac{1}{\kappa(p)\wedge 1}} .
  \end{equation}
  If $\kappa(p)=1$, then for every $q\in (p,p+ 1/e)$ 
  \begin{equation}\label{klcw2}
c_1\frac{(q-p)}{|\log (q-p)|} \le \tf(q,\beta_p)\le  C_1 (q-p).
  \end{equation}
\end{theorem}
\begin{remark}\label{rem2}
Note that when $\kappa(p)\ge 1$, the upper bounds in \eqref{klcw}--\eqref{klcw2} are an immediate consequence of the convexity of $q\mapsto \tf(q,\beta_p)$.
\end{remark}

Similar to before, our upper and lower bounds at $\beta_c$ do not match but still provide rather precise information. Set $p_c:=\p(\beta_c)=1+\frac{2}{d}$.

\begin{theorem}\label{pandqcrit}

There exist $c,C>0$ such that, for all $q\in(p_c,p_c+\frac{1}{e})$,
\begin{equation}
 e^{-\frac{C|\log (q-p_c)|}{q-p_c
 }} \le \tf(q,\beta_c) \le  \exp\left( - e^{ c \sqrt{|\log(q-p_c)|}} \right).
  \end{equation}
  Additionally, there exists a sequence of $q$ approaching $p_c$ along which 
  \begin{equation}
   \tf(q,\beta_c)\le  e^{-\frac{c}{q-p_c
 }}. 
  \end{equation}

\end{theorem}

The results above provide bounds for $\tf(p,\beta)$ as $p\downarrow\p(\beta)$. In addition, we also obtain similar bounds for the growth of $\tf(p,\beta)$ as $\beta\downarrow\beta_p$.
In the following two theorems, the lower bounds are only valid for Gaussian environment, which is emphasized by placing $(G)$ above the inequalities.

\begin{theorem}\label{critinbeta}
If $\kappa(p)\in (0,\infty)\setminus\{1\}$ there exist constants $C_p,c_p>0$ such that for every $\beta\in (\beta_p,\beta_p+1)$
  \begin{equation}
  c (\beta-\beta_p)^{\frac{1}{1\wedge \kappa(p)}}\stackrel{(G)}{\le} \tf(p,\beta) \le  C  (\beta-\beta_p)^{\frac{1}{1\wedge \kappa(p)}}.
 \end{equation}
  When $\kappa(p)=1$ we have for every $\beta\in (\beta_p,\beta_p+\frac{1}{e})$
  \begin{equation}
c \frac{(\beta-\beta_p)}{|\log (\beta-\beta_p)|} \stackrel{(G)}{\le}  \tf(p,\beta)\le  C (\beta-\beta_p).
  \end{equation}
\end{theorem}

\begin{remark}\label{rem0}
In the special case $p=2$ ($\kappa(p)=d/2-1$), the proof of Theorems~\ref{criticalmomentheo} and \ref{critinbeta} is a simple exercise. In that case $\bbE[ (W^{\beta}_n)^2]=E^{\otimes 2}[e^{(\gl(2\beta)-2\gl(\beta))L_n(X^{(1)},X^{(2)})} ] $ where $L_n(X^{(1)},X^{(2)})= \sum_{j=1}^n\ind\{ X^{(1)}_j= X^{(2)}_j\}$ is the overlap between two independent random walk trajectories. The sharp asymptotic of this second moment can thus  be computed using the method exposed in \cite[Chapter 2]{GiacBook}. In particular for $d=4$ (in which case $\kappa(2)=1$) there exists $c_4,c'_4>0$ such that
\begin{equation}
\bbE\left[ (W^{\beta_2}_n)^2\right]\stackrel{n\to \infty}{\sim} c_4 \frac{n}{\log n}   \quad      \text{ and } \quad
 \tf(2,\beta)\stackrel{\beta\downarrow \beta_2}{\sim} c'_4 \frac{\beta-\beta_2}{|\log(\beta-\beta_2)|},
\end{equation}
confirming the conjectured sharpness of the lower bounds in Theorems~\ref{criticalmomentheo} and \ref{critinbeta}.
Note that while integer moments of higher order also have an expression in terms of replica-overlap, we would not know how to derive Theorem~\ref{criticalmomentheo} and \ref{critinbeta} for $p\in [3,\infty)\cap \bbN$.
\end{remark}

\subsection{Behavior of the free energy near $\beta_c$}

We are finally ready to present our main result concerning the free energy.
\begin{theorem}\label{thm_free}
 If $d\ge 3$ then there exist constants $C,c>0$ such that for every $u\in (0,1/e)$
 \begin{equation}
	\exp\left(-\frac{ C|\log u|^3 }{u}\right) \stackrel{(G)}{\le} |\f(\beta_c+u)| \le    \exp\left(-c(u|\log u|)^{-{1/3}} \right).
 \end{equation}
 If $p\in (1,1+\frac{2}{d})$ there exist $C_p,c_p>0$ such that
 \begin{equation}\label{lyapcrit}
	 \exp\left(-\frac{C|\log u|^{3} }{u}\right) \stackrel{(G)}{\le} \left|\tf\left(p,\beta_c+u\right)\right| \le   \exp\left(-c(u|\log u|)^{-{1/3}} \right).
 \end{equation}
\end{theorem}
Of course, the natural conjecture is that $|\f(\beta_{c}+u)|\asymp e^{-u^{-\gamma+o(1)}}$ for some $\gamma\in[\frac 13,1]$. At present, we do not have a conjecture what the value of $\gamma$ should be (we can give plausible arguments for either $\gamma=1$ or $\gamma=\frac 13$ and therefore refrain from making a guess).

{\color{red}
\smallskip In particular, we note that the upper bound on $\cK^{(p)}_{\beta_c}$ appearing in Proposition~\ref{lemak} may be close to sharp in the range of $p$ considered, as suggested by the heuristic at the beginning of Section~\ref{ptopmoment}. Thus an improvement to the upper bound in Section~\ref{free_upper} may come from improving Proposition~\ref{lemak} or by applying some sort of truncation to improve the bound from Proposition~\ref{comparisionprim}.}

	\medskip Let us also mention the interesting fact that the two exponents $1$ and $\frac 13$ appearing in the lower and upper bounds for the free energy $\f(\beta)$ for $\beta\downarrow \beta_c$ are the same as those we obtained for the regularity of the moment exponent $\p(\beta)$ as $\beta\uparrow \beta_c$. More precisely, using  \eqref{non_trivial_slope} and Proposition~\ref{neufcat}, 
	\begin{align*}
		\frac 1{C}u\stackrel{(G)}{\le}	\p(\beta_c-u)-\p(\beta_c)\leq Cu^{1/3}|\log u|^{4/3}\qquad\text{ for all }u>0\text{ sufficiently small}.
	\end{align*}
We guess that the two exponents are in fact the same. Let us formulate the content of the above discussion as a conjecture.
\begin{conjecture}
The following limits exist and coincide
\begin{align*}
	\lim_{u\to0}\frac{\log(\p(\beta_c-u)-\p(\beta_c))}{\log u}=\lim_{u\to 0}\frac{\log \left|\log |\f(\beta_c+u)|\right|}{|\log u|}=\lim_{u\to 0}\frac{\log \left|\log |\tf(p,\beta_c+u)|\right|}{|\log u|}
\end{align*}
\end{conjecture}

For any fixed $n$ we have $\lim_{\beta\downarrow\beta_c} W^{\beta}_n= W^{\beta_c}_{n}$, and a natural question is how one has to scale $\beta_n=\beta_c+u_n$ with $u_n\downarrow 0$ in order to obtain a convergence to $W^{\beta_c}_{\infty}$ in the limit.
The following provides some partial answers to this question.

\begin{proposition}\label{intermediate}
	If $(\beta_n)_{n\in\N}$ is such that 
	\begin{align}\label{intermediate_upper}
	\beta_n\geq \beta_c\quad\text{ and }\quad\lim_{n\to\infty}(\beta_n-\beta_c)(\log n)^4\log\log n=0,
	\end{align}
	then  we have  the following convergence in $L^1$
	\begin{equation}
	 \lim_{n\to \infty} W^{\beta_n}_n= W^{\beta_c}_\infty.
	\end{equation}
On the other hand, if $\go$ is Gaussian, there exists $C>0$ such that if $(\beta_n)_{n\in\N}$ satisfies
	\begin{align}\label{beta_n_lower}
		\beta_n\geq\beta_c+C\frac{(\log\log n)^{ 3}}{\log n},
	\end{align}
	then
	\begin{align}\label{intermediate_lower}
		\lim_{n\to \infty} W_n^{\beta_n}= 0\qquad\text{	in probability.}
	\end{align}
\end{proposition}

\begin{remark}
As mentioned in the introduction, the natural choice for intermediate disorder is to define $\beta_n$ such that $|\f(\beta_n)|\asymp \frac 1n$. In view of Theorem~\ref{thm_free}, the lower bound \eqref{beta_n_lower} is consistent with this prediction but \eqref{intermediate_upper} is off by one power of $\log n$. We expect that this gap disappears once sharp bounds for the free energy are available.
In view of \eqref{abstractdef}, it we note that the proof of \eqref{intermediate_lower} also implies
\begin{equation}
	\lim_{n\to \infty} \bbE\left[ \bigg(n^{-d/2}\sum_{|x|_{\infty}\le \sqrt{n}}\theta_x W_n^{\beta_n}\bigg)^{1/2}\right]=0.
\end{equation}
\end{remark}

\section{Technical preliminary}
We introduce in this section a couple of useful notations as well as technical tools which are used throughout the paper. All of these results appeared in previous work in some form but some of them require a proof because they extend the previously obtained version.

\subsection{Notation}
The point-to-point variant of $W^{\beta}_n$ is defined by
\begin{equation}
 \hat W^{\beta}_n(x):= E \left[ e^{ \sum_{j=1}^n (\beta \go_{j,X_j}-\gl(\beta))}\ind_{\{X_n=x\}}\right].
\end{equation}
For $z\in \bbZ^d$ and $k\ge 0$ we define the shift operator on the environment $\theta_{k,z}\go= (\go_{n+k,x+z})_{n\ge 1,x\in \bbZ^d}$.
We also consider shifts which only act on space $\theta_z=\theta_{0,z}$.
For functionals of the environment (e.g.\ partition functions) we set $\theta_{k,x} f(\go):= f(\theta_{k,x}\go)$.
Given a finite measure $\mu$ and $n\in \bbN$ we let $ W^{\beta,\mu}_n$ and $\hat W^{\beta,\mu}_n(x)$ denote the partition functions with initial condition $\mu$
\begin{equation}\begin{split}\label{defWmu}
W^{\beta,\mu}_n&:= \sum_{z\in \bbZ^d} \mu(z) \theta_{z} W^{\beta}_n= E_{\mu}\left[ e^{ \sum_{j=1}^n (\beta \go_{j,X_j}-\gl(\beta))}\right],\\
\hat W^{\beta,\mu}_n(x)&:=
\sum_{z\in \bbZ^d} \mu(z) \theta_{z} \hat W^{\beta}_n(x-z)=
E_{\mu}\left[ e^{ \sum_{j=1}^n (\beta \go_{j,X_j}-\gl(\beta))}\ind_{\{X_n=x\}}\right].
\end{split}\end{equation}
For $W_n^{\beta,\mu}$, we also allow $n=\infty$.
When $\mu$ is a probability measure, $E_\mu$ denotes the expectation with respect to a simple symmetric random walk on $\bbZ^d$ with initial condition $\mu$.
We use the notation $\|\mu\|_1:= \sum_{x\in \bbZ^d} \mu(x)$ to denote the total mass of $\mu$, $\|\mu\|_{\infty}:=  \sup_{x\in \bbZ^d} \mu(x) $ for the largest atom and let $\cM_1:=\{ \mu \colon\|\mu\|_1=1 \}$ denote the set of probability measures on $\bbZ^d$.
For $N\in\bbN\cup\{\infty\}$, let us consider the quantities
\begin{equation}
 W^{\beta,\mu,\star}_{N}:= \sup_{n\leq N} W^{\beta,\mu}_n \quad \text{ and } \quad  \hat W^{\beta,\star}_{N}=\sup_{n\le N,\ x\in \bbZ^d} \hat W^{\beta}_n(x).
\end{equation}
In what follows, we simply drop $\mu$ from the notation when $\mu=\delta_0$.
Given $\mu$ and $u>0$ we set 
\begin{equation}\begin{split}
 \tau^{\mu}_u&:= \inf\{ n\ge 0 : W^{\beta,\mu}_n\ge u \},\\
  \hat \tau^{\mu}_u&:= \inf\{ n\ge 0 : \max_{x\in \bbZ^d}\hat W^{\beta,\mu}_n(x)\ge u \},
\end{split}\end{equation}
with the convention that $\inf \emptyset =\infty$.
Finally, for a set $A$ of trajectories we consider the restricted partition function
\begin{align}\label{restricted}
	W_n^\beta(A)=E\left[e^{\beta H_n^\omega(X)-n\lambda(\beta)}\1_{\{X\in A\}}\right].
\end{align}

\subsection{Spine representation}\label{spreprezent}

To obtain estimates on moments of the partition function, it is useful to consider the environment $\go$ sampled from the measure $W^{\beta}_n \dd \bbP$, under which the probability of drawing an environment is enhanced by a factor $W^{\beta}_n$. This tool was first introduced to this model in \cite{Bir04} and is also used in \cite{JL_ASENS, JL_ORB}.

\medskip

The usefulness of this measure comes from the fact that sampling from the size-biased environment
can be realized by sampling a random walk trajectory -- which we refer to as the spine -- at random and then tilting the distribution of the  environment along this spine. More precisely, if $(\hat \go_j)_{j\ge 0}$ is a sequence of i.i.d.\ random variables whose distribution $\hat \bbP$ satisfies
$$\hat \bbP( \hat \go_1 \in A)= \bbE\left[ e^{\beta \go_{1,0}-\gl(\beta)}\ind_A(\go_{1,0})\right]$$
and $\bar X$ is a simple nearest neighbor random walk on $\bbZ^d$ starting from $x$ (its distribution is denoted by $\bar P_x$ or simply $\bar P$ when $x=0$) we may define the environment
$\tilde \go^{(n)}( \go, \hat \go, \bar X)$ as follows

\begin{equation}
 \tilde \go^{(n)}_{j,x}:=  \begin{cases} \hat \go_j \quad &\text{ if } 1\le j\le n \text{ and } x=\bar X_j\\
 \go_{j,x} \quad  &\text{ in all other cases}.
              \end{cases}.
\end{equation}
We simply write  $\tilde \go$ when $n=\infty$. The validity of this algorithm is the content of the following theorem.

\begin{theorem}\label{sizebth}
 
 For any nonnegative measurable function of $\go$ we have
 \begin{equation}
 \bbE[W^{\beta}_n f(\go)]= \bbE\otimes \hat \bbE \otimes \bar E\left[ f(\tilde \go^{(n)}( \go, \hat \go, \bar X)  )\right],
 \end{equation}
 and more generally
 \begin{equation}
 \bbE[\theta_xW^{\beta}_n f(\go)]= \bbE\otimes \hat \bbE \otimes \bar E_x\left[ f(\tilde \go^{(n)}( \go, \hat \go, \bar X)  )\right].
 \end{equation}
Furthermore given $x\in \bbZ^d$ we have
\begin{equation}\label{pointopointversion}
 \bbE[\hat W^{\beta}_n(x) f(\go)]=\bbE\otimes \hat \bbE \otimes \bar E\left[ f(\tilde \go^{(n)}( \go, \hat \go, \bar X)  )\ind_{\{\bar X_n=x\}}\right]
\end{equation}
\end{theorem}

In the special case of a Gaussian environment, the variables $(\hat \go_n)_{n\ge 1}$ are simply Gaussians whose means have been shifted. In that case we can use the alternative definition $\tilde \go^{(n)}(\go, \bar X)$:
\begin{equation}
 \tilde \go^{(n)}_{j,x}:=   \go_{j,x}+\beta\ind_{\{ 1\le j\le n \} \cap\{\bar X_j=x\}}.
\end{equation}

\begin{corollary}\label{sizebcor}
For Gaussian environment, with $\tilde\go^{(n)}$ as above, we have for any nonnegative measurable function of $\go$
  \begin{equation}
 \bbE[\theta_x W^{\beta}_n f(\go)]= \bbE\otimes \bar E_x\left[ f\left(  \tilde \go^{(n)}(\go,\bar X)\right)\right].
 \end{equation}
 
\end{corollary}
\begin{remark}
In practice we use the above for functions $f$ which only depend on $(\go_{k,x},x\in \bbZ^d, k\le n)$, and hence we can replace $\tilde \go^{(n)}$ by $\tilde \go$.
 \end{remark}

\subsection{Comparison inequality}

Using the fact that $\log W^{\beta}_n$ displays exponential concentration around its mean  (see \cite[Theorem 1.2]{LW09}),
we obtained in \cite{L25b} a comparison between the free energy and the growth of moments which is uniform in $p$. This comparison is valid for all $p>1$ but only useful if $p\le 1+\frac{2}{d}$.

\begin{proposition}[{\cite[Proposition~3.1]{L25b}}]
\label{comparisionprim}
We set $K_1:= 2 e^{\gl(\beta_c+1)+ \gl(-\beta_c-1)}$.
Given $p\in (1,1+\frac{2}{d}]$ for all $u\in [0,1]$ such that $|\f(\beta_c+u)|\le 2K_1$ we have
 \begin{equation}\label{pasmaal}
 |\f(\beta_c+u)|\le  2 \sqrt{ \frac{K_1}{p-1} \tf(p,\beta_c+u)}.
 \end{equation}
\end{proposition}

\subsection{Tail bounds with uniformity in $\beta$}\label{sec_tail}
The proofs presented in the present work rely on a couple of estimates proved in \cite{JL_CIMP}. The first (Proposition \ref{momentover} below or \cite[Proposition~2.3]{JL_CIMP}) establishes that $W^{\beta}_{\tau_A}/A$ is bounded in $L^p$ for every $p$ uniformly in $A$. In words, at overshoot times the partition function typically does not overshoot the target by much.
The second (Theorem~\ref{unitheor} or \cite[Theorem~2.1]{JL_CIMP}) states that the tail  of $W^{\beta}_{\infty}$,  $W^{\beta,\star}_{\infty}$ and $\hat W^{\beta,\star}_{\infty}$ decay like $u^{-p^*(\beta)}$ for every $\beta\in(0,\beta_c]$. 

\medskip

For our application, it is important that both of these estimates hold \textit{uniformly} in $\beta$ in a compact set that does not contain zero (see \eqref{laboorneb}, \eqref{unitheor_upper} and \eqref{unitheor_lower} below). We verify in Appendix~\ref{app_unif} that the proofs presented in \cite{JL_CIMP} imply this required uniformity.

\begin{proposition}\label{momentover}
Given $q>1$ and $\beta>0$, there exists a constant $C(\beta,q)$ (depending on the distribution of $\go$) such that for every $A\ge 1$ and any $\mu \in\cM_1$,
\begin{equation}\label{laboorne}
  \ \bbE\left[ \left(W^{\beta,\mu}_{\tau^{\mu}_A}\right)^q \ \middle| \ \tau^{\mu}_A<\infty  \right]\le C(\beta,q) A^q.
\end{equation}

Furthermore we have for any $q_0\ge 1$, $0<\beta_1<\beta_2$
\begin{equation}\label{laboorneb}
 \sup_{(\beta,q)\in [\beta_1,\beta_2]\times [1, q_0]} C(\beta,q)<\infty.
\end{equation}

\end{proposition}

\begin{theorem}\label{unitheor}
 Given $\beta_0\in(0,\beta_c]$, we have 
\begin{align}
  &\suptwo{\beta\in [\beta_0,\beta_c]}{u\ge 1} \sup_{\mu\in \cM_1} u^{p^*(\beta)}\bbP(W^{\beta,\mu,\star}_\infty\ge u)<\infty,\label{unitheor_upper}\\
    \inftwo{\beta\in [\beta_0,\beta_c]}{u\ge 1} &u^{p^*(\beta)} \min\left( \bbP(\hat W^{\beta,\star}_\infty \ge u), \bbP(W^{\beta}_\infty\ge u) \right) >0,\label{unitheor_lower}
\end{align}
In particular we have
\begin{equation}\label{estimoment}
 \suptwo{\beta\in [\beta_0,\beta_c]}{p\in (0,p^*(\beta))}
 \bbE\left[ (W^{\beta,\star}_\infty)^p\right](p^*(\beta)-p) <\infty
\end{equation}
\end{theorem}

Of course \eqref{estimoment} is also valid without $\star$ and, by Jensen, also for $W^{\beta}_n$. This will be extensively used in our proofs.
\subsection{Overshoot estimates}\label{sec_overlap}

It is intuitively clear -- due to spatial averaging in weak disorder -- that if one starts with a spread-out initial distribution $\mu$ the probability that $W^{\beta,\mu}_n$ doubles is small.
The next result establishes that this is true uniformly in $\beta\in [0,\beta_c]$.

\begin{lemma}\label{lruionp}
There exists a nondecreasing function $\gG\colon [0,1]\to [0,1]$ with $\lim_{v\to 0} \gG(v)=0$ such that for every $\mu\in \cM_1$
\begin{equation}\label{unif_gamma}
 \sup_{\beta\in[0,\beta_c]}\bbP\left( \tau^{\mu}_2<\infty \right)\le \gG(\|\mu \|_{\infty})
\end{equation}
\end{lemma}

A consequence of Lemma \ref{lruionp} and Theorem~\ref{unitheor} is that with positive probability, the endpoint polymer measure is localized at overshoot times, or more precisely that for each $\beta_0\in(0,\beta_c]$ there exists $\delta>0$ such that for all $\beta\in[\beta_0,\beta_c]$ and $u>0$ we have

\begin{equation}\label{localiza}
\bbP\left(  \|\hat W_{\tau_u}\|_{\infty}\ge \delta u \ \middle| \ \tau_u<\infty\right)\ge \delta.
\end{equation}

For $\beta< \beta_c$ we can obtain more quantitative information on the rate of convergence $\gG$.

\begin{lemma}\label{inispreadlem}
	Given $\beta_0\in(0,\beta_c)$, there exist $\eta,C>0$ such that for every $\beta\in (0,\beta_0]$ and $\mu\in \cM_1$
\begin{equation}\label{inispread}
  \bbE\left[  |W^{\beta,\mu,\star}_{\infty}-1| \right] \le C \|\mu\|^{\eta}_{\infty}.
\end{equation}
Furthermore, for every $K$ there exists $\delta_0(K,\beta_0)$  such that for every positive measure $\mu$ on $\bbZ^d$ with $\|\mu\|_1\le 1$ and $\delta<\delta_0(K)$,
\begin{equation}\label{conziquenz}
	\bbP\left(  \tau_{1+\delta^{\eta/4}}^{\mu}\le \hat \tau^{\mu}_{\delta}\ ,\ \tau_{1+\delta^{\eta/4}}^{\mu}<\infty\right) \le \delta^{K}.
\end{equation}

\end{lemma}

The proofs of the results in the previous two subsections can be found in Appendix~\ref{app_unif}.

\section{Heuristics, ideas and organization of the paper}

\subsection{The renewal-like structure of overshoot times}\label{first_pinning}

The main idea that we use in the proofs of Theorems~\ref{criticalmomentheo} and \ref{pandq} to estimate $\bbE[ (W^{\beta_p}_n)^p]$ and the phase transition for  $q\mapsto \tf(q,\beta_p)$ for a fixed $p\in (1+\frac{2}{d},\infty)$ is based on a simple observation: the process of overshoot times at exponentially growing thresholds, $(\bar \tau_n)_{n\ge 0}:=(\tau_{e^n})_{n\ge 0}$, is similar to a renewal process.
This is because, conditioned on $\cF_{\bar \tau_{n}}$ the sequence $(e^{-n} W^{\beta}_{\bar \tau_n+k})_{k\ge 0}$ behaves similarly to $(W^{\beta}_{k})_{k\ge 0}$.
The key difference is that the starting measure  $e^{-n} \hat W^{\beta}_{\bar \tau_n}(\cdot)$ has mass larger than one
(because $W_{\bar \tau_n}^\beta> e^n$ with positive probability) and it is not a Dirac mass.

\smallskip However, Proposition~\ref{momentover} ensures that the total mass of the measure $\hat W_{\bar \tau_n}(\cdot)$ is not much larger than $e^n$ and \eqref{localiza} ensures that $\hat W_{\bar \tau_n}(\cdot)$ is localized with positive probability (hence it is not too far from a Dirac measure), and this information makes the renewal picture a quite relevant depiction of the process for understanding the heuristics.

\medskip
The renewal idea suggests to compare the partition function for directed polymer to that of a pinning model: letting $\cH_n:=\max\{ k \colon \bar \tau_k\le n \}$ we have
\begin{equation}\label{rer}
 \bbE\left[ e^{q\cH_n} \right]\le  \bbE\left[ (W^{\beta_p,\star}_n)^q \right]\le  \bbE\left[ e^{q (\cH_n+1)} \right].
\end{equation}
Hence $\bbE[ (W^{\beta_p,\star}_n)^q ]$ is very similar to the partition function of a homogeneous pinning model
(see \cite[Chapter 2]{GiacBook}) with interarrival times $(\bar\tau_n-\bar\tau_{n-1})_{n\ge 1}$ and reward $e^q$.
When $p>1+\frac{2}{d}$ we are able to heuristically identify the tail exponent associated with this interarrival law. Namely, when $\beta=\beta_p$ we have
\begin{equation}\label{tayloss}
 \bbP\left( \bar \tau_1\in (n,\infty) \right)\asymp n^{-\kappa(p)}.
\end{equation}
Let us try to understand the reason behind this asymptotic. The justification for \eqref{tayloss} is that the best strategy to realize a late overshoot is to find a (late) space-time site from which the partition function grows very large, or more precisely to realize the event (throughout, $x$ is restricted to sites with $P(X_m=x)>0$)
 \begin{equation}\label{zeintercekt}
	 \left\{ W^{\beta_p,\star}_n<e\right\}\cap \left\{  \exists m\ge  n, \ |x|\leq \sqrt{m}, \ \theta_{m,x} W^{\beta_p}_\infty \ge K  m^{d/2}\right\}
 \end{equation}
Indeed in that case,
\begin{equation}\label{fkopk}
 W^{\beta_p}_\infty \ge \hat W^{\beta_p}_{m}(x)\theta_{m,x}   W^{\beta_p}_\infty\ge K  m^{d/2} \hat W^{\beta_p}_{m}(x) > e.
\end{equation}
where the last inequality in \eqref{fkopk} should be true with large probability since $\hat W^{\beta_p}_{m}(x)$ is typically of order $P(X_m=x)\approx m^{-d/2}$ (of course, we must a priori be careful with dependence).

\smallskip To estimate the probability of the event in \eqref{zeintercekt}, first note that $\bbP( W^{\beta_p,\star}_n<e ) \ge 1-e^{-1}$ by Doob's maximal inequality and that this event is independent from the other one in \eqref{zeintercekt}.
From Theorem~\ref{unitheor} we have $\bbP(\theta_{m,x} W^{\beta_p}_\infty \ge K  m^{d/2} ) \asymp m^{-\frac{dp}{2}}$. Assuming, in another leap of faith, that these events decorrelate fast enough when $m$ and $x$ vary, we obtain that
\begin{equation}\label{rklklckd}
	\bbP\left( \exists m\ge  n, |x|\le\sqrt m, \ \theta_{m,x} W^{\beta_p}_\infty \ge K  m^{d/2} \right)\approx
  \sum_{m\ge  n, \  |x|\le \sqrt{m}} \bbP\left( W^{\beta_p}_\infty \ge K  m^{d/2} \right)\asymp n^{-\kappa(p)}.
\end{equation}
which yields the right heuristic conclusion. 

 \medskip

 Getting back  to \eqref{rer}, the behavior of the partition function of a homogeneous pinning model whose interarrival law satisfies \eqref{tayloss} is very well understood (see \cite[Theorem 2.2]{GiacBook}). In particular the asymptotic behavior of the critical partition function is given by $n^{\kappa(p)\wedge 1}$ -- with $\log$ correction when $\kappa(p)=1$ -- just like in Theorem~\ref{criticalmomentheo} and the critical exponent associated with the free energy is $(\kappa(p)\wedge 1)^{-1}$ -- with the same log-correction --
 just like in Theorem~\ref{pandq}.

 \medskip

 Some steps in the heuristic above may seem far fetched -- after all we have only explained a lower bound, $(\bar \tau_n)_{n\ge 0}$ is not a renewal process and the proofs of \cite[Chapter 2]{GiacBook} rely on exact algebraic computations. Nonetheless the renewal picture not only allows us to ``guess'' the right result, but it drives the reasoning behind the steps in our proof.

\medskip
We think that the connection between the directed polymer partition function and (a suitable) pinning model should be explored more deeply and that it can become an important tool to the further analysis of the model. In particular, it would be good to complete the heuristic  picture at $\beta_c$.
 In that case however it is much more delicate to obtain (or even guess) the asymptotics of  $\bbP\left( \bar \tau_1\in[v,\infty)\right)$ because in that case  the correlation in $(m,x)$ of the events
 $ \theta_{m,x} W^{\beta_p}_\infty \ge K  m^{d/2}$ do not decay as fast and \eqref{rklklckd} does not hold (in addition, the series diverges for $p=\p(\beta_c)=1+\frac{2}{d}$).

\medskip
In practice, since the increments are not actually i.i.d., instead of relying on \eqref{tayloss} we are going to consider another quantity $R^{\beta}_N(\eta)$ (see \eqref{defrbetan}) which encodes similar information but takes into account the whole sequence $(\bar \tau_n)_{n\ge 1}$ rather than just the first increment.
In Section \ref{onequant} many of our asymptotics are reduced to an estimate of $R^{\beta}_N(\eta)$.
In Section \ref{ptopmoment} we display and prove some estimates concerning the moments of the point-to-point partition function, which are (in particular) crucial to establish bounds on $R^{\beta}_N(\eta)$.
In Sections~\ref{lower_RN} and \ref{upper_RN} we prove, respectively, the necessary lower and upper bounds on $R^{\beta}_N(\eta)$ for the proofs of Theorems \ref{criticalmomentheo}--\ref{pandq} and  \ref{pandqcrit}.

\subsection{Another renewal picture}

 While \eqref{rer} provides a heuristic understanding of the transition $q\mapsto \tf(q,\beta_p)$ when $q$ varies, it does not directly provide an understanding of the transition of $\beta\mapsto \tf(p,\beta)$ around $\beta_p$. To understand the effect of increasing $\beta$, in Proposition~\ref{lemak} we perform an expansion of $\bbE[ (W^{\beta+u}_n)^p]$ around $u=0$ using convex comparison. This allows to bound the ratio
 $\bbE[ (W^{\beta+u}_n)^p] / \bbE[ (W^{\beta}_n)^p] $ by the partition function of a homogeneous pinning model, which involves moments of point-to-point partition function. This connection to a pinning model is different from the one explained in the previous section, and in contrast to \eqref{tayloss} we do not know if Proposition~\ref{lemak} is sharp.

\medskip When $p>1+\frac{2}{d}$, we combine Theorem~\ref{criticalmomentheo} with an \textsl{ad hoc} comparison developed in Lemma~\ref{superlema} to derive an upper bound (for general environment) in Theorem~\ref{critinbeta}.
When $p < 1+\frac{2}{d}$ (in practice we chose $p$ tending to $1+\frac{2}{d}$ with $n$), we use the moment estimates developed in Section \ref{ptopmoment} to obtain an upper bound on the $\tf(p,\beta)$ -- and thus also on the free-energy $\f(\beta)$ via Proposition \ref{comparisionprim} -- in Theorem~\ref{thm_free}.
It also yields the corresponding bound in Proposition \ref{intermediate}.

\medskip Regarding the lower bound in Theorem~\ref{critinbeta} for Gaussian environment,
it follows because in the interior of the critical curve $(p,\beta_p)$ (for $p>1+\frac 2 d$) it is possible to use a regularity estimate for $\tf(q,\beta)$ derived in Proposition \ref{prop_convex} to deduce Theorem~\ref{critinbeta} directly from Theorem~\ref{pandq}. This regularity estimate is a special feature of the Gaussian environment, related to the simplified representation for the size bias explained in Section~\ref{spreprezent}, see Proposition~\ref{onemoreprop}

\subsection{A lower bound on the free energy using replica overlap at criticality}

Let us finally discuss the last important idea which is at the root of the proof of the lower bound for $\f(\beta)$ in Theorem~\ref{thm_free}. Since its implementation is very technical let us only give a short overview and postpone the detailed exposition to Section~\ref{free_lower}.

\medskip

The first ingredient is a well established idea which allows to deduce the estimate of the free energy from a finite volume criterion. The particular form used in this paper -- Lemma \ref{finite} -- is found in \cite{BCT25}.
It reduces our task to finding an event $A_n$ which is unlikely under the original measure, but becomes likely under the measure $\theta_x W_n \dd \bbP$ uniformly in $|x|\le \sqrt{n}$.

\medskip

The natural thing to do is to look for uncommonly large values of the partition function over starting points in a diffusive space-time box. However, the problem we have here is that we lack relevant quantitative information about the tail distribution of $W^{\beta}_n$ for $\beta>\beta_c$.
Our way out of this is to split the Gaussian environment $\beta \go$ in law into two independent contributions $\beta_c \go^{(1)}+ \sqrt v\go^{(2)}$ (using the Gaussian nature of the disorder, with $v=\beta^2-\beta_c^2$) and define an event $A_n$ in terms of $\go^{(1)}$ and $\go^{(2)}$.
The underlying idea is that  $W^{\beta}_n$ can be made large by satisfying the following:
\begin{itemize}
	\item The critical partition function $W_n^{\beta_c,(1)}$ associated with $\go^{(1)}$ takes a large value (here we have a good tail bound due to estimates derived earlier).
	\item The second layer of environment   $\go^{(2)}$ attains unusually high values on sites that are likely to be visited by $X$ under $P^{\beta_c,\omega^{(1)}}_n$ (since $\go^{(1)}$ and $\go^{(2)}$ are independent, this probability can be estimated via a usual tilt-of-measure argument).
\end{itemize}

\medskip

The implementation of this idea requires some estimate on the replica overlap when the critical partition function assumes a high value, which is provided by Lemma \ref{overlaplemma}. We provide a more detailed picture of the structure of this proof at the beginning of Section \ref{free_lower}.

\subsection{Remaining arguments}
The paragraphs above provide complete information about the content of Sections \ref{onequant}--\ref{free_lower}.

\smallskip Section \ref{basic_p} provides a statement listing all known properties of $\beta\mapsto p^*(\beta)$ (going slightly beyond Proposition \ref{strimono}) and a proof of many of these properties, the exception being the strict monotonicity of $p^*(\beta)$ which is proved in Appendix \ref{appendix_p}.

\smallskip Appendix \ref{appendix_lyapunov} contains the proof of the convexity of $\tf(p,\beta)+p\gl(\beta)$ in each of $p$ and $\beta$.
Appendix \ref{app_unif} provides detailed instruction on how to modify the proofs found in \cite{JL_CIMP} in order to obtain results that are uniform in $\beta$. Moreover, we also give the proof of Lemmas~\ref{lruionp} and \ref{inispreadlem} which estimate the probability for a partition function to attain a large value starting from spread-out initial conditions. While technical, this estimate is the key ingredient to making the pinning picture from Section~\ref{first_pinning} precise by ensuring that $\hat W_{\bar \tau_n}(\cdot)$ is localized.
Finally Appendix \ref{app_finite} provides a proof of the finite volume criterion displayed in Lemma \ref{finite} (offering an alternative presentation to the argument presented in \cite{BCT25}).

\section{One quantity reduction}\label{onequant}

In this section, we use the renewal process analogy to reduce all the statements concerning the critical behavior of moments (Theorems \ref{criticalmomentheo} and \ref{criticriti}) and the phase transition in $q$ of $q\mapsto \tf(q,\beta)$ (Theorems~\ref{pandq} and \ref{pandqcrit}) to the estimate of a single quantity.
\begin{equation}\label{defrbetan}
R^{\beta}_N(\eta):= \inf\left\{ r\ge0 : \bbP\left( W^{\beta}_N\ge e^r\right)\le \eta e^{-p^*(\beta)r} \right\}
\end{equation}
 Note that by the definition of $R_N^\beta(\eta)$, for $\eta$ small enough that $R_N^\beta(\eta)>0$, we have
 \begin{equation}\label{rightcontt}
	 \bbP\left( \tau_{\exp(R^{\beta}_N(\eta))}\le N\right)\geq \bbP\left(W^\beta_N\geq e^{R^\beta_N(\eta)}\right)=\lim_{r\uparrow R_N^\beta(\eta)}\bbP\left( W_N^{\beta}\geq e^r\right)\geq \eta e^{-p^*(\beta)R_N^\beta(\eta)}.
 \end{equation}
On the other hand,
\begin{align}\label{rightconttt}
\bbP\left(W_N^\beta>e^{R_N^\beta(\eta)}\right)=\lim_{r\downarrow R_N^{\beta}(\eta)}\bbP\left(W_N^\beta\geq e^{r}\right)\leq \eta e^{-\p(\beta)R_N^\beta(\eta)}.
\end{align}

 \subsection{Statement of the reductions}

Let us see how $R_N$ allows us to rephrase the main results.

%
%
\begin{theorem}\label{reduction}
Given $\beta_0\in(0,\beta_c)$ there exist $\eta\in(0,1)$ and $C>0$ which are such that for every $N\ge 1$ and $\beta\in  [\beta_0,\beta_c]$,
 \begin{equation}\label{critipower}
\frac{1}{C}R_N(\eta)\le  \bbE\left[ (W^\beta_N)^{p^*(\beta)}\right] \le C R_N(\eta) 
 \end{equation}
and such that 
\begin{equation}\label{critifp}
\tf\left(p^*(\beta)+ \frac{C}{R_N(\eta)} ,\beta\right)\ge \frac{1}{CN} \quad \text{ and } \quad \tf\left(p^*(\beta)+ \frac{1}{C R_N(\eta)} ,\beta\right)\le \frac{C}{N}
\end{equation}

\end{theorem}
\begin{remark}
 In \eqref{critipower} we may replace $W^\beta_N$ by either $W^{\beta,\star}_N$ or $\hat W^{\beta,\star}_N$. We leave the proof as an exercise for the reader.
\end{remark}

When the environment is Gaussian the following statement, derived from Proposition \ref{prop_convex}, allows us to establish an equivalence between Theorem \ref{pandq} and Theorem \ref{critinbeta}. The general upper bound in Theorem \ref{critinbeta} is not covered by this argument and is proved in Section \ref{sec:2other}.


\begin{proposition}\label{onemoreprop}
 If the environment is Gaussian, given $[a,b]\subseteq (0,\beta_c)$, there exist $C_{a,b}$ and $\gep_0(a,b)$ such that for all $v\in (0,\gep_0)$ and $\beta\in [a,b]$
 \begin{equation}\label{onemoreprop_claim}
  \tf\left(p^*(\beta)+\frac{v}{C} ,\beta\right) \le \tf(p^{*}(\beta),\beta+v)\le \tf(p^{*}(\beta)+Cv ,\beta).
\end{equation}
In particular, for any $p\in [\p(b),\p(a)]$ and $N\geq 1$,
\begin{equation}\label{critifpp}
\tf\left(p,\beta_p+ \frac{C}{R_N(\eta)}\right)\ge \frac{1}{CN} \quad \text{ and } \quad \tf\left(p,\beta_p + \frac{1}{C R_N(\eta)}\right)\le \frac{C}{N},
\end{equation}
where $\eta$ is chosen with $\beta_0=a$ in Theorem~\ref{reduction}.
\end{proposition}

\subsection{Decomposition of Theorem~\ref{reduction}}

The theorem can be deduced from Propositions~\ref{surmulti} and \ref{soumulti} below.
\begin{proposition}\label{surmulti}
Given $\beta_0\in(0,\beta_c)$ and $\eta\in(0,1)$, there exist $C,\delta>0$ such that for every $\beta\in [\beta_0,\beta_c]$,
$k\ge 1$, $N\ge 1$ and $1\le v\le  \delta^k e^{kR_N(\eta)}$,
 \begin{equation}\label{surmultieq}
  \bbP\left(\hat W^{\star}_{kN}\ge v \right)\ge  v^{-\p(\beta)}e^{-C k}.
 \end{equation}
\end{proposition}
Note that by altering the constant $C$ and the value of $\delta$, we can replace $\hat W^\star_{kN}$ by $W_n$ for $n\geq kN$:
\begin{equation}\label{sanstar}
 \forall n\ge kN, \ \forall v\in [1,  \delta^k e^{kR_N(\eta)}],   \quad   \bbP\left( W^{\beta}_{n}\ge v \right)\ge  v^{-\p(\beta)}e^{-C k}.
\end{equation}
Indeed, this follows from the trivial inequality $\hat W^{\beta,\star}_n\leq W^{\beta,\star}_n$ and the next lemma.
\begin{lemma}\label{zoulilem}
There exists $C>0$ such that for all $\beta\in (0,\beta_c]$, $n\ge m$ with $m,n \in \bbN\cup\{\infty\}$
\begin{equation}\label{zoulilem_dis}
	\forall u>0,\quad \bbP\left(W^{\beta}_{n}\ >\ u\right)\ge
 C \bbP\left( W^{\beta,\star}_{m}\ >\  2u \right)
\end{equation}
\end{lemma}

\begin{proof}
We adapt an argument exposed at the beginning of  \cite[Section 6.2]{L25b}.
We set $q= 1+\frac{1}{d}$. Using the (conditional) Paley-Zygmund  $L^q$-inequality (see e.g. \cite[Corollary 3.3.2]{DLP99}), we have for any $k\le n$
\begin{equation}\label{zxcvbn}
\bbP\left(  W^{\beta}_{n}\ >\ \frac{1}{2} W^{\beta}_{k} \ \middle| \   \tau_{2u}=k   \right) \ge 2^{-(d+1)}
\bbE\left[ (W^{\beta}_{n}/ W^{\beta}_{k})^q \ \middle| \  \tau_{2u}=k \right]^{-d}.
\end{equation}
Then, using first Jensen's inequality for conditional expectation
(see \cite[Equation (11)]{L25b} for details) and then convex ordering we have
\begin{equation}\label{zxcvbnn}
  \bbE\left[ (W^{\beta}_{n}/ W^{\beta}_{k})^q \ \middle | \ \cF_k\right]\le \bbE\left[  (W^{\beta}_{n})^q\right]
  \le \bbE\left[  (W^{\beta_c}_{n})^q\right].
\end{equation}
Combining \eqref{zxcvbn} and \eqref{zxcvbnn} we obtain that, for $m<\infty$,
\begin{equation}
	\bbP\left(  W^{\beta}_{n}\ >\ \frac{1}{2} W^{\beta}_{\tau_{2u}} \ \middle| \   \tau_{2u}\le m   \right)
 \ge  2^{-(d+1)}\bbE\left[  (W^{\beta_c}_{n})^q\right]^{-d}\geq 2^{-(d+1)}\bbE\left[  (W^{\beta_c}_{\infty})^q\right]^{-d},
\end{equation}
hence \eqref{zoulilem_dis} holds. The right hand side is independent of $m$ or $n$, thus we can take $m\to\infty$. 
\end{proof}

\begin{proposition}\label{soumulti}
Given $\beta_0>0$, there exist $\eta_0>0$ and $ K\ge 2$ such that
for all $\beta\in [\beta_0,\beta_c]$,  $\eta\in (0,\eta_0)$, $N,k\ge 1$  and   $v\ge K^{3k}e^{3kR_N(\eta)}$
 \begin{equation}
   \bbP\left(   W^{\beta,  \star}_{kN}\ge v \right) \le  v^{-p^*(\beta)} e^{- k }
 \end{equation}

\end{proposition}

\begin{proof}[Proof of Theorem~\ref{reduction}]
We assume that $\eta_0$ is choosen such that $\inf_{N\ge 1,\beta\in [\beta_0,\beta_c]}R_N^\beta(\eta_0)>0$.
 Note that 
 \begin{equation}\label{integralform}
  \bbE\left[ (W^{\beta}_N)^{q}\right]=\int^{\infty}_0 qu^{q-1}\bbP(W^{\beta}_N\ge u) \dd u.
  \end{equation}
Applying it to $q=\p$ and using the definition of $R_N(\eta)$, see \eqref{rightcontt}, we have 
  \begin{equation}
      \bbE\left[ (W^\beta_N)^{p^*(\beta)}\right] \ge \eta p^{*}(\beta) \int^{ e^{R_N(\eta)}}_{1} u^{-1}\dd u= \eta p^{*}(\beta) R_N(\eta).
  \end{equation}
Then to obtain the upper bound in \eqref{critipower}, we use Proposition \ref{soumulti} and observe that for
\begin{equation}\label{misnotalwaysone}
  \forall k\ge m,  \forall t \ge  3(R_N(\eta)+\log K)k, \quad  \bbP\left( W_{mN}\ge e^t \right)\le \bbP\left( W^{\star}_{kN}\ge e^t \right)
  \le e^{-tp^*(\beta)}e^{-k}.
\end{equation}
Using the above for $m=1$ together with \eqref{integralform} yields
\begin{align}
  \frac{\bbE\left[ (W^\beta_N)^{p^*(\beta)}\right]}{p^*(\beta)}  &\le \frac1{p^*(\beta)}+ \left(\int_1^{e^{3R_N(\eta)}K^3}+ \sum_{k=1}^\infty \int_{e^{3kR_N(\eta)}K^{3k}}^{e^{3(k+1)R_N(\eta)}K^{3(k+1)}}\right)u^{\p(\beta)-1}\P\left(W^\beta_N\geq u\right)\dd u\\
   &\leq \frac1{p^*(\beta)}+3(R_N(\eta)+\log(K))\left(C+\sum_{k=1}^\infty e^{-k}\right).
\end{align}
In the inequality, the first integral is bounded using Theorem~\ref{unitheor}. This proves \eqref{critipower}. For the lower-bound in \eqref{critifp} we observe first that by Doob's inequality we have
$$\tf(q,\beta)=\lim_{k\to \infty} \frac{1}{kN} \log \bbE\left[ (W^{\beta,\star}_{Nk})^q\right].$$
Then from Proposition \ref{surmulti} with $v=\delta^k e^{kR_N(\eta)}$ and taking  $q=p^*(\beta)+(C+2)/R_N(\eta)$ (with $C$ and $\delta$ from \eqref{surmultieq}) we have, for $R_N(\eta)\ge 1+(C+2)|\log\delta|$,
\begin{equation}
\bbE\left[ (W^{\beta,\star}_{Nk})^q\right]\geq v^q \bbP\left(W^{\beta,\star}_{Nk}\ge v\right)\ge v^{q-p^*(\beta)} e^{-Ck}\ge e^{2k} \delta^{k(C+2)/R_N(\eta)}\ge e^k.
\end{equation}
This yields the desired result for large $R_N$, and for $R_N(\eta)<1+(C+2)|\log \delta|$ the lower bound in \eqref{critifp} can be achieved by enlarging the constant $C$.
For the upper  bound, note that using \eqref{misnotalwaysone} and \eqref{integralform} we obtain, taking $q=\p+\frac{1}{6 (R_N(\eta)+\log(K))}$,
\begin{equation}\begin{split}
\bbE[(W_{Nm})^{q}]&\le C\left(\int^{e^{3mR(\eta)}{K}^{3m}}_0 (u\vee 1)^{q-\p-1} \dd u+ \sum_{k\ge m}
\int^{e^{3(k+1)R(\eta)}{K}^{3(k+1)}}_{e^{3kR(\eta)}{K}^{3k}} u^{q-\p-1} e^{-k} \dd u\right)\\
&\le\frac{  C' e^{3mR(\eta)(q-\p)}{K}^{3m(q-\p)}}{q-\p},
\end{split}\end{equation}
which ends the proof of \eqref{critifp}.
\end{proof}

\subsection{Proof of Proposition \ref{surmulti}}
To prove the proposition, we state a lemma that is a bit stronger than what is necessary here but which will be reused in Section~\ref{upper_RN}.

\begin{lemma}\label{probdea1}
Given $\beta_0>0$ and $\eta\in(0,1)$, there exist $D\geq 4$, $\delta'\in(0,1)$ such that
for every $\beta\in [\beta_0,\beta_c]$ and  $1\le u\le e^{R_N(\eta)}/D$ we have
\begin{equation}\label{crokkk}
\bbP\left(\tau_u\le N  \ ; \  W^{\beta}_{\tau_u}\le \sqrt{D}u   \ ; \ \|\hat W^{\beta}_{\tau_u}\|_{\infty} \ge \delta' u  \right)\ge \frac{\eta}{2}(uD)^{-\p(\beta)} .
\end{equation}
\end{lemma}

Set now $\delta=\delta'/D$ and $u=v^{1/k}/\delta'$, so that the constraint on $v$ implies $1\le u\le e^{R_N(\eta)}/D$. Then Proposition~\ref{surmulti} follows, with $C =  p^*(\beta_0)(\log D- \log \delta') -\log (\eta/2)$, from Lemma~\ref{probdea1} and
\begin{align*}
	\P\left(\hat W^\star_{kN}\geq v\right)\geq \P\left(\hat\tau_{\delta'u}\leq N\right)^k.
\end{align*}

\begin{proof}[Proof of Lemma~\ref{probdea1}]
We set for this proof $p=p^*(\beta)$.
The definition of $R_N(\eta)$ implies, see \eqref{rightcontt},
\begin{equation}\label{crokkkk}
 \bbP\left(\tau_{Du}\le N  \right)  \ge \eta (Du)^{-p}.
\end{equation}
On the other hand, choosing $D$ large (depending on $\eta$) we have from Proposition \ref{momentover} and Theorem~\ref{unitheor} (which also guarantees that the choice of $C$ can be made uniform in $\beta$)
\begin{equation}\label{crokkkkk}
 \bbP\left(W^{\beta}_{\tau_u}\ge \sqrt{D}u \ ; \ \tau_u<\infty\right)\le (\sqrt{D}u)^{-4p} \bbE\left[  (W^{\beta}_{\tau_u})^{4p}
 \ind_{\{\tau_u<\infty\}} \right]\le C D^{-2p} u^{-p} \le \frac{\eta}{4} (Du)^{-p}.
 \end{equation}
And then taking $\delta'$ sufficiently small (depending on $\eta$ and $D$) we have
\begin{align}\label{crokkkkkk}
&\bbP\left(\|\hat W^{\beta}_{\tau_u}\|_{\infty}\le \delta' u  \ ; \ W^{\beta}_{\tau_u}\le \sqrt{D}u  \ ;  \  \tau_{Du}<\infty  \right)\\
&\leq \bbE\left[\1_{\tau_u<\infty\ ; \ \|\hat W^{\beta}_{\tau_u}\|_{\infty}\le \delta' u  \ ; \ W^{\beta}_{\tau_u}\le \sqrt{D}u}\P\left(\tau_{Du}<\infty\middle|\cF_{\tau_u}\right) \right]\\
&\leq \P(\tau_u<\infty)\sup_{\mu\colon\|\mu\|_\infty\le \delta'}\P\left(\tau^\mu_{\sqrt D}<\infty\right)  \le  \frac{\eta}{4} (Du)^{-p},
\end{align}
In the last inequality we combined Theorem~\ref{unitheor} and Lemma~\ref{lruionp}. Combining \eqref{crokkkk},\eqref{crokkkkk} and \eqref{crokkkkkk} we obtain
\begin{equation}
 \bbP\left( \tau_{Du}\le N \ ; \ W^{\beta}_{\tau_u}\le \sqrt{D}u\ ;\    \|\hat W^{\beta}_{\tau_u}\|_{\infty}\ge \delta' u  \right)     \ge \frac \eta 2  (Du)^{-p},
\end{equation}
which is more than what we asked for.
\end{proof}

\subsection{Proof of Proposition \ref{soumulti}}
We set $p:=\p(\beta)$, $u=Ke^{R_N(\eta)}$ and $\tau_0^{(u)}=0$. After a finite stop we define recursively
\begin{equation}
 \tau^{(u)}_i:= \inf\left\{ n\ge \tau^{(u)}_{i-1} \colon W_n\ge u W_{\tau^{(u)}_{i-1}} \right\}.
\end{equation}
We have
\begin{align}
	\bbP\left(  W^{\star}_{kN}\ge v \right)
    &\le \bbP\left( W^{\star}_{kN}\ge v\ ; \ W_{\tau_{2k}^{(u)}}^\star<v\right)+ \bbP\left(  W_{\tau^{(u)}_{2k}}^{\star} \ge  v\right)\\
	&\le \bbP\left( \tau^{(u)}_{2k}\le kN  \ ; \ W^{\star}_{\tau_{2k}^{(u)}}<v\ ; \ \tau_v<\infty \right) + \bbP\left(  W_{\tau^{(u)}_{2k}}^{\star} \ge  v\right)\label{wehave}
   \end{align}
   Using the assumption $v\ge u^{3k}$ the second term is easy to control. Using Markov inequality and Doob's inequality,
\begin{equation}
	\bbP\left(  W^{\star}_{\tau^{(u)}_{2k}} \ge  v\right)\le\left(\frac{2p}{2p-1}\right)^{2p} v^{-2p} \bbE\left[ \left(W_{\tau^{(u)}_{2k}}\right)^{2p}\right].
 \end{equation}
First using the Markov property at time $\tau^{(u)}_{2k-1}$ and then iterating, we obtain
\begin{equation}\label{carrr}
 \bbE\left[ \left(W_{\tau^{(u)}_{2k}}\right)^{2p}\right]\le \left(\sup_{\mu\in \cM_1}\bbE\left[  (W^\mu_{\tau^{\mu}_u})^{2p}\1_{\tau^{\mu}_u<\infty}\right]+{\color{red}\sup_{\mu\in \cM_1}\bbE\left[  (W^\mu_{\infty})^{2p}\1_{\tau^{\mu}_u=\infty}\right]}\right)^{2k} \le \left( C u^{p}\right)^{2k}.
\end{equation}
where the last inequality is a consequence of {\color{red}Theorem~\ref{unitheor}} and Proposition~\ref{momentover}. 
We have thus
\begin{equation}
  \bbP\left(  W^{\star}_{\tau^{(u)}_{2k}} \ge  v\right)
  \le v^{-2p} \left( C u^{p}\right)^{2k} \le v^{-p} (C^2u^{-p})^{k} \le \frac 1 2 v^{-p} e^{-k}.
\end{equation}
the last inequality being valid if $K$ is sufficiently large.
To bound the first term in \eqref{wehave}, we have by Theorem~\ref{unitheor}
   \begin{align}\label{corrr}
   \begin{split}
   &\bbP\left( \tau^{(u)}_{2k}\le kN \ ; \ W^{\star}_{\tau_{2k}^{(u)}}<v\ ; \ \tau_v<\infty \right)\\
   & \leq \sum_{m=1}^{kN} \E\left[\1_{\tau_{2k}^{(u)}=m\ ;\ W^{\star}_m<v}\sup_{\mu\in \cM_1} \P\left(\theta_m W^{\mu,\star}_\infty\ge\frac{v}{W_m} \ \middle| \ \cF_m\right)\right]\\
   &\le C v^{-p} \bbE\left[ \left(W_{\tau^{(u)}_{2k}}\right)^{p}\ind_{\{\tau^{(u)}_{2k}\le kN\}} \right]\\
   &\le C v^{-p} \bbE\left[ \left(W_{\tau^{(u)}_{2k}}\right)^{2p}\right]^{1/2}\bbP\left[\tau^{(u)}_{2k}\le kN \right]^{1/2}
   \end{split}
   \end{align}
The first factor in the last line is already controlled by \eqref{carrr}. For the second factor, considering that when $\tau^{(u)}_{2k}\le kN$ at least $k$ increments in the sequence  $(\tau^{(u)}_{i}-\tau^{(u)}_{i-1})_{i\le 2k}$ must be bounded by $N$, we obtain (using a Markovian iteration for each term in the sum)
\begin{equation}\begin{split}\label{cirrr}
 \bbP\left[\tau^{(u)}_{2k}\le kN \right]&\le \sum_{I\subseteq \lint 1, 2k\rint \colon |I|=k} \bbP\left( \forall i\in I, \tau^{(u)}_{i}-\tau^{(u)}_{i-1}\le N  \ ; \  \tau^{(u)}_{2k}<\infty \right)
 \\
&\le   \left( 4\sup_{\mu\in \cM_1}\bbP(\tau^{\mu}_u\le N) \times \sup_{\mu\in \cM_1}\bbP(\tau^{\mu}_u<\infty)\right)^k
\end{split}\end{equation}
 In the second inequality we used $\binom {2k} {k}\le 4^k$. Combining  \eqref{corrr} and \eqref{cirrr} we obtain that
\begin{multline}
   \bbP\left( \tau^{(u)}_{2k}\le kN \ ; \ W^{\star}_{\tau_{2k}^{(u)}}<v\ ; \ \tau_v<\infty \right)\\
   \le 
   C v^{-p}\left(4\sup_{\mu\in \cM_1}\bbP(\tau^{\mu}_u\le N)  \sup_{\mu\in \cM_1} \bbP(\tau^{\mu}_u<\infty)\right)^{k/2} \bbE\left[ (W_{\tau^{(u)}_{2k}})^{2p}\right]^{1/2}
\end{multline}
To conclude we only need to show that by taking $\eta$ small one can make the following quantity arbitrarily small
\begin{equation}\label{yunb}
 4\sup_{\mu\in \cM_1}\bbP(\tau^{\mu}_u\le N)  \sup_{\mu\in \cM_1} \bbP( \tau^{\mu}_u<\infty)\   \bbE\left[ (W_{\tau^{(u)}_{2k}})^{2p}\right]^{1/k}.
\end{equation}
 We have  $ \bbP(\tau^{\mu}_u<\infty)\le C u^{-p}$ by Theorem~\ref{unitheor}, and $  \bbE[ (W_{\tau^{(u)}_{2k}})^{2p}]$ can be bounded using \eqref{carrr}. Hence to prove the smallness of \eqref{yunb}  it is sufficient to show that
\begin{equation}\label{sadlp}
 \sup_{\mu\in \cM_1} \bbP( \tau^{\mu}_u\le N)\le  u^{-p}\eta^{\frac{1}{2d}}.
\end{equation}
Doob's maximal inequality applied to $(W_n^\mu-\frac u2)_+$ and Jensen's inequality give
\begin{align}\label{sopi}
 \frac{u}{2} \P(\tau^{\mu}_u\le N)\leq \E\left[\left(W^{\mu}_N- \frac u 2 \right)_+\right]\leq \E\left[\left(W_N- \frac{u}{2}\right)_+\right].
\end{align}
We fix $L=\eta^{-1/2}$. Using $(x-\frac u2)_+\leq Lu\1_{x> \frac u2}+(x-Lu)_+$, the r.h.s.\ in \eqref{sopi} is bounded by 
\begin{align*}
	Lu\P( W_N> u/2)+\int_{Lu}^\infty \P(W_\infty>v)\dd v\leq L\eta K^pu^{1-p} +\frac{C(Lu)^{1-p}}{p-1} \le \frac{1}{2}\eta^{\frac{1}{2d}} u^{1-p},
\end{align*}
where we have used $u/2=(K/2)e^{R_N(\eta)}\geq e^{R_N(\eta)}$ and \eqref{rightconttt} for the first part and the second part uses Theorem~\ref{unitheor} and is valid for $\eta$ sufficiently small. This concludes the proof of \eqref{sadlp}.
\qed
\subsection{Proof of Proposition \ref{onemoreprop}}

We set  $\tg(u,\beta)=(u-1)\tf(\frac{u}{u-1},\beta)$ and $u^*(\beta):= \frac{p^*(\beta)}{p^*(\beta)-1}$. The claim \eqref{onemoreprop_claim}  is implied by the following (valid for some $c_1,c_2>0$, $v\in (0,\gep_0)$ and all $\beta\in [a,b]$)
 \begin{equation}\label{onemoreprop_claim2}
  2\tg\left(u^*(\beta)-c_1v  ,\beta\right) \le \tg(u^*(\beta),\beta+v)\le \frac{1}{2}\tg(u^*(\beta)-c_2v ,\beta).
\end{equation}
By Proposition \ref{prop_convex} $(u,\beta)\mapsto\tg(u,\beta)$ is convex and in particular it is nonincreasing in $u$. By convexity we have for any $v\in [0,(\beta_c-\beta)/2]$
 \begin{equation}\begin{split}
 \tg(u^*(\beta),\beta+v)&\le \frac{1}{2}\tg(2u^*(\beta)-u^*(\beta+2v),\beta)+ \frac{1}{2}\tg(u^*(\beta+2v),\beta+2v)\\
 &= \frac{1}{2}\tg(2u^*(\beta)-u^*(\beta+2v),\beta).
 \end{split}\end{equation}
The upper bound in \eqref{onemoreprop_claim}  then follows from convexity of $u^*(\beta)$ which in particular yields,
$$2u^*(\beta)- u^*(\beta+2v)\ge u^*(\beta)-2v \frac{u^*(\beta_c)-u^*(\beta)}{\beta_c-\beta}  =u^*(\beta)- \frac{2+d-2u^{*}(\beta)}{\beta_c-\beta} v.$$
 For the other bound in \eqref{onemoreprop_claim}, we have for any $v\in [0,\beta]$
 \begin{equation}\begin{split}
 2\tg\left(\frac{u^*(\beta)+u^*(\beta-v)}{2} ,\beta\right)&\le  \tg(u^*(\beta),\beta+v)+\tg(u^*(\beta-v),\beta-v)\\
 &= \tg(u^*(\beta),\beta+v).
 \end{split}\end{equation}
 and we conclude by observing that by convexity of $u^*(\beta)$
 \begin{equation}
\frac{u^*(\beta)+u^*(\beta-v)}{2}\le  u^*(\beta) -  \frac{(u^*(\beta)-u^*(0))}{\beta-0} \frac{v}{2}  = u^*(\beta) - \frac{(u^*(\beta)-1)}{2\beta} v.
 \end{equation}
Combining \eqref{onemoreprop_claim} with \eqref{critifp} gives \eqref{critifpp} for $R_N^{\beta_p}(\eta)$ sufficiently large, and for smaller values of $R_N$ we ensure \eqref{critifpp} holds by enlarging $C$.
 %


\section{Point-to-point moment estimates}\label{ptopmoment}

A key tool to establish lower bounds on $R^{\beta}_N(\eta)$ is to have good estimates on the moments of the point-to-point partition functions. This also plays a crucial role to obtain estimates on the free energy in Section~\ref{free_upper}. We gather all the important estimates concerning the moments of $\hat W^{\beta}_n(x)$ in this section.

\subsection{Fixed moments below $\p$}
A key estimate  -- proved for $\beta<\beta_c$ and $p<2$ in \cite{J_JEMS} and in full generality in \cite[Corollary~3]{JL_26} --
shows that for $p\in[1,\p(\beta))$, $\|\hat W^{\beta}_n(x)\|_p$ can be bounded in terms of $P(X_n=x)$.

\begin{proposition}\label{localCLT}
For any $\beta\in [0,\beta_c]$ and $p\in[1,\p(\beta))$, there exists $C=C(p,\beta)>0$ such that for all $x\in \bbZ^d$
\begin{equation}
\bbE\left[ (\hat W^{\beta}_n(x))^p\right] \le C(p,\beta) n^{-\frac{pd}{2}} e^{-\frac{ |x|^2}{C(p,\beta)n}}
\end{equation}
Moreover, $C(p,\beta)$ can be chosen to be non-decreasing in $p$ and $\beta$.
\end{proposition}
For our application, we need to choose $p=p_n$ such that $p_n\uparrow\p(\beta)$ as $n\to\infty$, so we want to obtain a quantitative version of this result.

\subsection{Moments approaching $\p$}
The proof of Proposition \ref{localCLT} does not provide quantitative results for $p$ close to $\p(\beta)$.
However, the proofs presented in \cite{J_JEMS,JL_26} show that the environment in the bulk has small fluctuations, thus the randomness comes mainly from the two extremities of the system and we can factorize (This idea was first introduced in \cite{S95}, see \cite{JL_26} for a more detailed overview of the literature).
Following this heuristic, it is reasonable to infer that when $p< p^*(\beta)$ and when $|x|$ is of order $\sqrt{n}$ we have
\begin{equation}\label{iouiouiou}
	\bbE\left[ \hat W^{\beta}_n(x)^p\right] \approx P(X_n=x)^p \bbE\left[ (W^{\beta}_{n/3})^p \right]^2\leq\frac{n^{-\frac{pd}{2}}}{(p^*(\beta)-p)^2}.
\end{equation}
	While it is a rather easy task to obtain a rigorous lower-bound corresponding to the above heuristic (at least for the range of $p$ relevant to our application, using \eqref{estimoment} and Theorems~\ref{criticalmomentheo} and \ref{criticriti}), the upper bound is much more delicate. We present below two results which are approaching \eqref{iouiouiou}.
The first requires summing over $x$ and yields an extra power
$(p^*(\beta)-p)^{-\frac{d(p-1)}2}$ (the exponent approaches $1$ as $p\to\p(\beta_c)=1+\frac 2d$).

\begin{proposition}\label{ptop1}

 There exists a constant  $C>0$ such that for all $\beta\in[\beta_2,\beta_c]$ and  $p= p^*(\beta)-\gep$
 with $\gep\in(0, \frac{1}{\log n}]$ and $n\ge3$
 we have
 \begin{equation}\label{dropz02}
  \sum_{x\in \bbZ^d}\bbE[ \hat W^{\beta}_n(x)^p]\le C \gep^{-2-\frac{d(p-1)}{2}}\left( \log \log n \right)^{\frac{d(p-1)}{2}}n^{-\frac{(p-1)d}{2}}.
 \end{equation}
In particular  we have
\begin{equation}\label{dropz}
   \sum_{x\in \bbZ^d}\bbE[ \hat W^{\beta_c}_n(x)^{1+ \frac 2 d -\gep} ]\le C \gep^{-3} \frac{1}n\log \log (n) .
\end{equation}
\end{proposition}

An extension of \eqref{dropz02} can be established also for $\beta\in (0,\beta_2)$ but since the main application of this proposition is to prove a bound on $\P(\tau_u\in [N,\infty))$ for $\beta$ close to $\beta_c$, we restrict ourselves to the case $\beta\ge \beta_2$.
Our second result requires summing over $x$ and $n$ but achieves the bound \eqref{iouiouiou} within a factor which is a power of $\log \log n$. This is only used in the proof of the upper bound in Theorem~\ref{thm_free}, so while the proof would also yield estimates for $\beta\in (0,\beta_c)$, we also chose to restrict to the case $\beta_c$.

\begin{proposition}\label{bestpropz}
There exists $C>0$ such that, for all $1+ \frac 1d<p<p_c=:p^*(\beta_c)$ and $N\ge3$,
\begin{align}
\sum_{n\leq N}\sum_{x\in \bbZ^d}\bbE\left[\hat W_n^{\beta_c}(x)^p\right]\leq \frac{C}{(p_c-p)^2}\sum_{3\le n\le N}\left(\frac{\log\log n} n\right)^{(p-1)d/2}.
\end{align}
In particular when $p=1+\frac{2}{d}-\frac{1}{\log N}$ we obtain
\begin{equation}\label{tobeuzed}
	\sum_{n\leq N}\sum_{x\in \bbZ^d}\bbE\left[\hat W_n^{\beta_c}(x)^p\right]\leq C (\log \log N) (\log N)^3.
\end{equation}

\end{proposition}

\subsection{A decomposition of polymer paths in the bulk}
Both Propositions~\ref{ptop1} and \ref{bestpropz} are based on a path decomposition, which we now explain. Recall the content of Section~\ref{spreprezent}.

\medskip We let $\tilde W^{\beta}_n$ denote the partition function constructed with environment $\tilde \go(\go,\hat \go,\bar X)$. We also define $\tilde W^{\beta}_n(\cdot)$ as a measure on random walk trajectories
\begin{equation}\begin{split}
  \tilde  W^{\beta}_n&:= E\left[ \exp\left(\sum^n_{k=1} (\beta \tilde \go_{k,X_k}-\gl(\beta))\right) \right],\\
   \tilde  W^{\beta}_n(A)&:= E\left[ \exp\left(\sum^n_{k=1} (\beta \tilde \go_{k,X_k}-\gl(\beta))\right)\ind_A(X)\right].
  \end{split}
\end{equation}

For probability measures $\mu$ and $\nu\in\cM_1(\Z^d)$, we also consider the (restricted) partition function with initial distribution $\mu$ and trajectories reweighted according to $\nu(\cdot- \bar X_n)$ at the end point,
\begin{equation}
	\tilde  W^{\beta,\mu}_n(A,\nu):= E_\mu\left[ \exp\left(\sum^{n-1}_{k=1}(\beta \tilde \go_{k,X_k}-\gl(\beta))\right)\ind_A(X)\nu(X_n-\bar X_n)\right].
\end{equation}
The role of $\nu$ can be considered as an ``end-point distribution'' for the partition function. We drop $A$ and $\mu$ from the notation if either is trivial.
The reason for shifting the distribution by $\bar X_n$ and stopping the sum at $n-1$ can be illustrated by the following symmetry property
\begin{equation}\label{sumetry}
\tilde  W^{\beta,\mu}_n(\nu)\stackrel{(d)}{=} \tilde  W^{\beta,\nu}_n(\mu)
\end{equation}
Using Theorem~\ref{sizebth} and more precisely \eqref{pointopointversion}, we can write the point-to-point partition function in several ways:
\begin{equation}\label{several}
\sum_{x\in \bbZ^d }\bbE[\hat W_n(x)^{p}]=   \bbE \otimes \hat \bbE\otimes \bar \bE[\tilde  W_n({X_n =\bar X_n})^{q}]=e^{\gl(p\beta)-p\gl(\beta)}\bbE\otimes \hat \bbE\otimes \bar \bE [\tilde  W_n(\delta_{0})^{q}]
\end{equation}
where $q=p-1$.
For notational simplicity in the remainder of the proof we write $\tilde \bbP:= \bar P\otimes \bbP \otimes \hat \bbP$.
Let us mention a fact that is going to be useful in our proof: spreading-out the initial and end point only lower the value of the moments of the partition function.
\begin{lemma}\label{maxwithdelta}
For any $q>0$ and $\beta>0$  and $n\ge 1$ we have
\begin{equation}\begin{split}
                  \max_{\mu}  \tilde \bbE\left[ (\tilde  W^{\beta,\mu}_n)^{q} \right] &=\tilde \bbE\left[ (\tilde  W^{\beta}_n)^{q} \right],\\
 \max_{\mu,\nu}  \tilde \bbE\left[ \tilde  W^{\beta,\mu}_n(\nu)^{q} \right] &=\tilde \bbE\left[ \tilde  W^{\beta}_n(\delta_{0})^{q} \right].
 \end{split}
\end{equation}
\end{lemma}
\begin{proof}
We provide the details only for the second line, the first being only simpler.
By the definition of the size-biased environment we have (we average over $\go_{n,\cdot}$)
\begin{equation}
\tilde \E\left[\tilde W_{n}^{\beta,\mu}(\nu)^{q}\right]=\sum_{x\in \bbZ^d} \E\left[ \left(\sum_{y,z\in \bbZ^d} \mu(y)\nu(z)\theta_{y} W_{n-1}^{\beta}(X_n=x+z-y)\right)^{q} W_{n-1}^{\beta}(X_n=x)\right].
\end{equation}

Using first H\"older for $\sum_x \bbE$ with exponents $\frac{q+1}{q}$ and $\color{red} q+1$ and then  Jensen for $\sum_{y,z}\mu(y)\nu(z)$
 we obtain that
 \begin{equation}
  \tilde \E\left[\tilde W_{n}^{\beta,\mu}(\nu)^{q}\right]\le
  \sum_{x\in \bbZ^d} \E\left[W_{n-1}^{\beta}(X_n=x)^{q+1}\right],
 \end{equation}
 which is the desired result.
\end{proof}

 \medskip For the need of this proof, we also define a reversed partition function starting from an arbitrary point of space and time.
For $0\le n<j$ we set
\begin{equation}\label{reverse_part}\begin{split}
   \tilde  W^{\beta,\leftarrow}_n(j,x)&:= E\left[ \exp\left(\sum^n_{k=1} (\beta \tilde \go_{j-k,x-X_k}-\gl(\beta))\right) \right],\\
    \tilde  W^{\beta,\leftarrow}_n(j,\nu)&:=\sum_{x\in \bbZ^d}\nu(x-\bar X_{j})\tilde  W^{\beta,\leftarrow}_n(j,x)
\end{split}\end{equation}
We add a star superscript for the running maximum over times $0,...,n$. To justify the choice of using $\nu(x-\bar X_j)$ rather than $\nu(x)$ above, we let the
 reader check that the above definition implies that  for any $j\ge 1$
\begin{equation}\label{timereversal}
\left(\tilde  W^{\beta,\leftarrow}_n(j,\nu)\right)_{n\ge 0} \stackrel{(d)}{=}\left( \tilde W^{\beta,\nu}_n\right)_{n\ge 0}
\end{equation}
{\color{red}(where we have extended the environment to negative times)} and furthermore that
\begin{equation}\label{independence}
 j>n+m  \quad \Longrightarrow \quad  \tilde  W^{\beta,\leftarrow}_m(j,\nu)  \quad \text{ and } \quad  \tilde  W^{\beta,\mu}_n \text{ are independent under $\tilde \bbP$}.
\end{equation}


\medskip We choose $L$ which is such that both $L$ and $n/L$ diverge as $n\to \infty$. We assume for notational simplicity that $\frac{n}{2L}$ is an integer. The parameter $\delta$ will be chosen small later in the proof and we assume this is done in  such a way that $\delta L$ is also integer.
For a given realization of $\bar X$,  for $j\in \lint 1,n/L\rint$, we define the following events
\begin{equation}\begin{split}
\collHit{j}(\bar X)&:= \left\{ \exists k\in ((j-\delta)L,jL],\ X_k= \bar X_k\right\},\\
\collMiss{j}(\bar X)&:= \{\forall k\in ((j-\delta)L,jL],\ X_k\ne \bar X_k\},\\
\collHit{J}&:=\bigcap_{j\in J}\collHit{j}(\bar X),\\
\collMisset{J}&:=\bigcap_{j\in \lint 1,n/L\rint \setminus J}\collMiss{j}(\bar X).
\end{split}\end{equation}
The path space $\Omega$ can be partitioned in the following way
\begin{align*}
\Omega=\bigcup_{J\subseteq\lint1,n/L\rint} \collHit{J}\cap\collMisset{J}
\end{align*}
We then group the events according to whether or not $|J|$ covers half of the coordinates.
\begin{align*}
\collFew&=\collFew(\bar X)=\bigcup_{J\subseteq\lint1,n/L\rint\colon |J|\leq \frac{n}{2L}} \collHit{J}\cap \collMisset{J},\\
\collMany&=\collMany(\bar X)=\Omega\setminus\collFew.
\end{align*}
In words, $\collMany$ is the event that collisions between the polymer $X$ and the spine $\bar X$ are frequent. We now state two results that quantify the cost of having many collisions (Lemma~\ref{expodek}) and the benefit of knowing that collision-free intervals are common (Lemma~\ref{boundonb}). The results are formulated with general initial and terminal conditions $\mu$ and $\nu$, with the latter shifted around $\bar X_n$, which means we allow some freedom for how the polymer endpoints are distributed around the spine endpoints. This is mainly technical and will only be useful in the proof of Proposition~\ref{bestpropz}, while for Proposition~\ref{ptop1} it is enough to consider the canonical choice $\mu=\nu=\delta_0$ (recalling \eqref{several}).

\begin{lemma}\label{expodek}
 For $\delta$ sufficiently small and $L\ge L_0$ sufficiently large, we have for all $\beta\in [\beta_2,\beta_c]$,
\begin{align}
\tilde\bbE \left[ \tilde W_n^{\beta}(\collMany(\bar X))^{\frac{1}{d}}\right] \le e^{-2n/L}.\label{alab_simpler}
\end{align}
Moreover there exists a constant $C>0$ such that under the same assumption
\begin{equation}
 \sup_{\mu,\nu}\tilde\bbE \left[ \tilde W_n^{\beta,\mu}(\collMany(\bar X),\nu)^{\frac{1}{d}}\right] \le C L^{-1/2} e^{-2n/L}.\label{alab_better}
\end{equation}

\end{lemma}
  \begin{lemma}\label{boundonb}
There exists a constant $C$ such that for all $\beta\in [\beta_2, \beta_c]$, $q\in[0,\p(\beta)-1)$, $n$, $L\in\lint 1,n\rint$ and $\delta\in(0,1)$, setting $\eps=\p(\beta)-q-1$,
     \begin{align}
\sup_{\mu,\nu} \tilde\bbE \left[\tilde W^{\beta,\mu}_n(\collFew(\bar X),\nu)^{q}\right] \le C L^{-\frac{qd}{2}}\delta^{-\frac{dq}{2}}\gep^{-2}.\label{partial}
\end{align}
Moreover, for any $q\in[0,1]$ and $M>1$,
\begin{align}
\sup_{\mu,\nu}\tilde  \bbE\left[\1_{\tilde W^{\beta,\mu,\star}_{n-1}\leq M,\, \tilde W^{\beta,\star,\leftarrow}_{n-1}(n,\nu)\leq M} \tilde W^{\beta,\mu}_n(\collFew(\bar X),\nu)^{q}\right] \le C L^{-\frac{qd}{2}}\delta^{-\frac{dq}{2}}M^{2q}.\label{partial_truncated}
\end{align}
  \end{lemma}

\subsection{Proof of Proposition \ref{ptop1}}

First we check that \eqref{dropz02} is valid when $\gep\in (0, \frac{(\log n)^2}{n}]$.
 Indeed from Theorem~\ref{unitheor} we have for any $\gep>0$
 \begin{equation}
   \sum_{x\in \bbZ^d }\bbE[\hat W_n(x)^{p}]\le   \bbE[  ( W^{\beta}_n)^{p} ]  \le C \gep^{-1}
 \end{equation}
and when $\gep\le \frac{(\log n)^2}{n}$ we have for all large $n$
\begin{equation}
 \gep^{-2-\frac{d(p-1)}{2}}(\log \log n)^{\frac{d(p-1)}{2}} n^{-\frac{d(p-1)}{2}}
 \ge \gep^{-2} (\log n)^{-d(p-1)} (\log \log n)^{\frac{d(p-1)}{2}} \ge C \gep^{-1}.
\end{equation}

We  assume that  $\gep\ge \frac{(\log n)^2}{n}$ for the remainder of the proof.
Subadditivity yields
\begin{equation}\label{firstdecompopo}
  \tilde  W_n(\delta_0)^{q}\le \tilde  W_n(\collFew(\bar X),\delta_{0})^{q}
 +\tilde W_n(\collMany(\bar X),\delta_{0})^{q}
\end{equation}

The idea is to use H\"older in \eqref{alab_better} to obtain a bound on  $\tilde \bbE \left[ \tilde W_n(\collMany(\bar X), \delta_{0})^q\right]$, but in order to get the optimal bound we need to do this in two steps.
First
 we let $\gl:= \frac{ d\gep}{(2dq+d\gep-2)}$, which satisfies
 $$(1-\gl)\left(q+\frac{\gep}{2}\right)+ \frac{\gl}{d}= q.$$
Our assumption $\gep\le 1/\log n$ guarantees that for $n$ large
 $\gl\in  [\gep/2, d\gep]$.
We have by H\"older
\begin{equation}\begin{split}\label{ghuip}
&\tilde \bbE \left[ \tilde W_n(\collMany(\bar X),\delta_{0})^{q}\right]\\
&\le \tilde \bbE \left[ \tilde W_n(\collMany(\bar X),\delta_0)^{\frac{1}{d}}\right]^{\gl}\tilde \bbE \left[ \tilde W_n(\collMany(\bar X),\delta_{0})^{q+\frac{\gep}{2}}\right]^{1-\gl}\\
&\le \exp\left(- \frac{n\gep} L \right)\tilde \bbE \left[ \tilde W_n(\delta_0)^{q+\frac \gep 2}\right]^{1-\gl}.
\end{split}\end{equation}
In the first step, we use a suboptimal bound for the second term of \eqref{ghuip} by ignoring the end-point condition. Using Theorem~\ref{sizebth} and Theorem~\ref{unitheor}, there exists a constant $C$ (independent of $\beta$) such that,
\begin{equation}
\tilde \bbE \left[ \tilde W^{\beta}_n(\delta_0)^{q+\frac \gep 2}\right]\le \tilde \bbE \left[ (\tilde W^{\beta}_{{\color{red} n-1}})^{q+\frac \gep 2 }\right] =\bbE \left[ (W^{\beta}_{{\color{red} n-1}})^{p+\frac \gep 2}\right]
\le  C \gep^{-1}\label{firstbound}
\end{equation}
Combining \eqref{firstdecompopo} and \eqref{partial} with the above we obtain ($\delta$ is fixed by Lemma \ref{expodek} and can thus be incorporated in the constant)

\begin{equation}
 \tilde \bbE \left[ \tilde W_n(\delta_0)^{q}\right]
 \le C \left(  L^{-\frac{qd}{2}}\gep^{-2}+  \gep^{-1} \exp\left(- \frac{n \gep} L \right) \right).
\end{equation}
Choosing $L= \frac{\gep n}{K(\log n)}$ -- for $K$ fixed and sufficiently large  -- we obtain that
\begin{equation}
 \tilde \bbE \left[ \tilde W_n(\delta_0)^{q}\right] \le  C n^{-\frac{dq}{2}}\gep^{-2-\frac{dq}{2}}(\log n)^{\frac{dq}{2}}.
\end{equation}
Note that the bound also yields -- since $\gep\le (1/\log n)$ -- for a different $C>0$
\begin{equation}
\tilde \bbE \left[ \tilde W_n(\delta_0)^{q+\frac{\gep}{2}}\right] \le C n^{-\frac{dq}{2}}\gep^{-2-\frac{dq}{2}}(\log n)^{\frac{dq}{2}},
\end{equation}
since replacing $q$ by $q+\gep/2$ in the exponent does not change the quantity by more than a constant.
Using this in place of \eqref{firstbound} in \eqref{ghuip}, we obtain
\begin{equation}
 \tilde \bbE \left[ \tilde W_n(\delta_0)^{q}\right]
 \le C \left(  L^{-\frac{dq}{2}}\gep^{-2} + n^{-\frac{dq}{2}}\gep^{-2-\frac{dq}{2}}(\log n)^{\frac{dq}{2}} \exp\left(- \frac{n \gep} L \right) \right).
\end{equation}
Setting this time $L= \frac{\gep n}{K(\log \log n)}$,  one obtains
\begin{equation}\tag*{\qed}
 \tilde \bbE \left[ \tilde W_n(\delta_0)^{q}\right]\le C n^{-\frac{dq}{2}} \gep^{-2-\frac{dq}{2}} (\log \log n)^{\frac{dq}{2}}.
\end{equation}

\subsection{Proof of Proposition~\ref{bestpropz}}

In order to expose the main idea of the proof, let us first identify a specific point where the previous proof could use an upgrade. In \eqref{ghuip}, when using H\"older inequality, we must take $\lambda$ at most of order $\eps\le \frac 1{\log n}$ because we need to keep the exponent for $\tilde W_n^{\beta_c}(\delta_0)$ under the critical value $p_c-1=\frac{2}{d}$.
 The main additional input in the proof of Proposition~\ref{bestpropz}  is to use a truncation argument that liberates us from this constraint and allows us to consider larger values for $\gl$. We can then exploit the factor $L^{-1/2}$ in \eqref{alab_better} in order to obtain a slightly more precise bound (allowing for values of $\lambda$ which are larger than $\frac 1{\log n}$ makes power correction relevant).

Let us now expose the ``truncation'' proceedure, which can be summarized in the following technical lemma (recall $p_c:=1+\frac{2}{d}$)

\begin{lemma}\label{trunkalemma}
 Fix $M>1$. There exists a constant $C$ such that for every $N\ge1$, $\frac1d<q<p_c-1$,
\begin{align}\label{trunkaprove}
\sum_{1\leq n\leq N}\tilde \E\left[\tilde W_n(\delta_0)^q\right]\leq \frac{C}{(p_c-(1+q))^2} \sum_{1\leq r\leq N} \sup_{\mu,\nu}\tilde\E\left[
	\1_{A_r}
\tilde W^{\beta_c,\mu}_r(\nu)^q\right],
\end{align}
where $A_r=\left\{\tilde W^{\beta_c,\mu,\star}_{r-1}\leq M\ ;\ \tilde W^{\beta_c,\star,\leftarrow}_{r-1}(r,\nu)\leq M\right\}$.
\end{lemma}
The conclusion of Proposition \ref{bestpropz} then follows by showing, for $n\geq 3$,
\begin{align}\label{truncated_p2p}
	\sup_{\mu,\nu}\tilde\E\left[\1_{A_n}\tilde W^{\beta_c,\mu}_n(\nu)^q\right]\leq C\left(\frac{\log \log n}n\right)^{dq/2}.
\end{align}
Let us show how to derive \eqref{truncated_p2p}  before proving Lemma~\ref{trunkalemma}. For simplicity we write $A:=A_n$.
Note that the truncation allows us to consider moments larger than $\frac 2d$. Using Lemma~\ref{boundonb}  together with subadditivity we obtain, for arbitrary $q'\in[\frac 1d,1]$,
\begin{equation}\label{using_boundonb}
	\begin{split}
		\tilde\E\left[\1_A\tilde W^{\beta_c,\mu}_n(\nu)^{q'}\right]&\leq \tilde\E\left[\1_A\tilde W^{\beta_c,\mu}_n(\collFew(\bar X),\nu)^{q'}\right]+\tilde\E\left[\1_A \tilde W^{\beta_c,\mu}_n(\collMany(\bar X),\nu)^{q'}\right]\\
										      &\leq CL^{-\frac{q'd}2}+\tilde\E\left[\1_A \tilde W^{\beta_c,\mu}_n(\collMany(\bar X),\nu)^{q'}\right].
	\end{split}
\end{equation}
As in the proof of Proposition~\ref{ptop1}, we start by deriving a rough a priori bound. Using the truncation and Lemma~\ref{expodek} we have
\begin{align*}
	\tilde\E\left[\1_A \tilde W^{\beta_c,\mu}_n(\collMany(\bar X),\nu)^{q'}\right]&\leq M^{q'-\frac 1d}\tilde\E\left[\tilde W^{\beta_c,\mu}_n(\collMany(\bar X),\nu)^{1/d}\right]\\&\leq C M^{q'-\frac 1d}n^{-1/2}e^{-n/L}.
\end{align*}
Together with \eqref{using_boundonb}, we obtain (dropping the $n^{-1/2}$ factor for now)
\begin{align*}
	\tilde\E\left[\1_A\tilde W^{\beta_c,\mu}_n(\nu)^{q'}\right]\leq C\left(L^{-dq'/2}+e^{-n/L}\right),
\end{align*}
where $C$ has absorbed $\delta$ and $M$.
Setting $L=\frac{n}{K\log n}$ with sufficiently large $K$ gives the rough first bound (which is valid uniformly in $q'\in[\frac 1d,1]$)
\begin{align}\label{apriori_q'}
	\tilde\E\left[\1_A\tilde W^{\beta_c,\mu}_n(\nu)^{q'}\right]\leq C\left(\frac n{\log n}\right)^{-\frac{dq'}2}.
\end{align}
To conclude, set $q'=2q-\frac{1}{d}$.
Combining Cauchy-Schwarz inequality  with Lemma~\ref{expodek} and \eqref{apriori_q'},
\begin{align*}
	&\tilde\E\left[\1_A \tilde W^{\beta_c,\mu}_n(\collMany(\bar X),\nu)^q\right]^2\\
	&\quad\leq \tilde\E\left[\1_A \tilde W^{\beta_c,\mu}_n(\collMany(\bar X),\nu)^{q'}\right]\tilde\E\left[\1_A \tilde W^{\beta_c,\mu}_n(\collMany(\bar X),\nu)^{1/d}\right]\\
										      &\leq C \left(\frac n{\log n}\right)^{- \frac{dq'}2} n^{-\frac 1 2 }e^{-n/L}\\
										      &= C n^{-dq}(\log n)^{dq-\frac{1}{2}} e^{- n/L}.
\end{align*}
Plugging this into \eqref{using_boundonb} (with $q'=q$) gives
\begin{align*}
\tilde\E\left[\1_A\tilde W^{\beta_c,\mu}_n(\nu)^{q}\right]\leq C\left(L^{-\frac{qd}2}+n^{-\frac{dq}2}(\log n)^{\frac{ 2dq-1}{4}} e^{-\frac n {2L}}\right).
\end{align*}
 Choosing $L=\frac{n}{K\log\log n}$ for sufficiently large $K$ shows that the second term is negligible and thus the claim follows. \qed

\begin{proof}[Proof of Lemma \ref{trunkalemma}]


Let $p=1+q$. We fix $M>1$ large and define the measure
\begin{align*}
	\cT^p(t):=\E\left[(W_t^{\beta_c})^p\1_{\exists i\in\N_0\colon \tau_{M^i}=t}\right].
\end{align*}
Here the case $i=0$ adds weight $1$ to $t=0$, since $\tau_{M^0}=0$.
For the total mass of $\cT$, we have
\begin{align}\label{total_mass}
	\sum_t \cT^p(t)\leq1+ \sum_{i=1}^\infty \E\left[(W^{\beta_c}_{\tau_{M^i}})^p\1_{\tau_{M^i}<\infty}\right]\leq1+ C\sum_{i=1}^\infty M^{i(p-p_c)}\leq \frac{C'}{p_c-p},
\end{align}
where we used Proposition~\ref{momentover} and Theorem~\ref{unitheor} for the second inequality and the constant $C'$ is allowed to depend on $M$. Let now
\begin{align*}
	\cI_n:=\sup\left\{i\in\mathbb N_0\colon \sup_{s\leq n}\tilde W^{\beta_c}_s\ge M^i\right\},
\end{align*}
where $\cI_n=0$ if $\tilde W^{\beta_c,\star}_n<M$. Writing $\tilde\tau_u$ for the hitting time of $u$ in the  environment $\tilde\omega$, and
setting $m=n-s$ we have
\begin{align*}
\tilde \bbE\left[	\tilde W^{\beta_c}_{n}(\delta_0)^q\ind_{\{ \tilde\tau_{M^i}=s, \cI_{n-1}=i\}} \ \middle| \ \tilde \cF_s\right]
\le (\tilde W^{\beta_c}_s)^q  \ind_{\{ \tilde\tau_{M^i}=s \}}\sup_{\mu\in \cM_1}\tilde \bbE\left[ \1_{\tilde W^{\beta_c,\mu,\star}_{{ m-1}}\leq M} (\tilde W^{\beta_c,\mu}_{m}(\delta_0))^q\right]
\end{align*}
Indeed  the joint  conditional law of
	$$\big(\tilde W^{\beta_c}_{n}(\delta_0)/ \tilde W^{\beta_c}_{s}, (\tilde W^{\beta_c}_{s+r}/ \tilde W^{\beta_c}_{s})_{r\in \lint 0,m-1\rint} \big)$$
corresponds to that
of $$\big(\tilde W^{(2),\beta_c,\mu}_{m}(\delta_0), (\tilde W^{(2),\beta_c,\mu}_{r})_{r\in \lint 0,m-1\rint} \big)$$
with $\mu=P_s^{\beta_c,\tilde\omega}(X_s-\bar X_s\in\cdot)$
and $\tilde W^{(2)}$ denotes a partition function constructed from an environment $\tilde \go^{(2)}$ which is independent of and has the same distribution as $\tilde \go$.  The last expression depends on $\tilde\cF_s$ only through $\mu$, so taking the supremum removes this dependence.
Furthermore we have  $\max_{r\le m-1}(\tilde W^{\beta_c}_{s+r}/ \tilde W^{\beta_c}_{s})\le M$ on the event $\{\tilde\tau_{M^i}=s, \cI_{n-1}=i\}$
(for otherwise we would have $\cI_{n-1}>i$). Thus, by partitioning according to the value $s$ and absorbing the summation over $i$ into the operator $\cT^p$,
\begin{align*}
	\tilde\E\left[\tilde W^{\beta_c}_{n}(\delta_0)^q\right]\leq \sum_{s+m=n}\cT^p(s)\sup_{\mu\in \cM_1} \tilde\E\left[\1_{\tilde W^{\beta_c,\mu,\star}_{m-1}\leq M}\tilde W^{\beta_c,\mu}_m(\delta_0)^q\right].
\end{align*}
Note that by time-reversal (recall \eqref{sumetry} and \eqref{timereversal}), the expectation can also be written as
\begin{align*}
	\tilde\E\left[\1_{\tilde W^{\beta_c,\star,\leftarrow }_{m-1}(m,\mu)\leq M}\tilde W^{\beta_c}_{m}(\mu)^q\right].
\end{align*}
We now repeat the same truncation argument, which yields (writing again $\mu$ for the initial distribution and $\nu$ for the terminal condition for consistency)
\begin{align*}
	\tilde\E\left[\tilde W^{\beta_c}_{n}(\delta_0)^q\right]\leq \sum_{r+s+t=n}\cT^p(s)\cT^p(t)\sup_{\mu,\nu} \tilde\E\left[
	\1_{A_r}\tilde W^{\beta_c,\mu}_r(\nu)^q\right].
\end{align*}
The desired result (\textit{i.e.} \eqref{trunkaprove}) then follows from a reorganization of the sum and from  \eqref{total_mass}.\end{proof}
%
%

\subsection{Proof of Lemma \ref{expodek}}
Our first step is to prove the following generalization of \eqref{alab_simpler}
\begin{align}
\sup_{\mu}\tilde\bbE \left[ \tilde W_n^{\beta,\mu}(\collMany(\bar X))^{\frac{1}{d}}\right] \le e^{-2n/L}.\label{alabb}
\end{align}
To prove \eqref{alabb}, we first observe that by subadditivity we have
\begin{equation}\label{AAABBB}
 \tilde \bbE\left[\tilde W_n^\mu(\collMany(\bar X))^{\frac{1}{d}} \right]\le  \!\!\!\! \sum_{J \colon  |J|> \frac{n}{2L}} \tilde \bbE\left[\tilde W_n^\mu(\collHit{J}\cap \collMisset{J})^{\frac{1}{d}} \right]\le \!\!\!\! \sum_{J \colon  |J|> \frac{n}{2L}}  \tilde \bbE\left[\tilde W_n^\mu(\collHit{J})^{\frac{1}{d}} \right]
\end{equation}
We proceed with a factorization of the expectation $\tilde \bbE\left[\tilde W_n^\mu(\collHit{J})^{\frac{1}{d}} \right]$. If $A$ is an event depending only on  $(X_k)_{k=1}^a$ and $(\bar X_k)_{k=1}^a$ and  $B$ is an event which is expressed in terms of $(X_{a+j}-\bar X_a)_{j=1}^b$
and $(\bar X_{a+j}-\bar X_a)_{j=1}^b$ (the positions of both walks relative to $\bar X_a$ after time $a$), then using the Markov property for the random walk at time $a$ as well as translation invariance and independence in the environment we obtain
\begin{multline}\label{blockfacto}
 \tilde \bbE\left[  E_\mu\left[ e^{
\sum_{k=1}^{a+b}(\beta\tilde \go_{k,X_k}-\gl(\beta))}\ind_{A\cap B}(X,\bar X)\right]^{1/d}  \ \middle| \ \tilde \cF_a \right]\\ \le     E_\mu\left[e^{ \sum_{k=1}^{a}(\beta\tilde \go_{k,X_k}-\gl(\beta))}\ind_{A}(X,\bar X)\right]^{1/d}  \sup_{\mu'\in \cM_1}
 \tilde \bbE\left[  E_{\mu'}\left[e^{ \sum_{k=1}^{b}(\beta\tilde \go_{k,X_k}-\gl(\beta))}\ind_{B}(X,\bar X)\right]^{1/d} \right]
\end{multline}
where $\tilde \cF_n:=\sigma( (\go_{k,x},\hat \go_k,\bar X_k)_{k\le n, x\in \bbZ^d})$ is the natural filtration associated with $\tilde \bbP$.
Note that in the r.h.s.\ there is no need to take the maximum over the value of $\bar X_a$ since it can be moved  back to the origin by translating $\mu'$.
Taking the expectation in \eqref{blockfacto} and iterating the procedure at times which are  multiples of $L$ (starting with $n-L$) we obtain for any $J$ with $|J|\ge n/(2L)$
\begin{multline}\label{zorobol}
  \sup_\mu \tilde \bbE\left[\tilde W_n^\mu(\collHit{J})^{\frac{1}{d}} \right]
  \\
\le \left(\sup_{\nu \in \cM_1}\tilde \bbE \left[ E_{\nu} \left[ e^{
\sum_{k=1}^{L}(\beta\tilde \go_{k,X_k}-\gl(\beta))}\ind_{\{ \exists k\in [(1-\delta)L,L], \ X_k=\bar X_k\}}\right]^{\frac 1d}\right]\right)^{|J|}\sup_{\nu \in \cM_1} \left( \tilde \bbE \left[ (\tilde W^{\beta,\nu}_L )^{\frac 1d} \right]\right)^{n/L- |J|},
\\ \le \left(\sup_{\nu \in \cM_1}\tilde \bbE \left[ E_{\nu} \left[ e^{
\sum_{k=1}^{L}(\beta\tilde \go_{k,X_k}-\gl(\beta))}\ind_{\{ \exists k\in [(1-\delta)L,L], \ X_k=\bar X_k\}}\right]^{\frac 1d}\right]\sup_{\nu \in \cM_1} \tilde \bbE \left[ (\tilde W^{\beta,\nu}_L )^{\frac 1d} \right]\right)^{n/(2L)}.
\end{multline}
For the second term the supremum on $\nu$ is not necessary by Lemma \ref{maxwithdelta}.
Recalling \eqref{AAABBB} and summing over the $J$s  we obtain
\begin{multline}
 \sup_\nu \tilde \bbE\left[\tilde W_n^\nu(\collMany(\bar X))^{\frac{1}{d}} \right]
 \\ \le 2^{n/L}  \left(\sup_{\mu}\tilde \bbE \left[ E_{\mu} \left[ e^{
\sum_{k=1}^{L}(\beta\tilde \go_{k,X_k}-\gl(\beta))}\ind_{\{ \exists k\in [(1-\delta)L,L], \ X_k=\bar X_k\}}\right]^{1/d}\right]\bbE \left[  (W^{\beta}_\infty)^{1+\frac1d} \right]\right)^{n/(2L)}.
\end{multline}
Using convex monotonicity (see Lemma \ref{monoconvex}), we can  replace $\beta$ by $\beta_c$ in the second expectation. We have thus reduced the task to proving
\begin{equation}\label{ttertg}
 \sup_{\mu \in \cM_1(\bbZ^d)}\tilde \bbE\left[ E_{\mu} \left[ e^{
\sum_{k=1}^{L}(\beta\tilde \go_{k,X_k}-\gl(\beta))}\ind_{\{ \exists k\in [(1-\delta)L,L], \ X_k=\bar X_k\}}\right]^{1/d}\right]\le \frac{1}{4 e^4 \bbE \left[  ({W}^{\beta_c}_\infty )^{1+ \frac 1 d} \right] }.
\end{equation}
The proof of the above claim is  similar  in spirit to that of  \cite[Proposition~6]{JL_26}. Setting
\begin{align*}
	\cB_{L,\delta}:= \left\{ X\colon   \max_{k\in  [(1-\delta)L,L] } |X_k-X_L|\ge \delta^{1/4}\sqrt{L}   \right\},
\end{align*}
we have
\begin{equation}\label{3events}
 \left\{ \exists k\in [(1-\delta)L,L], \ X_k=\bar X_k\right\}\subseteq
 \left\{|X_L-\bar X_L|\le 2\delta^{1/4}\sqrt{L} \right\}
 \cup \left\{ X\in \cB_{L,\delta}\right\}\cup  \left\{\bar X\in \cB_{L,\delta}\right\}
\end{equation}
To conclude, we are going to show that given $\eta>0$ there exists $\delta_0(\eta)$ such that for all $L\ge L_0(\eta)$, $\delta\le \delta_0(\eta)$ and all $\beta\le \beta_c$
\begin{equation}\begin{split}\label{splittin2line}
\sup_{\mu \in \cM_1(\bbZ^d)}\tilde \bbE\left[ E_{\mu} \left[ e^{
\sum_{k=1}^{L}(\beta\tilde \go_{k,X_k}-\gl(\beta))}\ind_{\{ X\in \cB_{L,\delta}\}\cup \{ \bar X\in \cB_{L,\delta} \}}\right]^{1/d}\right]&\le  \eta,\\
\sup_{\mu \in \cM_1(\bbZ^d)}\tilde \bbE\left[ E_{\mu} \left[ e^{
\sum_{k=1}^{L}(\beta\tilde \go_{k,X_k}-\gl(\beta))}\ind_{\left\{|X_L-\bar X_L|\le 2\delta^{1/4}\sqrt{L}\right\}}\right]^{1/d}\right]&\le\eta.
\end{split}
\end{equation}
Using subadditivity, we decompose the quantity  \eqref{ttertg} into three contributions corresponding to the events in the r.h.s.\ of \eqref{3events}. Using Theorem~\ref{sizebth},  we have
\begin{equation}
 \tilde \bbE\left[ E_{\mu} \left[ e^{
\sum_{k=1}^{L}(\beta\tilde \go_{k,X_k}-\gl(\beta))}\ind_{\{X\in \cB_{L,\delta}\}}\right]^{1/d}\right]
=\bbE\left[W^{\beta}_L W^{\beta,\mu}_L(\cB_{L,\delta})^{1/d} \right]
\end{equation}
We can then use H\"older's inequality and the monotonicity of moments in $\beta$ to obtain
\begin{equation}\begin{split}
	\bbE\left[W^{\beta}_L W^{\beta,\mu}_L(\cB_{L,\delta})^{1/d} \right]  &\le \bbE\left[ \left(W^{\beta}_L\right)^{\frac{d}{d-1}}\right]^{\frac{d-1}{d}} \bbE\left[ W^{\beta,\mu}_L(\cB_{L,\delta})\right]^{\frac 1d}
\le \bbE\left[ \left(W^{\beta_c}_L\right)^{\frac{d}{d-1}}\right]^{\frac{d-1}{d}} P(\cB_{L,\delta})^{\frac{1}{d}}.
\end{split}\end{equation}
We have used that $P(\cB_{L,\delta})= P_{\mu}(\cB_{L,\delta})$. 
Moreover, using again H\"older and then Lemma \ref{maxwithdelta} and monotonicity in $\beta$
\begin{multline}
 \tilde\E\left[(\tilde W_L^{\beta,\mu})^{\frac 1d}\mathbf1_{\{\bar X\in\cB_{L,\delta}\}}\right]
 \le \tilde\E\left[(\tilde W_L^{\beta,\mu})^{\frac1{d-1}}\right]^{\frac{d-1}d}
 P(\cB_{L,\delta})^{\frac 1d}\\ \le \tilde\E\left[(\tilde W_L^{\beta})^{\frac 1 {d-1}}\right]^{\frac{d-1}d} P(\cB_{L,\delta})^{\frac 1d}\le  \E\left[(W_L^{\beta_c})^{\frac d {d-1}}\right]^{\frac{d-1}d} P(\cB_{L,\delta})^{\frac 1d}
\end{multline}
Overall, 
\begin{equation}
  \sup_{\mu \in \cM_1(\bbZ^d)}\tilde \bbE\left[ E_{\mu} \left[ e^{
\sum_{k=1}^{L}(\beta\tilde \go_{k,X_k}-\gl(\beta))}\ind_{\{ X\in \cB_{L,\delta}\}\cup  \{\bar X\in \cB_{L,\delta} \}}\right]^{1/d}\right]\le C  P(\cB_{L,\delta})^{\frac{1}{d}}.
\end{equation}
This yields the first line of \eqref{splittin2line} after taking $\delta$ sufficiently small.
For the other line, we need to get rid of $\bar X$ in the event before we can apply the spine representation (Theorem~\ref{sizebth}). Setting $r= 2\delta^{1/4}\sqrt{L}$ we have
\begin{equation}
 E_{\mu} \left[ e^{
\sum_{k=1}^{L}(\beta\tilde \go_{k,X_k}-\gl(\beta))}\ind_{\{ |X_L-\bar X_L|\le r\}}\right]\le \max_{z\in \bbZ^d} E_{\mu} \left[ e^{
\sum_{k=1}^{L}(\beta\tilde \go_{k,X_k}-\gl(\beta))}\ind_{\{|X_L-z|\le r\}}\right]
\end{equation}
Using the spine representation first and then H\"older, we have
\begin{multline}
 \tilde \bbE\left[\left(\max_{z\in \bbZ^d} E_{\mu} \left[ e^{
\sum_{k=1}^{L}(\beta\tilde \go_{k,X_k}-\gl(\beta))}\ind_{\{|X_L-z|\le r\}}\right]\right)^{1/d}\right]\\
\le  \bbE\left[ (W^{\beta}_L)^{1+\frac{1}{d}}\right]^{\frac{d}{1+d}}
\bbE\left[ \left(\max_{z\in \bbZ^d} E_{\mu} \left[ e^{
\sum_{k=1}^{L}(\beta\go_{k,X_k}-\gl(\beta))}\ind_{\{|X_L-z|\le r\}}\right]\right)^{1+\frac 1 d}\right]^{\frac 1 {d+1} }
\end{multline}
The first term in the r.h.s.\ above is bounded by $\bbE\left[ (W^{\beta_c}_\infty)^{1+\frac{1}{d}}\right]^{\frac{d}{1+d}}$.
For the second term we observe that for all $\mu\in \cM_1$ and $\beta\le \beta_c$,
\begin{multline}\label{troppzz}
 \bbE\left[ \left(\max_{z\in \bbZ^d} E_{\mu} \left[ e^{
\sum_{k=1}^{L}(\beta\go_{k,X_k}-\gl(\beta))}\ind_{\{|X_L-z|\le r\}}\right]\right)^{1+\frac 1 d}\right] \\
\le  \bbE\left[ \left(\max_{z\in \bbZ^d} E \left[ e^{
\sum_{k=1}^{L}(\beta_c\go_{k,X_k}-\gl(\beta_c))}\ind_{\{|X_L-z|\le r\}}\right]\right)^{1+\frac 1 d}\right]
\end{multline}
To see this, note first that we can get rid of $\mu$ using the following comparison valid for all positive functions $g$ (using Jensen for the second inequality)
\begin{multline}
 \left(\max_{z\in \bbZ^d} E_{\mu} \left[ g(z,X)\right]\right)^{1+\frac 1 d}\le \left(\sum_{y\in \bbZ^d} \mu(y)  \max_{z_y\in \bbZ^d} E_y \left[ g(z_y,X)\right]\right)^{1+\frac 1 d}
\\ \le \sum_{y\in \bbZ^d} \mu(y)  \left(  \max_{z_y\in \bbZ^d} E_y \left[ g(z_y,X)\right]\right)^{1+\frac 1 d}.
\end{multline}
Furthermore, in our use case translation invariance yields
\begin{align*}
	\bbE\left[\left(\max_{z_y}E_y \left[ g(z_y,X)\right]\right)^{1+\frac 1 d}\right]=
	\bbE\left[\left(\max_{z}E \left[ g(z,X)\right]\right)^{1+\frac 1 d}\right].
\end{align*}
To replace $\beta$ by $\beta_c$, we observe that for a fixed coordinate $(k,x)$ and a fixed $z$, $$E[ e^{\sum_{k=1}^{L}(\beta\go_{k,X_k}-\gl(\beta))}\ind_{\{|X_L-z|\le r\}}]^{1+\frac{1}{d}}$$ is a convex function of $\zeta_{\beta}(k,x)=e^{\beta\go_{k,x}-\lambda(\beta)}$ and thus
\begin{equation}
\zeta_\beta(k,x)\mapsto\max_{z\in \bbZ^d} E \left[ e^{\sum_{k=1}^{L}(\beta\go_{k,X_k}-\gl(\beta))}\ind_{\{|X_L-z|\le r\}}\right]^{1+\frac{1}{d}}
\end{equation}
is also convex. Hence, using convex monotonicity (see Section~\ref{convexord}) to successively replace $\zeta_{\beta}(k,x)$ by $\zeta_{\beta_c}(k,x)$ at all coordinates $(k,x)$, we have
\begin{equation}
 \bbE\left[ \left(\max_{z\in \bbZ^d} W^{\beta}_L(|X_L-z|\le r)\right)^{1+\frac 1 d}\right]
\le
 \bbE\left[ \left(\max_{z\in \bbZ^d} W^{\beta_c}_L(|X_L-z|\le r)\right)^{1+\frac 1 d}\right].
\end{equation}

This concludes the proof of  \eqref{troppzz} which yields
\begin{multline}
\sup_{\mu \in \cM_1(\bbZ^d)}\tilde \bbE\left[ E_{\mu} \left[ e^{
\sum_{k=1}^{L}(\beta\tilde \go_{k,X_k}-\gl(\beta))}\ind_{\left\{|X_L-\bar X_L|\le 2\delta^{1/4}\sqrt{L}\right\}}\right]^{1/d}\right]\\  \le
\bbE\left[ (W^{\beta_c}_\infty)^{1+\frac{1}{d}}\right]^{\frac{d}{1+d}} \bbE\left[ \max_{z\in \bbZ^d} W^{\beta_c}_L(|X_L-z|\le r)^{1+\frac 1 d}\right]^{\frac 1 {1+d}}.
\end{multline}
The Central Limit Theorem \cite[Theorem~1.2]{CY06} at $\beta=\beta_c$ yields (recall $r=2\delta^{1/4} \sqrt{L}$)
\begin{equation}\label{CLT}
\lim_{L\to \infty}\max_{z\in \bbZ^d}  P^{\beta_c}_L(|X_L-z|\le r)
= \bP\left( |\cN_d(0,1/d)|\le 2\delta^{1/4}\right)
\end{equation}
(to get rid of the max in \eqref{CLT} we take $z_L$ to be a sequence of maximizer and after extracting a subsequence, we may assume that either $z_L/\sqrt{L}$ converges or $|z_L| L^{-1/2}\to \infty$).
Then we use the dominated convergence (with $(W_\infty^{\beta_c,\star})^{1+\frac 1d}$ to ensure domination)
and obtain
\begin{equation}
 \lim_{L\to \infty} \bbE\left[ \max_{z\in \bbZ^d}  W^{\beta_c}_L(|X_L-z|\le r)^{1+\frac{1}{d}} \right]= \bbE\left[(W^{\beta_c}_\infty)^{1+\frac{1}{d}} \right]
 \bP\left( |\cN_d(0,1/d)|\le 2\delta^{1/4}\right)^{1+\frac 1d}.
\end{equation}
Since the r.h.s.\ can be made arbitrarily small, this concludes the proof of \eqref{splittin2line}.

\medskip

Finally let us now explain how to adapt the above argument to prove  \eqref{alab_better}.
The iteration in \eqref{zorobol} is still valid but we keep the terminal measure $\nu$ for the last block.
More precisely,
\begin{multline}
  \sup_{\mu,\nu} \tilde \bbE\left[\tilde W_n^\mu(\collHit{J},\nu)^{\frac{1}{d}} \right]
\le \left(\sup_{ \mu \in \cM_1}\tilde \bbE \left[ E_{\mu} \left[ e^{
\sum_{k=1}^{L}(\beta\tilde \go_{k,X_k}-\gl(\beta))}\ind_{\{ \exists k\in [(1-\delta)L,L], \ X_k=\bar X_k\}}\right]^{\frac 1d}\right]\right)^{\frac{n}{2L}-1} \\ \times \sup_{ \mu\in \cM_1} \left( \tilde \bbE \left[ (\tilde W^{\beta,\mu}_L )^{\frac 1d} \right]\right)^{ \frac{n}{2L}} \times \sup_{\mu,\nu} \tilde \bbE\left[
\tilde W_L^\mu(\nu)^{\frac{1}{d}}\right]
\end{multline}
The ``$-1$'' in the first exponent reflects that we have considered the worse possible case which is $n/L\in J$. Summing over $J$, using subadditivity and \eqref{ttertg}, and taking away the suprema in the other terms using  Lemma~\ref{maxwithdelta}, we obtain
\begin{equation}
 \sup_{\mu,\nu} \tilde \bbE\left[\tilde W_n^\mu(\collMany(\bar X),\nu)^{\frac{1}{d}} \right] \le   4e^{-4 \left(\frac{n}{2L}-1 \right)}  \bbE\left[ (W_L)^{1+\frac{1}{d}}\right]\tilde \bbE\left[
\tilde W_L(\delta_0)^{\frac{1}{d}}\right]
\le C  e^{-\frac{2n}{L}} L^{-1/2}.
\end{equation}
where the last inequality follows from \eqref{several} and Proposition~\ref{localCLT}.
\qed

\subsection{Proof of Lemma \ref{boundonb}}
Let us introduce the probabilities  $(p_j)_{j\in \lint 1,n/L\rint}$ by setting
\begin{align*}
p_j:=\frac{\tilde W_n^{\beta,\mu}(\collMiss{j}(\bar X)\cap \collFew(\bar X),\nu)}{\tilde W_n^{\beta,\mu}(\collFew(\bar X),\nu)}.
\end{align*}
Let $G(\tilde\omega,\bar X,\mu,\nu)=\{j\in\lint 1,n/L\rint\colon p_j\geq  \frac 13\}$ and note that, from the definition, $\sum_{j=1}^{n/L}p_j\geq \frac{n}{2L}$. Hence $|G|\geq \frac{n}{6L}$. Note that if $j\in G$, then by the definition
\begin{align*}
\tilde W_n^{\beta,\mu}(\collFew(\bar X),\nu)\leq 3\tilde W_n^{\beta,\mu}(\collMiss{j}(\bar X),\nu),
\end{align*}
thus
\begin{equation}\label{plug_here}
\begin{split}
	\tilde W^{\beta,\mu}_n(\collFew(\bar X),\nu)^{q}&=\frac 1{|G|}\sum_{j\in G}\tilde W^{\beta,\mu}_n(\collFew(\bar X),\nu)^{q}\\
	&\leq \frac{6\times3^qL}{n}\sum_{j=1}^{n/L}\tilde W_n^{\beta,\mu}(\collMiss{j}(\bar X),\nu)^q.
\end{split}
\end{equation}
Next we perform a partial annealing, that is to say we apply Jensen (recall that $q\le 1$) for the average w.r.t.\ the variables $\go_{k,x}$ for $k\in ((j-\delta)L,jL]$.
As a direct consequence of the definitions we have
$$X\in \collMiss{j}(\bar X)  \quad \implies\quad  \forall k\in ((j-\delta)L,jL], \  \tilde \go_{k,X_k}= \go_{k,X_k}.$$
 This yields
\begin{equation}\label{Jenson}
 \bbE\otimes\hat \bbE\left[ \tilde W_n^{\beta,\mu}(\collMiss{j}(\bar X),\nu)^q \right]
\le \bbE \otimes\hat\bbE \left[ E_\mu\left[e^{\sum_{k\in \lint 1,n-1\rint\setminus ((j-\delta)L,jL] }(\beta\tilde \go_{k,X_k}-\gl(\beta)) } \nu(X_n-\bar X_n) \right]^{q}\right].
\end{equation}
On the r.h.s.\ we have furthermore dropped the indicator function $\ind_{\collMiss{j}(\bar X)}$, which played its part already. If the left-hand side contains the indicator function from \eqref{partial_truncated}, we can first replace it by a weaker constraint before applying Jensen and obtain
\begin{multline}\label{Jenson2}
 \bbE\otimes\hat \bbE\left[ \1_{\tilde W^{\beta,\mu,\star}_{n-1}\leq M,\, \tilde W^{\beta,\star,\leftarrow}_{n-1}(n,\nu)\leq M}\tilde W_n^{\beta,\mu}(\collMiss{j}(\bar X),\nu)^q \right]\\
\le \bbE \otimes\hat\bbE \left[\ind_{\tilde W^{\beta,\mu}_{(j-\delta)L}\leq M, \tilde W^{\beta,\leftarrow}_{n-jL-1}(n,\nu)\leq M} E_\mu\left[e^{\sum_{k\in \lint 1,n-1\rint\setminus ((j-\delta)L,jL] }(\beta\tilde \go_{k,X_k}-\gl(\beta)) }  \nu(X_n-\bar X_n) \right]^{q}\right].
\end{multline}
Next, we observe that decomposing over the positions at time $(j-\delta)L$ and $jL$ and using the Markov property for the random walk we have
\begin{multline}
	E_\mu\left[e^{\sum_{k\in \lint 1,n-1\rint\setminus ((j-\delta)L,jL] }(\beta\tilde \go_{k,X_k}-\gl(\beta) )}\nu(X_n-\bar X_n)\right]\\
=\sum_{x,y\in \bbZ^d}E_\mu\left[e^{\sum_{k=1}^{(j-\delta)L}(\beta\tilde \go_{k,X_k}-\gl(\beta))}\ind_{\{X_{(j-\delta)L}=x\}}\right]
P(X_{\delta L}=y-x)\\
\times E\left[e^{\sum_{k=1}^{n-jL-1}(\beta\tilde \go_{k+jL,X_k+y}-\gl(\beta))}\nu(X_{n-jL}-\bar X_n+y)\right]\\
\le \tilde W^{\beta,\mu}_{(j-\delta)L} \max_{z\in \bbZ^d} P(X_{\delta L}=z)  \tilde  W^{\beta,\leftarrow}_{n-jL-1}(n,\nu)
\end{multline}
where the last line is obtained by taking the maximum over $x$ and $y$. From a standard random walk estimate we obtain $\max_{z\in \bbZ^d} P(X_{\delta L}=z)\leq C(\delta L)^{-\frac{d}{2}}$. Now \eqref{partial_truncated} follows by combining this with the last two estimates.

\medskip It remains to prove the untruncated bound \eqref{partial}. Taking the last bound to the power $q$ and taking expectation with respect to $\tilde \bbE$,  and then using independence and symmetry (recall \eqref{timereversal} and \eqref{independence}) we obtain
\begin{equation}\begin{split}
 \tilde \bbE\left[\tilde W^{\beta,\mu}_n(\collMiss{j}(\bar X),\nu)^q \right]
  &\le C(\delta L)^{-\frac{dq}{2}}\tilde\bbE\left[(\tilde W_{(j-\delta)L}^{\beta,\mu})^q \tilde W^{\beta,\leftarrow}_{n-jL-1}(n,\nu)^q\right]\\
  &= C(\delta L)^{-\frac{dq}{2}}\tilde\bbE\left[(\tilde W_{(j-\delta)L}^{\beta,\mu})^q\right] \tilde \bbE\left[ (\tilde W^{\beta,\nu}_{n-jL-1})^q\right]\\
  &\le C(\delta L)^{-\frac{dq}{2}} \bbE\left[(W_{\infty}^{\beta})^{1+q}\right]^2.
  \end{split}
\end{equation}
and we can conclude using \eqref{plug_here}, Lemma~\ref{maxwithdelta} and Theorem \ref{unitheor}.\qed

\section{Lower bounds on $R^{\beta}_N(\eta)$}\label{lower_RN}

\subsection{Proofs for the lower bounds in Theorems~\ref{pandq} and~\ref{pandqcrit}}

Our proof relies on first establishing lower bounds on $R_N$ at $\beta_c$ and in subcritical range $\beta\in (0,\beta_c)$. Let us start at criticality. As a direct consequence of Proposition \ref{ptop1}, we obtain the following.

\begin{proposition}\label{RN_lower}
There exist $\eta,c>0$ such that for every $n\ge 4$, $R^{\beta_c}_n(\eta)\ge \frac{ c\log n}{\log \log n}$.
\begin{align}\label{slightly_below_pc}
\E\left[(W_n^{\beta_c})^{1+\frac 2d-\frac 1{\log n}}\right]\geq \frac{c\log n}{\log \log n}.
\end{align}
\end{proposition}

The inequality \eqref{slightly_below_pc} is not necessary for the proof of Theorem \ref{pandqcrit} but has an important role in the proof of Proposition \ref{neufcat}.
In subcritical weak disorder, $\beta\in (0,\beta_c)$, we need a more technical argument to avoid introducing logarithmic correction terms.
\begin{proposition}\label{lowerRnoncrit}
If $p>  1+ \frac{2}{d}$, there exist $\eta,c>0$ such that $R^{\beta_p}_n(\eta)\ge c n^{\kappa(p)\wedge 1} (\log n)^{-\ind_{\kappa(p)=1}}$.
\end{proposition}
The desired lower bounds are then derived using Proposition \ref{onemoreprop}.

\begin{proof}[Proof of the lower bounds in Theorems~\ref{pandq} and~\ref{pandqcrit}]
Let us supress integer rounding for better readability. By \eqref{critifp}, $\tf(q,\beta_p)\ge 1/(CN)$ whenever
\begin{align*}
	C/R_N^{\beta_p}(\eta)\le q-p.
\end{align*}
For $p>p_c$, Proposition~\ref{lowerRnoncrit} gives this with $N=A(q-p)^{-1/(\kappa(p)\wedge1)}$ if $\kappa(p)\ne1$, and $N= A|\log(q-p)|/(q-p)$ if $\kappa(p)=1$.
For $p=p_c$, we take $N=\exp(A|\log(q-p_c)|/(q-p_c))$ by Proposition~\ref{RN_lower}. Taking $A$ sufficiently large gives the claimed bounds.
\end{proof}

\subsection{Proof of Proposition~\ref{RN_lower}}

Fix $K$ large and, for $n$ large enough, let $\beta=\beta_n$ be such that $p^*(\beta_n)=1+\frac{2}{d}+\frac{K \log\log n }{\log n}$ (this is possible since $\p$ is continuous in $[\beta_2,\beta_c]$ by \cite[Corollary~1.4(iii)]{J_JEMS} and \cite[Corollary~2.11]{JL_CIMP}).
	We set $\gep_m=\frac{1}{\log m}$, $p_{n,m}=p^*(\beta_n)-\gep_m$ and $p_n=p_{n,n}$, so that by H\"older for all $m\geq n$
	\begin{align*}
	\sum_{x\in\bbZ^d}\bbE\left[ \hat W^{\beta_n}_m(x)^{p_{n}}\right]\leq \left(\sum_{x\in\bbZ^d}\bbE\left[ \hat W^{\beta_n}_m(x)^{p_{n,m}}\right]\right)^{\lambda},
	\end{align*}
	where $\lambda=\frac{p_n-1}{p_{n,m}-1}\in(0,1]$. Thus, applying \eqref{dropz02}, we obtain that for $m> n$ and $n$ large enough, using $p_n-1=\lambda(p_{n,m}-1)$ and $p_n\to 1+\frac 2d$,
\begin{equation}
\sum_{x\in\bbZ^d}\bbE\left[ \hat W^{\beta_n}_m(x)^{p_{n}}\right]\le C(\log m)^{2\lambda}\left(\frac{\log (m)\log \log m}{m}\right)^{\frac d2(p_n-1)}\leq \frac{(\log m)^4}{m^{\frac d2(p_n-1)}} 
\end{equation}
If $n$ is large enough that $\frac{K\log\log n-1}{\log n}$ is decreasing, we have $m^{-\frac d2(p_n-1)}\leq e^{d/2}m^{-1}(\log m)^{-dK/2}$ and thus, setting $K'= \frac{dK}{2}-4$,
\begin{align*}
\bbP\left(\exists m> n,  \exists x \in \bbZ^d,  \hat W^{\beta_n}_m(x)\ge u\right) &\le  Cu^{-p_n}\left(\sum_{m>n} m^{-1} (\log m)^{-K'}\right)\\
&\le Cu^{-p^*(\beta_n)}\left[ u^{\gep_n} (\log n)^{1-K'} \right].
\end{align*}
If $K'>2$ and $0\leq \log u \le (K'-2)\log n (\log \log n)$ this  -- together with \eqref{unitheor_lower} -- implies that for some $c>0$
\begin{equation}\label{whatwewant}
	\bbP\left(W^{\beta_n,\star}_n\ge u \right) \ge \bbP\left(\hat W^{\beta_n,\star}_n\ge u \right) \ge c  u^{-p^*(\beta_n)}.
\end{equation}
Using Doob's inequality and integrating \eqref{whatwewant} between $u=1$ and $e^{(K'-2)\log(n)\log\log n}$ we obtain, with $q_n=1+\frac 2d-\frac 1{\log n}$,
\begin{equation}\label{fuio}
\left(\frac{q_n}{q_n-1}\right)^{q_n} \bbE\left[\left( W^{\beta_n}_n\right)^{q_n}\right]\ge
   \bbE\left[\left( W^{\beta_n,\star}_n\right)^{q_n}\right]\ge   \bbE\left[\left(\hat W^{\beta_n,\star}_n\right) ^{q_n}  \right] \ge  \frac{c\log n}{\log \log n},
\end{equation}
Finally, using convex comparison we obtain (for another $c>0$)
\begin{equation}
\bbE\left[\left( W^{\beta_c}_n\right)^{q_n}\right]\ge\bbE\left[\left( W^{\beta_n}_n\right)^{q_n}\right]\ge  \frac{c\log n}{\log \log n}.
\end{equation}
The bound on $R_n^{\beta_c}(\eta)$ now follows from \eqref{critipower} and monotonicity of the $L^q$ norms.

\subsection{Proof of Proposition~\ref{lowerRnoncrit}}

The proof relies on the following key lemma proved in the next subsection. This result provides one of the bounds used in the pinning model heuristic in Section~\ref{first_pinning}.

\begin{lemma}\label{imporant}
There exists $C>0$ (depending on $p$) such that for every $N\ge1$, $\mu\in\cM_1$, $u\in (0,1]$ and $a\in (1,e]$,
\begin{equation}\label{submu}
\sum_{n\geq N} \bbP\left(\tau^\mu_a>N\ ; \ \exists x, \hat W^{\mu,\beta_p}_n(x)\geq u\right)\leq Cu^{-p}N^{-\kappa(p)}.
\end{equation}
\end{lemma}

Let us see how the lemma is applied first.
\begin{proof}[Proof of Proposition \ref{lowerRnoncrit}]
It is enough to prove that for $t\in\bbN$ with $t\le  c  n^{\kappa(p)\wedge 1} (\log n)^{-\ind_{\kappa(p)=1}}$ we have 
\begin{equation}\label{aproove}
\bbP\left(\tau_{e^t}\le n\right) \ge \eta e^{-pt},
\end{equation}
and for this we use \eqref{submu} in order to control the distribution of the increments of $\tau_u$. More precisely, combining Theorem~\ref{unitheor}, Proposition~\ref{momentover} and \eqref{localiza}, we have
\begin{equation}\label{dflsd}
  \bbP\left(\tau_{e^{t}}<\infty \ ; \ \|\mu_{\tau_{e^{t}}}\|_{\infty}\ge \delta \right)\ge c e^{-tp}.
\end{equation}
We prove that for integers $1\le s\le t$
\begin{equation}\label{increbounds}
 \bbP\left( \tau_{e^{s}}- \tau_{e^{s-1}}>N \ ; \ \tau_{e^{t}}<\infty \ ; \ \|\mu_{\tau_{e^{t}}}\|_{\infty}\ge \delta \right)\le C  N^{-\kappa(p)} e^{-t p}.
\end{equation}
Let us explain how we can conclude from \eqref{dflsd}--\eqref{increbounds}.
Set $\Delta_s := \tau_{e^{s}}- \tau_{e^{s-1}}$ and note that
\begin{equation}\label{tailoninc}
   \bbP\left( \Delta_s >N       \ \middle| \    \ \tau_{e^{t}}<\infty \ ; \ \|\mu_{\tau_{e^{t}}}\|_{\infty}\ge \delta          \right)\le \frac{C}c N^{-\kappa(p)} .
\end{equation}
If $\kappa(p)>1$, the above implies that
\begin{equation}
	\bbE\left[  \Delta_s      \middle|  \ \tau_{e^{t}}<\infty \ ; \ \|\mu_{\tau_{e^{t}}}\|_{\infty}\ge \delta          \right]\le  C',
\end{equation}
and thus 
\begin{equation}
    \bbE\left[  \tau_{e^t}      \middle|    \ \tau_{e^{t}}<\infty \ ; \ \|\mu_{\tau_{e^{t}}}\|_{\infty}\ge \delta          \right]\le  C''t,
\end{equation}
hence
\begin{equation}\label{ge1}
     \bbP\left[  \tau_{e^t}< 2C'' t     \ \middle| \    \ \tau_{e^{t}}<\infty \ ; \ \|\mu_{\tau_{e^{t}}}\|_{\infty}\ge \delta          \right]\ge  1/2. 
\end{equation}
When $\kappa(p)\le 1$ we set 
 $N_0:= C' t^{\frac{1}{\kappa(p)}} (\log (1+t))^{\ind_{\kappa(p)=1}}$ and note, for $C'$ large enough,
\begin{equation}\label{troz2}
    \bbE\left[\sum^{t}_{s=1} \left(\Delta_s\wedge  N_0\right)      \ \middle| \    \ \tau_{e^{t}}<\infty \ ; \ \|\mu_{\tau_{e^{t}}}\|_{\infty}\ge \delta\right]
    \le  N_0/2.
\end{equation}
Thus, observing that $\tau_{e^t}\wedge N_0 \le \sum^{t}_{s=1} \left(\Delta_s\wedge  N_0\right)$, we have
\begin{equation}\label{le1}
    \bbP\left( \tau_{e^t}< N_0     \ \middle| \    \ \tau_{e^{t}}<\infty \ ; \ \|\mu_{\tau_{e^{t}}}\|_{\infty}\ge \delta\right)\ge  \frac{1}{2}.
\end{equation}
The two equations \eqref{le1} and \eqref{ge1}, together with \eqref{dflsd}, imply \eqref{aproove}.

\medskip To conclude, let us show that \eqref{increbounds} holds. Note that applying the Markov property at time $\tau_{e^{s-1}}$ and considering $\nu:= e^{1-s}\hat W_{\tau_{e^{s-1}}}$ we have
\begin{multline}
 \bbP\left( \tau_{e^{s}}- \tau_{e^{s-1}}>N \ ; \ \tau_{e^{t}}<\infty \ ; \ \|\mu_{\tau_{e^{t}}}\|_{\infty}\ge \delta \right)
 \\
 \le \bbP\left( \tau_{e^{s-1}}<\infty\ ; \ \tau_{e^{s-1}}\ne \tau_{e^s}\right)
\sup_{\nu \colon1\le\|\nu\|_1< e}\bbP\left( \tau^{\nu}_{e}>N \ ; \ \tau_{e^{t-s+1}}^{\nu}<\infty \ ; \ \left \|\mu^\nu_{\tau_{e^{t-s+1}}^\nu}\right\|_{\infty}\ge \delta \right).
\end{multline}
Using Theorem~\ref{unitheor} to bound the first term, it is thus sufficient to show that
\begin{equation} \label{increboundbis}
 \sup_{\nu : 1\le\|\nu\|_1< e}\bbP\left( \tau^{\nu}_{e}>N \ ; \ \tau_{e^{t}}^\nu<\infty \ ; \ \|\mu^{\nu}_{\tau_{e^{t}}^\nu}\|_{\infty}\ge \delta \right)\le C  N^{-\kappa(p)} e^{-t p}.
\end{equation}
To keep the notation light, we suppress the dependence of all partition functions and stopping times on $\nu$ in the proof of \eqref{increboundbis}.

\smallskip Now, when $t=1$, we have as a direct consequence of Lemma~\ref{imporant}
\begin{equation}
 \bbP\left( \tau_{e}\in (N,\infty) \ ;\   \|\mu_{\tau_{e}}\|_{\infty}\ge \delta \right)\le C N^{-\kappa(p)} ,
\end{equation}
where the  the dependence in $\delta$ has been absorbed in the  constant $C$.
The case $t\geq 2$ is more difficult.
The reason is that by Lemma~\ref{imporant}, we have good control on the probability that the point-to-point partition function has a late spike -- that is $\hat W_n(x)\ge \delta$ for some $n\ge N$ with a fixed value of $\delta$ -- but the event $\tau_{e}> N$ can also be realized without localization (in \eqref{localiza} we have only established that at time $\tau_u$ there is a positive probability of being localized). To exclude such behavior, we consider the possibility that the partition function repeatedly grows by a multiplicative factor while staying delocalized
and use Lemma~\ref{imporant} to show that such a behavior is very costly. 

\medskip To implement this strategy, we need to introduce the following definition which will help to identify the stretch where such delocalized growth occurs
(the constant $M$ is going to be large and will be fixed later in the proof). For $k\ge 1$, we set
\begin{equation}\begin{split}
 \hat \sigma_{k}&:= \inf\left\{ n\ge N \colon \|\hat W_n\|_\infty\ge  2^{- M k}  \right\},\\
  \sigma_k&:=\inf\left\{ n \ge \hat \sigma_{k+1}\colon   W_n\ge \left(1+ 2^{-k}\right)\max(e,W_{\hat \sigma_{k+1}})  \right\}.
\end{split}\end{equation}
Note that, for a fixed $N$, $\hat\sigma_k=N$ for all $k$ large enough (whenever $2^{-Mk}\leq \|\hat W_N\|_\infty$). Intuitively, on $\{\sigma_k<\infty\}$, $\sigma_k\leq\hat\sigma_k$ means that starting from time $\hat\sigma_{k+1}$ the partition function has grown by a factor $1+2^{-k}$ while staying delocalized -- meaning  $\|\hat W_{\cdot}\|_{\infty}<2^{-Mk}$ --  up to time $\sigma_k-1$. Of course we have to be mindful of the possibility that $\hat\sigma_k=\hat\sigma_{k+1}$.
We consider the following events
\begin{equation}
A_k:= \left\{  \forall j> k, \    \hat \sigma_j <  \sigma_j  \right\} \cap \{ \tau_e>N \}  \quad  \text{ and } \quad
 B_k:= A_{k} \cap \{  \sigma_k \le    \hat \sigma_k \ ; \ \sigma_k<\infty \}.
\end{equation}
Note that on the event $A_k$ with $k\ge1$  we have by construction
\begin{equation} \label{toutlete}
   \forall t\in   \left[ N, \sigma_k\right),  \quad  W_{t} \le  e \prod^{\infty}_{i=k}\left(1+ 2^{-i} \right) < e^2.
\end{equation}
Indeed if  $t\in [\hat \sigma_{k+1}, \sigma_k)$ letting
$i_0(k):= \min\{i\ge k+1 \ , \ W_{\hat \sigma_i} \le e  \}$ we have
\begin{equation}
 W_t=W_{\hat \sigma_{i_0}} \times \prod_{i=k+1}^{i_0-1}\frac{W_{\hat\sigma_i}}{W_{\hat\sigma_{i+1}}}\times \frac{W_t}{W_{\hat\sigma_{k+1}}}\leq e \prod_{i=k}^\infty \left(1+ 2^{-i}\right)<e^2.
\end{equation}
We can treat the case $t\in [\hat \sigma_{j+1}, \hat \sigma_j)$, $j>k$ similarly.
Note that  \eqref{toutlete} implies that when $t\ge 2$
\begin{equation}
\left\{ \tau_{e}\in (N,\infty] \ ;\  \tau_{e^t}<\infty\right\} = \left(A_0 \cup \bigcup_{k\ge 1} B_k \right) \cap \{\tau_{e^{t}}<\infty \}
\end{equation}
To prove \eqref{increboundbis} we thus only need to establish the following
\begin{equation}\label{increboundcase}\begin{split}
 \bbP\left(A_0 \cap  \{\tau_{e^{t}}<\infty \} \right)&\le C e^{-pt} N^{-\kappa(p)},\\
 \bbP\left(B_k \cap  \{\tau_{e^{t}}<\infty \} \right)&\le C 2^{-k} e^{-pt} N^{-\kappa(p)}.
\end{split}\end{equation}
On the event $A_0$, we have  $\hat \sigma_1<\infty$ and
by \eqref{toutlete} applied to $k=1$ and  $t=\hat\sigma_1$ also  $W_{\hat \sigma_1}<e^2$.
 Thus from Theorem~\ref{unitheor}
\begin{equation}
	\bbP\left(\tau_{e^t} <\infty \ \middle| \ \cF_{\hat \sigma_1} \right)\le C (W_{\hat\sigma_1})^p e^{-pt}\le C' e^{-pt}.
\end{equation}
We can then take the expectation and use Lemma~\ref{imporant} to bound $\bbP(A_0)$,
\begin{multline}
  \bbP\left(A_0 \cap  \{\tau_{e^{t}}<\infty \} \right)\le C e^{-pt} \bbP(A_0)\\\le C e^{-pt}\P\left(\tau_e>N,\exists n\ge N,x\in\bbZ^d,\ \hat W_n(x)\geq 2^{-M}\right)
  \le C' e^{-pt} N^{-\kappa(p)}.
\end{multline}
Now let us prove the second line in \eqref{increboundcase}. Again using Theorem~\ref{unitheor}, we have
\begin{equation}\label{dkpqjd}
	\bbP\left( \{\tau_{e^t} <\infty\} \cap B_k \  \middle| \ \cF_{\sigma_k} \right)\le C (W_{\sigma_k})^p \ind_{B_k} e^{-pt}.
\end{equation}
We use Cauchy-Schwarz to separate the estimate of the moment from the indicator function and then use Proposition \ref{momentover} and Lemma \ref{inispreadlem} to bound each of the two terms. Choosing $M>\frac{4}{\eta}$, we obtain
\begin{multline}\label{supercs}
\bbE\left[ (W_{\sigma_k})^p\ind_{\{\sigma_k\le \hat \sigma_{k}  \ ; \  \sigma_k<\infty \}} \ | \ \cF_{\hat \sigma_{k+1}} \right]
\\
\le  \bbE\left[ (W_{\sigma_k})^{2p}\ind_{\sigma_k<\infty} \ | \ \cF_{\hat \sigma_{k+1}} \right]^{1/2}
\bbP\left[ \sigma_k\le \hat \sigma_{k} \ ; \ \sigma_k<\infty  \ | \  \cF_{\hat \sigma_{k+1}}\right]^{1/2}
\\ \le C \max(e,W_{\hat \sigma_{k+1}})^p 2^{-(Mp+1)k}
\end{multline}
The constant $(Mp+1)$ in the exponent is chosen conveniently for our computation (it can a priori be taken as large as one wishes at the cost of modifying $C$).
 After multiplying by $\ind_{A_k}$ (which is $\cF_{\hat \sigma_{k+1}}$ measurable), and using \eqref{toutlete} for $t=\hat\sigma_{k+1}$ we  obtain that
\begin{equation}
 \bbE\left[ (W_{\sigma_k})^p\ind_{B_k} \ | \ \cF_{\hat \sigma_{k+1}} \right]
 \le C 2^{-(Mp+1) k}\ind_{A_k}.
\end{equation}

 Now using the preceding bound and then Lemma \ref{imporant} we obtain that
\begin{multline}
\bbE\left[ (W_{\sigma_k})^p\ind_{B_k} \right] \le C 2^{-(Mp+1) k}\bbP(A_k) \le C 2^{-(M p+1)k}\bbP(\tau_e>N,\ \hat \sigma_{k+1}<\infty) \\
\le C 2^{-(M p+1)k}\P\left(\tau_e>N\ ; \ \exists n\ge N,x\in\Z^d,\ \hat W_n(x)\geq 2^{-M(k+1)}\right)\le C' 2^{-k} N^{-\kappa(p)}.
\end{multline}
The second line of \eqref{increboundcase} follows by combining  the above with \eqref{dkpqjd}.
\end{proof}

\subsection{Proof of Lemma~\ref{imporant}}
We consider a variant of the point-to-point partition function $\hat W_n^{\mu}(x)$ where the environment is only present within $r= N^{1/4}$ time steps of the two tips $(0,X_0)$ and $(n,x)$
\begin{equation}
\overline W_n^\mu(x):=E_\mu\left[ e^{\sum_{k\in\llbracket 1,r\rrbracket\cup \llbracket n-r+1,n\rrbracket}\left(\beta \go_{k,X_k}-\gl(\beta)\right)  } \ind_{\{X_n=x\}}\right].
\end{equation}
The point is that $\overline W_n^\mu(x)$ provides a good approximation of $\hat W^{\mu}_n(x)$ but since the influence of the environment near the two tips can be factorized it is much easier to deal with. We have
\begin{multline}\label{union_after_factorization}
\bbP\left(\tau^\mu_a>N\ ; \ \exists x, \hat W^{\mu}_n(x)\geq u\right) \\
\le \bbP\left(\tau^\mu_a>N\ ; \ \exists x, \overline W^{\mu}_n(x)\geq u/2\right)+ \bbP\left(\tau^\mu_a>N\ ; \ \exists x,  \hat W^{\mu}_n(x)- \overline W^{\mu}_n(x)\geq u/2\right)
\end{multline}
Let us control first the second term. For any $q\in (1+\frac 2d,p)$ (we fix the value of $q$ at the end of the proof) we have
\begin{equation}\label{viwio}
 \bbP\left(\exists x,  \hat W^{\mu}_n(x)- \overline W^{\mu}_n(x)\geq u/2\right)\le (u/2)^{-q} \sum_{x\in \bbZ^d}
 \bbE\left[ |\hat W^{\mu}_n(x)- \overline W^{\mu}_n(x)|^q \right].
\end{equation}
From Jensen's inequality and translation invariance  we have
\begin{equation}\begin{split}
\sum_{x\in \bbZ^d}
 \bbE\left[ |\hat W^{\mu}_n(x)- \overline W^{\mu}_n(x)|^q \right]&\le
 \sum_{x,y\in \bbZ^d} \mu(y)
 \bbE\left[ |\hat W_n(x-y)- \overline W_n(x-y)|^q \right]\\
 &=\sum_{z\in \bbZ^d} \bbE\left[ |\hat W_n(z)- \overline W_n(z)|^q \right].
 \end{split}\end{equation}
Thus it is enough to bound the r.h.s.\ of \eqref{viwio} in the case $\mu=\delta_0$.
To this end, we express $\hat W_n(x)- \overline W_n(x)$  as a martingale difference by revealing the environment site-by-site:
let $(\cG_i)_{i=0}^T$ be the following filtration: $\cG_0=\sigma(\omega_{i,x}\colon i\leq r\text{ or }i\geq n-r+1)$ and for $k\geq 1$, $\cG_{k}$ are defined by revealing the remaining $T$ sites of $\llbracket r+1,n-r\rrbracket\times \bbZ^d$ which may affect the partition function in increasing lexicographical order (there are only finitely many since the end point is fixed).
Writing $M_k:=\E[\hat W_n(x)|\cG_k]$, we have $M_T=\hat W_n(x)$ and $M_0=\overline W_n(x)$. Thus, by the BDG inequality,
\begin{align*}
\E\left[\left|\hat W_n(x)-\overline W_n(x)\right|^q\right]\leq C_q\E\left[ [M]_T^{q/2} \right].
\end{align*}
where $[M]_T:=\sum_{k=1}^T |M_k-M_{k-1}|^2$.
Then we observe that for $q\le 2$ we have
\begin{equation}
 \E\left[[M]_T^{q/2}\right]\le  \E\left[\sum_{k=1}^T |M_k-M_{k-1}|^q \right]
\end{equation}
while for $q> 2$ we first use H\"older and then BDG in the other direction to get
\begin{equation}\begin{split}
 \E\left[[M]_T^{q/2}\right] &= \sum_{k=1}^T  \E\left[ (M_k-M_{k-1})^2  [M]_T^{q/2-1}\right]\\
 &\le \sum_{k=1}^T  \E\left[ |M_k-M_{k-1}|^q \right]^{\frac 2 q } \E\left[ [M]_T^{q/2} \right]^{1-\frac{2}{q}}\\
 &\le C \sum_{k=1}^T  \E\left[ |M_k-M_{k-1}|^q \right]^{\frac 2 q }\E\left[\left|\hat W_n(x)-\overline W_n(x)\right|^q\right]^{1- \frac 2q }.
\end{split}\end{equation}
In all cases we have
\begin{align}\label{allcaseze}
\E\left[\left|\hat W_n(x)-\overline W_n(x)\right|^q\right]\leq C \left(\sum_{k=1}^T  \E\left[ |M_k-M_{k-1}|^q \right]^{\frac 2 {q\vee 2} }\right)^{\frac{q \vee 2}{2}}
\end{align}

Now, if $(t,y)=(t_k,y_k)$ is the space time site revealed by $\cG_k$ we have
\begin{align*}
M_k-M_{k-1}=E\left[e^{\sum_{k\in\llbracket 1,t-1\rrbracket\cup \llbracket n-r+1,n\rrbracket}\left(\beta \go_{k,X_k}-\gl(\beta)\right)  }\1_{X_t=y,X_n=x}\right](e^{\beta\omega_{t,y}-\lambda(\beta)}-1)
\end{align*}
and thus (including the environment between $t$ and $n-r$ only increases the expectation by Jensen) using Proposition~\ref{localCLT} we obtain, for $q<p$ and $C'$ which depends on $q$,
\begin{equation}\begin{split}
 \E\left[ |M_k-M_{k-1}|^q \right]&\le C \bbE\left[ \hat W_t(y)^q \theta_{t,y}\hat W_{n-t}(x-y)^q\right]\\
 &= C\bbE\left[ \hat W_t(y)^q\right]\bbE\left[ \hat W_{n-t}(x-y)^q\right]\\
 &\le C' t^{-\frac{dq}{2}}(n-t)^{-\frac{dq}{2}} \exp\left\{-\frac{1}{C'}\left(\frac{|y|^2}{t}+ \frac{|x-y|^2}{n-t}\right)\right\}
\end{split}\end{equation}
Summing over $k$  (meaning, over  $t\in \llbracket r+1,n-r\rrbracket$ and $y\in \bbZ^d$), using  \eqref{allcaseze} and setting $\theta(q)= \frac{q\vee 2}{2} \kappa(q\wedge 2)$    we obtain (with an adequate change of constant)
\begin{align}
\E\left[\left|\hat W_n(x)-\overline W_n(x)\right|^q\right]\le  C N^{-\frac{\theta(q)}{4}} e^{-\frac{c|x|^2}{n}}  n^{-\frac{dq}{2}}.
\end{align}
As a result, by choosing $q$ sufficiently close to $p$ we find $\eta>0$ such that
\begin{equation}
\sum_{n\ge N}\sum_{x\in \bbZ^d} \E\left[\left|\hat W_n(x)-\overline W_n(x)\right|^q\right] \le C \sum_{n\ge N}n^{-\frac{d(q-1)}2}N^{-\frac{\theta(q)}{4}}\le CN^{-\kappa(p)-\eta}.
\end{equation}
Hence, from the above together with \eqref{union_after_factorization} and \eqref{viwio}, it is enough to show
\begin{equation}
\sum_{n\geq N}\bbP\left(\tau_a^\mu>N\ ;\ \exists x, \overline W^{\mu}_n(x)\geq u/2\right)\le C u^{-p} N^{-\kappa(p)}.
\end{equation}
%
%
%
In this step, we cannot get rid of $\mu$ directly using Jensen. For this reason, we work with the new initial measure $\hat W^\mu_{r}$, whose mass is bounded by $a$ on $\tau^\mu_a>N$. In analogy with \eqref{reverse_part}, we
set
\begin{equation}
   W^{\beta,\leftarrow}_n(j,x):= E\left[ \exp\left(\sum^n_{k=1} (\beta \go_{j-k,x-X_k}-\gl(\beta))\right) \right]
 \end{equation}
On $\tau_a^\mu>N$ for $n\geq N$, using the local CLT for the simple random walk measure $P$ to control the middle portion of the path, we obtain
 \begin{align*}
	 \overline W^\mu_n(x)&=W_{r}^{\mu}\sum_{y,z\in \bbZ^d} \frac{\hat W^{\mu}_r(y)}{W^{\mu}_r} P(X_{n-2r}=z-y) \theta_{n-r,z}\hat W_{r}(x-z)\\
			     &\leq      Ca n^{-\frac{d}{2}} \sum_{y\in \bbZ^d} \nu(y)  e^{-\frac{c|x-y|^2}{n}}  e^{\beta\go_{n,x}-\gl(\beta)}W^{\leftarrow}_{r-1}(n,x),
 \end{align*}
where $\nu(y):=\hat W^{\mu}_r(y)/W^{\mu}_r$ and where we have used $P(X_{n-2r}=z)\leq C n^{-d/2}e^{-\frac{c|z|^2}n}$ uniformly in $z$.  
Hence we have
 \begin{equation}\begin{split}
		\bbP\left( \tau_a^\mu> N, \overline W_n^{\mu}(x) \ge u/2   \ | \ \cF_r \right)&\le \bbP\left(  e^{\beta\go_{n,x}-\gl(\beta)}W^{\leftarrow}_{r-1}(n,x) \ge \frac{c un^{d/2}}{\sum_{y\in \bbZ^d} \nu(y)  e^{-\frac{c|x-y|^2}{n}}}  \ \middle| \ \cF_r\right)\\
		&\le   C u^{-p}n^{-\frac{dp}{2}}\left(\sum_{y\in \bbZ^d} \nu(y)  e^{-\frac{c|x-y|^2}{n}}\right)^p\\
		&\le  C u^{-p}n^{-\frac{dp}{2}}\sum_{y\in \bbZ^d} \nu(y)  e^{-\frac{cp|x-y|^2}{n}}
 \end{split}\end{equation}
Observing that $e^{\beta\go_{n,x}-\gl(\beta)}W^{\leftarrow}_{r-1}(n,x)$ is independent of $\cF_r$ and that $\nu$ is $\cF_r$-measurable, the second inequality is \eqref{unitheor_upper}
 (more precisely, since the reverse partition function is multiplied by a separate terminal weight, we apply \eqref{unitheor_upper} conditioned on the terminal weight, whose $p^{th}$ moment is bounded and can be absorbed in the constant).
 Summing over $x$ yields
\begin{equation}
\bbP\left( \tau_a^{\mu}> N, \exists x\in \bbZ^d, \overline W_n^{\mu}(x) \ge u/2   \ \middle| \ \cF_r \right)
 \le  C u^{-p} n^{-\frac{d(p-1)}{2}}
\end{equation}

and the claim follows by summing over $n\geq N$ as well.

\section{Upper bounds on $R_N(\eta)$}\label{upper_RN}


To simplify the notation, in this subsection we fix the value of $p$ and set $\beta=\beta_p$. The main result from this section is the following.

\begin{proposition}\label{keytrop}
For any $\beta\in(0,\beta_c]$ and any $\eta>0$ small enough, there exist $C=C(\beta,\eta)$ such that the following hold:
\begin{enumerate}
\item[(i)] When $p>1+\frac{2}{d}$ we have $R^{\beta_p}_N(\eta)\le CN^{\kappa(p)}$. 
\item[(ii)] When $p=1+\frac 2d$, $R^{\beta_c}_N(\eta)\leq e^{C(\log\log N)^2}$.
\item[(iii)] Moreover, $\liminf_{N\to\infty}\frac{R_N^{\beta_c}(\eta)}{\log N}<\infty$.
\end{enumerate}
\end{proposition}

Our strategy to prove Proposition \ref{keytrop} is to use the lower bound we proved on $R_N(\eta)$ in the previous section to obtain a lower bound on the probability to find a large $\theta_{n,x} W^\star_{\infty}$ in a suitable space-time box. Let $$\bbZ_{\operatorname{even}}^{1+d}:=\{(n,x)\in\Z\times\Z^d\colon n+|x|_1\text{ is even}\}.$$
\begin{lemma}\label{probdea2}
For every $\beta\in(0,\beta_c]$, there exists a constant $C$ (depending on $\beta$) such that the following hold:
\begin{itemize}
\item [(i)] When $\beta\in (0,\beta_c)$, for every $v\ge 1$
\begin{equation}
  \bbP\left( \exists (n,x)\in \lint 0,N\rint\times \lint -\sqrt{N},\sqrt{N} \rint^d\cap\Z_{\operatorname{even}}^{1+d}, \theta_{n,x} W^{\beta,\star}_\infty \ge  N^{d/2} v  \right) \ge \frac 1 C  N^{-\kappa}v^{-p^*(\beta)}.
\end{equation}
\item [(ii)] When $\beta=\beta_c$ then for $N\ge N_0$ sufficiently large and any $v\ge 1$,
\begin{equation}\label{contradiction_from_here}
\bbP\left( \exists (n,x)\in \lint 0,N\rint\times \lint -\sqrt{N},\sqrt{N} \rint^d\cap\Z_{\operatorname{even}}^{1+d}, \theta_{n,x} W^{\beta_c,\star}_{\infty} \ge vN^{d/2}\right) \ge  v^{-1-\frac 2d} e^{-C(\log\log N)^2}.
\end{equation}
\item [(iii)] When $\beta=\beta_c$ and if  $\liminf_{N\to\infty}\frac{R_N^{\beta_c}(\eta)}{\log N}=\infty$ then  for any $v\in[1,N]$,
\begin{equation}\label{contradiction_from_herebix}
\bbP\left( \exists (n,x)\in \lint 0,N\rint\times \lint -\sqrt{N},\sqrt{N} \rint^d \cap\Z_{\operatorname{even}}^{1+d}, \theta_{n,x} W^{\beta_c,\star}_N \ge vN^{d/2}\right) \ge  \frac1Cv^{-1-\frac 2d}(\log N)^{-\frac {1}{100}}
\end{equation}
\end{itemize}
\end{lemma}

This lemma will be proven in the next subsection. Let us first see how this allows us to conclude:
\begin{proof}[Proof of Proposition~\ref{keytrop}(iii) assuming Lemma~\ref{probdea2}]
We assume $\liminf_{N\to\infty}\frac{R_N^{\beta_c}(\eta)}{\log N}=\infty$ and derive a contradiction to $\E[W^{\beta_c,\star}_\infty]<\infty$. Let $N_k:=4^k$, 
\begin{align*}
\bbB_N&:=\lint N,2N\rint\times\lint -\sqrt{N},\sqrt{N}\rint^d\cap\bbZ^{1+d}_{\operatorname{even}},\\
B_k&:=\left\{ \exists(n,x)\in\bbB_{N_k},\ \theta_{n,x} W^{\beta_c,\star}_{N_k}\geq n^{d/2}\sqrt{\log n}\right\}
\end{align*}
By \eqref{contradiction_from_herebix}, $\P(B_k)\geq ck^{-\frac {1+2/d}2-\frac 1{100}}$ and since the $(B_k)_k$ are independent, by Borel-Cantelli we know that almost surely infinitely many $B_k$ occur. For any $k_0$, let $k_1$ be such that that $\P(\bigcup_{k=k_0}^{k_1}B_k)\geq \frac 12$ and, on $B_{\lint k_0,k_1\rint}:=\bigcup_{k=k_0}^{k_1}B_k$, let us set (the maximum is taken for the lexicographical order)
$$(T,X):=\max\left\{ (n,x)\in \bigcup_{k=k_0}^{k_1}\bbB_{N_k} \ : \   \theta_{n,x} W^{\beta_c,\star}_{N_k}\geq n^{d/2}\sqrt{\log n}  \right\}.$$
On the event $B_{\lint k_0,k_1\rint}$ we have
\begin{align}\label{sdio}
W^{\beta_c,\star}_\infty\geq \hat W^{\beta_c}_T(X)\theta_{T,X}W^{\beta_c,\star}_\infty\geq \hat W^{\beta_c}_T(X)T^{d/2}\sqrt{ k_0}.
\end{align}
On the other hand, since from the definition $\{(T,X)=(n,x)\}$ is independent of $\cF_n$ we have
\begin{align}\label{sdiop}
\E\left[\hat W^{\beta_c}_T(X) \ \middle| \ (T,X)=(n,x)\right]=
P(X_n=x)\ge c n^{-d/2}
\end{align}
for all $(n,x)\in\bbB_k$. Then combining \eqref{sdio} and \eqref{sdiop} and summing over all possible values of $(n,x)$ we obtain
\begin{align*}
\E\left[W^{\beta_c,\star}_\infty\right]
\ge \sum_{(n,x)\in \bbN\times \bbZ^d} \E\left[W^{\beta_c,\star}_\infty \ind_{(T,X)=(n,x)}\right]
\geq c\sqrt{k_0}\bbP(B_{\lint k_0,k_1\rint}) \ge \frac{c}{2}\sqrt{k_0}.
\end{align*}
Since $k_0$ is arbitrary, this implies $\E[W^{\beta_c,\star}_\infty]=\infty$, which is a contradiction.
\end{proof}

\begin{proof}[Proof of Proposition~\ref{keytrop}(i)--(ii) assuming Lemma~\ref{probdea2}]
For this proof we set $u_0:= e^{R_N(\eta)}$.
We are going to show that  for some large $D$ (depending on $\eta$) for every $u\in[1,u_0/D]$ we have
\begin{equation}\label{ps}
\P\left(\tau_u\le N\ ;\ \tau_{Du}-\tau_u> N\ ; \ \tau_{u_0}<\infty\right)\ge 
\begin{cases} c(\eta)  N^{-\kappa} u_0^{-p}&\text{ if }\beta<\beta_c\\c(\eta)e^{-C(\log\log N)^2} u_0^{-1-\frac 2d}&\text{ if }\beta=\beta_c\end{cases}.
\end{equation}

Let us show how the desired result follows directly from  \eqref{ps}.
Since the events in the sum below are disjoint we have
\begin{equation}
  \sum_{k=0}^{R_N(\eta)/\log D}\bbP\left( \tau_{D^{k-1}}\le N\ ; \tau_{D^{k}}-\tau_{D^{k-1}}> N ; \ \tau_{u_0}<\infty \right)
  \le \bbP(\tau_{u_0}<\infty)\le C u^{-p}_0.
\end{equation}
where we used Theorem~\ref{unitheor} for the second inequality.
Hence \eqref{ps} yields directly
\begin{equation}\begin{cases}
 \frac{R_N(\eta)}{\log D}c(\eta) N^{-\kappa} \le C   &\text{ if } \beta\le \beta_c,\\
  \frac{R_N(\eta)}{\log D}c(\eta) e^{-C(\log\log N)^2}  \le C &\text{ if } \beta=\beta_c,
\end{cases}\end{equation}
which is the desired result.
Let us give the proof of \eqref{ps} assuming Lemma~\ref{probdea2}: We set
$$\cA_1:=\left\{ \tau_u\le N  \ ; \  W^{\beta}_{\tau_u}\le \sqrt{D}u   \ ; \ \|\hat W_{\tau_u}\|_{\infty}\ge \delta u\right\},$$
and, on $\cA_1$, we let $Z_0$ be such that $\hat W_{\tau_u}(Z_0)=\| \hat W_{\tau_u}\|_{\infty}$. Then, the idea is to find some space time point $(\tau',Z_1)$ which is such that $\tau'\approx N$, $|Z_1|\approx N^{1/2}$  and
$$\theta_{\tau_u+\tau', Z_0+Z_1} W^{\beta,\star}_{\infty} \ge \frac{C N^{d/2}u_0}u.$$
More precisely, we define the event
$$\cA_2:= \cA_1\cap
\left\{\tau_u<\infty;\exists (n,x)\in \bbB_N, \theta_{ n+\tau_u,x+Z_0} W^{\beta ,\star}_\infty \ge    \frac{M N^{d/2}u_0}u \right\} $$
Using the strong Markov property for $\go$, we  observe that Lemma~\ref{probdea2} yields  on $\cA_1$,
\begin{equation}
\bbP\left( \cA_2 \ | \ \cF_{\tau_u}\right) \ge \begin{cases}c' N^{-\kappa} (u/u_0)^p&\text{ if }\beta<\beta_c\\c'e^{-C(\log\log N)^2}(u/u_0)^{1+\frac 2d}&\text{ if }\beta=\beta_c\end{cases}.
\end{equation}
and by using Lemma~\ref{probdea1} to estimate the probability of $\cA_1$ we obtain 
\begin{align}\label{laprobda2}
\bbP( \cA_2)\geq \begin{cases}c'' N^{-\kappa} u_0^{-p}&\text{ if }\beta<\beta_c\\c''e^{-C(\log\log N)^2}u_0^{-1-\frac 2d}&\text{ if }\beta=\beta_c\end{cases}.
\end{align}
It remains to show that the desired event holds with positive probability conditional on $\cA_1\cap \cA_2$. To make this precise, on $\cA_2$, we set (with an order on $\bbZ^d$ which is irrelevant)
$$ (\tau', Z_1):= \max\left\{ (n,x) \in  \bbB_N\colon \theta_{n+\tau_u,x+Z_0} W^{\beta,\star}_\infty \ge   M N^{d/2} (u_0/u)\right\}.$$
Now we have
$$W^{\beta, \star}_{\infty}\ge \hat W^{\beta}_{\tau_u}(Z_0) \theta_{\tau_u,Z_0} \hat W^{\beta}_{\tau'}(Z_1) \theta_{\tau'+\tau_u,Z_1+Z_0} W^{\beta,\star}_\infty
\ge u_0  M N^{d/2} \delta \times \theta_{\tau_u,Z_0} \hat W^{\beta}_{\tau'}(Z_1)
$$
(in the above there is slight abuse of notation: the shift $\theta$ does not act on $Z_1$ and $\tau'$)
and therefore
\begin{multline}
  \left\{\tau_u\le N\ ; \ \tau_{Du}-\tau_u> N\ ; \ \tau_{u_0}<\infty\right\}\supseteq \\  \cA_2 \cap \left\{M N^{d/2} \delta  \times \theta_{\tau_u,Z_0} \hat W^{\beta}_{\tau'}(Z_1) > 1\right\} \cap  \left\{ \tau_{Du}-\tau_u> N\right\}.
\end{multline}
In view of \eqref{laprobda2}, to conclude the proof of  \eqref{ps} it is sufficient to show that
\begin{equation}
 \bbP\left( M N^{d/2} \delta  \times \theta_{\tau_u,Z_0} \hat W^{\beta}_{\tau'}(Z_1) > 1 \  ; \  \tau_{Du}-\tau_u> N \ \middle| \ \cA_2 \right)\ge \frac{1}{\sqrt{D}}.
\end{equation}

We have
\begin{equation}
 \bbP\left( \tau_{Du}-\tau_u\le N  \ | \ \cA_2\right)=\bbP\left( \tau_{Du}-\tau_u\le N  \ | \cA_1\right)\le \bbP\left( \sup_{n\in [1,N]}\frac{W_{\tau_u+n}}{W_{\tau_u}} \ge \sqrt{D} \ \middle| \ \cA_1 \right)\le
 \frac{1}{\sqrt{D}}.
\end{equation}
The equality holds because conditionally on $\cA_1$, $\cA_2$ is independent of $\cF_{\tau_u+N}$. The first inequality follows simply from $W_{\tau_u}\le \sqrt{D}u$ on $\cA_1$, and the other one is Doobs martingale inequality.
To conclude we only need to prove that
 \begin{equation}\label{lastas}
   \bbP\left(M N^{d/2} \delta  \theta_{\tau_u,Z_0} \hat W^{\beta}_{\tau'}(Z_1) > 1 \ \middle| \ \cA_2 \right) \ge \frac{2}{\sqrt{D}}
 \end{equation}
On $\cA_2$, conditionally on $\tau_u,\tau', Z_0$ and $Z_1$, the environment $\left(\go_{n,x}\right)_{n\in (\tau_u,\tau_u+\tau'],x\in \bbZ^d}$ is i.i.d.\  and in particular
we have
\begin{equation}
  \bbP\left( \theta_{\tau_u,Z_0} \hat W^{\beta}_{\tau'}(Z_1) \ge  \alpha N^{-d/2} \ \middle| \  \cA_2 \right) \ge \min_{(n,x)\in \bbB_N} \bbP\left( \hat W^\beta_n(x) \ge \frac{1}{2} P(X_n=x) \right),
\end{equation}
where $\alpha=\frac12\inf_{N\geq N_0, (n,x)\in \bbB_N} N^{d/2} P(X_n=x)>0$. Using the Payley-Zygmund $L^q$-inequality for $q=1+\frac{1}{d}$ we obtain that
\begin{equation}
 \bbP\left( \hat W^\beta_{n}(x) \ge \frac{1}{2} P(X_n=x) \right)\ge   2^{-(1+d)}\frac{\bbE[\hat W^{\beta}_n(x)]^{1+d}}{\bbE[\hat W^{\beta}_n(x)^{1+\frac{1}{d}}]^{d}},
\end{equation}
and the fraction is bounded from below by a constant due to Proposition~\ref{localCLT}.
We can then conclude that \eqref{lastas} holds by setting  $M>\frac1{\alpha \delta}$ and $D$ sufficiently large.
\end{proof}

\subsection{Proof of Lemma \ref{probdea2}}
We start by looking at a smaller event under which  $\theta_{n,x} W^{\star,\beta}_k$ is forced to grow quickly, which helps to keep the correlation manageable.
We set
\begin{equation}\begin{split}
\cB&:= \left\{ \forall r\in [ r_0, (vN^{d/2}) \wedge N^{d} ],\  \tau_r \le  r^{\frac{1}{d}}  \right\} \cap \{W_\infty^{\beta,\star}\geq vN^{d/2}\},\\
\cB(n,x)&:=(\theta_{n,x})^{-1}(\cB),\\
Z&:=\sum_{\color{red} n\in\lint 0,N\rint, |x|\leq N^{1/2}}{\color{red}\1_{(n,x)\in\bbZ^{1+d}_{\operatorname{even}}}}  \ind_{\cB(n,x)},
\end{split}
\end{equation}
where $r_0$ is a large parameter whose value is determined in Lemma~\ref{simplekey3} below.
We need to  establish a lower bound for $\bbP(Z\ge 1)$.
The following lemma provides a control on $\bbE[Z]$. 
\begin{lemma}\label{simplekey3}
There exist $r_0$ and $C,M>0$ (which may depend on $\beta$) such that the following hold
\begin{itemize}
 \item [(i)] When $\beta\in (0,\beta_c)$ then for all $u\ge 1$
 \begin{equation}
\bbP\left(\forall r\in [r_0, u],  \  \tau_r \le  r^{\frac 1 d}  \right)\ge \frac{1}{C} u^{-p^*(\beta)}.
\end{equation}
 \item [(ii)] When $\beta=\beta_c$ then for all $u\ge e$

\begin{equation}
\bbP \left( \forall r\in  [ r_0, u],\  \hat \tau_r\le   r^{1/d}\right)\ge
 u^{-1-\frac 2d}e^{-M(\log\log u)^2}.
 \end{equation}
\item [(iii)] When $\beta=\beta_c$ and $\liminf R^{\beta_c}_N (\log N)^{-1}=\infty$ then  for all $u\ge e$
 \begin{equation}
\bbP \left( \forall r\in  [ r_0, u],\  \hat \tau_r\le   r^{1/d}\right)\ge
 u^{-1-\frac 2d} (\log u)^{-\frac{1}{100}}.
\end{equation}

\end{itemize}
\end{lemma}

\begin{remark}
For the proof of Lemma~\ref{probdea2}, it would be enough to replace $\hat \tau_r$ by $\tau_r$ in items $(ii)$ and $(iii)$, but the stronger estimate will be used in Section \ref{free_lower}.
\end{remark}
Using the fast correlation decay of $\cB(n,x)$, we are going to show that for some choice of $C>0$
\begin{equation}\label{secondcontrol}
\Var_{\bbP}[Z]\le  C\bbE[Z].
\end{equation}
Let us postpone the proof of \eqref{secondcontrol} and proceed to the conclusion of the proof of Lemma \ref{probdea2}. Using first  Payley-Zygmund (and the fact that $Z$ is integer valued) and then \eqref{secondcontrol} we have
\begin{equation}\label{yetanotherPZ}
\bbP(Z\geq 1) \ge \frac{\bbE[Z]^2}{ \bbE[Z]^2+  \Var_{\bbP}[Z]}\ge \frac{\bbE[Z]}{\bbE[Z]+C}.
\end{equation}

We now estimate $\E[Z]$. In the case $\beta\in (0,\beta_c)$, using Lemma~\ref{simplekey3}(i)
\begin{equation}
 \bbP(\cB)\ge  \bbP\left( \forall r\in [r_0, vN^{d/2} ],\  \tau_r \le  r^{\frac{1}{d}}\right)\ge \frac{1}{C} N^{-\frac{d}{2}\p(\beta)} v^{-\p(\beta)}.
\end{equation}
When $\beta=\beta_c$, Lemma~\ref{simplekey3}(ii) combined with Theorem \ref{unitheor} yields
\begin{equation}\begin{split}
 \bbP(\cB)&\ge \bbP\left( \forall r\in [r_0, (vN^{d/2})\wedge N^{d} ],\  \hat \tau_r \le  r^{\frac{1}{d}}\right)\bbP\left(W_\infty^{\beta,\star}\geq vN^{-d/2}\vee 1 \right)\\
 &\ge N^{-1-\frac{d}{2}}v^{-1-\frac 2d}e^{-M(\log\log N)^2}.
\end{split}\end{equation}
Here we have altered the value of $M$ to absorb constants. For the first inequality in the case $v\geq N^{d/2}$, we set $r=N^d$ and bound, on $\hat\tau_r<\infty$, 
$$W^{\beta_c,\star}_{\infty}\ge \hat W^{\beta_c}_{\hat \tau_r}(Z_r)\theta_{\hat\tau_r,Z_r} W^{\beta_c,\star}_{\infty},$$
where $Z_r$ is such that $\hat W_{\hat \tau_r}(Z_r)=\|\hat W_{\hat \tau_r}\|_{\infty}$. We also use that $(\theta_{\hat\tau_r,Z_r} W^{\beta_c}_n)_{n\ge 0}$ is independent of $\cF_{\hat \tau_r}$.
Finally, if $\beta=\beta_c$, $\liminf R^{\beta_c}_N(\eta)/\log N=\infty$ and $v\in [1,N]$, we have from  Lemma~\ref{simplekey3}(iii)
\begin{equation}
  \bbP(\cB)\geq\bbP\left(\forall r\in [r_0, vN^{d/2} ],\  \hat\tau_r \le  r^{\frac{1}{d}}\right)\ge cN^{-1-\frac{d}{2}}v^{-1-\frac 2d}(\log N)^{-\frac{1}{100}}.
\end{equation}
Thus, using translation invariance, we have
\begin{equation}
  \bbE[Z]\ge cN^{1+d/2}\bbP(\cB)\ge \begin{cases}
\frac 1 C  N^{-\kappa(\beta)} v^{-p^*(\beta)} \quad &\text{  if } \beta\in (0,\beta_c),\\
v^{-1-\frac{2}{d}}e^{-C(\log \log N)^2} \quad &\text{  if } \beta=\beta_c,
                                            \end{cases}
 \end{equation}
 and if $\beta=\beta_c$ and $\liminf R^{\beta_c}_N(\eta)/\log N=\infty$ then
 \begin{equation}
    \bbE[Z]\ge cv^{-1-\frac{2}{d}}(\log N)^{-\frac 1 {100}}.
 \end{equation}
Using these bounds in \eqref{yetanotherPZ} allows to obtain the desired inequalities to complete the proof of Lemma \ref{probdea2}.
Now let us prove \eqref{secondcontrol}. We have 
\begin{equation}
\Var_{\bbP}[Z]\leq \sum_{0\le n,n'\leq N}\sum_{|x|,|x'|\le N^{1/2}}\operatorname{Cov}_{\bbP}\left(\ind_{\cB(n,x)},\ind_{\cB(n',x')}\right).
\end{equation}
The inequality is due to the fact that we have dropped the parity constraint and we are counting the diagonal terms twice (the added terms are nonnegative by FKG).
Setting $u_0:= \min\{v^{1/d}\sqrt{N},N\}$, the events $\cB(n,x)$ and $\cB(n',x')$ are independent whenever $|x-x'|>2u_0$ or $(n'-n)>u_0$. Indeed  when $v\le N^{d/2}$  we have  $\cB:=\{\forall r\in [r_0, vN^{d/2} ],\  \tau_r \le  r^{\frac{1}{d}}\}$ and the event has range $u_0$, while when $v>N^{d/2}$ there are no terms such that  $|x-x'|>2u_0$ or $n'-n>u_0$ in the sum.
Hence these terms do not contribute to the variance and we have
\begin{equation}\label{sdfyui}
\Var_{\bbP}[Z]\le  2\sum^N_{n=0}  \sum_{|x|\le  N^{1/2}} \sum_{n'=n}^{n+u_0}\sum_{x'  :  |x-x'|\le 2u_0} \bbP\left( \cB(n,x)\cap \cB(n',x')\right).
\end{equation}
Now from translation invariance we have, for any fixed $n$,
\begin{equation}
\sum_{n'=n}^{n+u_0}\sum_{x': |x-x'|\le 2u_0} \bbP\left( \cB(n,x)\cap \cB(n',x')\right)
=  \sum_{k=0}^{u_0} \sum_{|z|\le 2u_0 }\bbP\left( \cB\cap \cB(k,z)\right)
\end{equation}
Since  $\bbP\left( \cB\cap \cB(k,z)\right)=\bbP(\cB(k,z)) \bbP\left( \cB \  | \ \cB(k,z)\right) = \bbP(\cB)\bbP\left( \cB \  | \ \cB(k,z)\right)$ we have thus
\begin{equation}
\sum^N_{n=0}  \sum_{|x|\le  N^{1/2}} \sum_{n'=n}^{n+u_0}\sum_{x'  :  |x-x'|\le 2u_0} \bbP\left( \cB(n,x)\cap \cB(n',x')\right)\leq C\bbE[Z]\sum_{k=0}^{u_0} \sum_{|z|\le 2u_0 }\bbP\left( \cB \ | \  \cB(k,z)\right)
\end{equation}
Hence to deduce \eqref{secondcontrol} from \eqref{sdfyui} we need to show that there exists $C>0$ such that
\begin{equation}\label{itsfinite}
 \sum_{k=0}^{u_0} \sum_{|z|\le 2u_0 }\bbP\left( \cB \ | \  \cB(k,z)\right) \le C.
\end{equation}
Setting $s(k,z)= \max(k, \lceil |z|/2\rceil-1)$, we have for $s>r_0^{1/d}$
\begin{equation}
 \bbP\left( \cB \ | \  \cB(k,z)\right)\le \bbP( \tau_{s^d}\le s \ | \ \cB(k,z))=
 \bbP( \tau_{s^d}\le s )\le  C s^{-d p^*(\beta)}.
\end{equation}
Thus we have (adjusting the value of $C$ and using a trivial bound for the finitely many $s\leq r_0^{1/d}$)
\begin{equation}
  \sum_{k=0}^{u_0} \sum_{|z|\le 2u_0 }\bbP\left( \cB \ | \  \cB(k,z)\right)
  \le C  \sum_{k=1}^{\infty} \sum_{z\in \bbZ^d} \max(k,|z|)^{- d p^*(\beta)}
\end{equation}
and \eqref{itsfinite} holds because we always have $dp^*(\beta)\ge d+2 >d+1.$
\qed

\begin{proof}[Proof of Lemma \ref{simplekey3}]
For item $(i)$ we can rely on the bound obtained in the proof of Proposition~\ref{lowerRnoncrit} and this in fact provides a slightly stronger conclusion.
We may assume without loss of generality that $u=e^t$ and we can restrict ourselves to proving
that for some $M>0$
\begin{equation}\label{laMM}
\bbP\left( \forall s\in \lint 1,t\rint, \tau_{e^s}-\tau_{e^{s-1}}\le M e^{\sqrt{s}}\ ;  \|\mu_{\tau_u}\|\geq \delta\right) \ge \frac{1}{M} u^{-p^*(\beta)}.
\end{equation}
Now using \eqref{increbounds} we have for any $s\in \lint 1,t\rint $
 \begin{equation}
\bbP\left(  \tau_{e^s}-\tau_{e^{s-1}}>  M e^{\sqrt{s}} \  ;  \ \tau_{u}<\infty \ ; \ \|\mu_{\tau_u}\|\geq \delta \right) \le C M^{-\kappa(\beta)} e^{-\kappa(\beta)\sqrt{s}} u^{-p^*(\beta)}.
\end{equation}
Taking a union bound, we get for a different constant $C$
\begin{equation}
\bbP\left( \exists  s\in \lint 1,t\rint, \tau_{e^s}-\tau_{e^{s-1}}> M e^{\sqrt{s}} ;   \ \tau_{u}<\infty  \ ; \ \|\mu_{\tau_u}\|\geq \delta \right) \le C M^{-\kappa(\beta)} u^{-p^*(\beta)}.
\end{equation}¨
Since   $\bbP\left(\tau_{u}<\infty\ ; \ \|\mu_{\tau_u}\|\geq \delta \right)\ge c u^{-p^*(\beta)}$ by \eqref{dflsd}, choosing $M$ sufficiently large concludes the proof of \eqref{laMM}.

\smallskip Now let us move to the proof of  items $(ii)$--$(iii)$. The strategy is to chain a sequence of point-to-point partition functions in order to obtain a lower bound for $W^{\beta_c,\star}_n$.
To make this precise, we fix a large $K$ and define random sequence $(S_i,T_i,Y_i,Z_i)$ as follows
\begin{equation}\begin{split}
 (S_0,T_0, Y_0,Z_0)&:=(0,0,0,0),\\
 S_{i+1}&:=\theta_{T_i,Z_i}\hat\tau_{e^{K^{i+3}}}, \quad  T_{i+1}=T_i+S_{i+1},\\
Y_{i+1}&:=\operatorname{argmax}_z \theta_{T_i,Z_i}\hat W^{\beta_c}_{S_{i+1}}(z), \quad  Z_{i+1}=Z_i+Y_{i+1}.
\end{split}\end{equation}
If the $\operatorname{argmax}$ contains more than one element, we use the lexicographical order to break the tie, and the construction stop as soon as $S_i=\infty$ for some $i$. If $T_j<\infty$ then
\begin{equation}
 \|\hat W^{\beta_c}_{T_j}\|_{\infty}\ge \prod_{i=1}^j \theta_{T_{i-1},Z_{i-1}} \hat W^{\beta_c}_{S_i}(Y_i) \ge \prod_{i=1}^j e^{K^{i+2}}= \exp\left( K^{3}\frac{K^j-1}{K-1}\right)=:\gamma(j).
\end{equation}
We set
 $m=m(u)=\left\lfloor\log_K\left(1+\frac{K-1}{K^3}\log (u)\right)\right\rfloor$,  so that $\gamma(m)\leq u< \gamma(m+1)$. Now we claim that for a well chosen $M$, we have for a suitable choice of $r_0$
\begin{equation}\label{sausage1}
\left\{\forall r\in [r_0,u], \hat \tau_r\le r^{1/d} \right\}\supseteq\bigcap_{i=1}^{m} \left\{S_i\leq e^{K^i}\vee M\right\}\cap \left\{\theta_{T_{m},Z_{m}} \hat W^{\beta_c,\star}_{e^{K^{m+1}}}\geq u/\gamma(m)
\right\}=: A_u.
\end{equation}
Indeed on the above event we have (for a choice of $j_0$ which makes the presence of $M$ unfelt)
\begin{equation}\begin{split}
  \forall r\in (\gamma(j-1),\gamma(j)],& \quad \hat\tau_r\le \hat \tau_{\gamma(j)}\le \sum^j_{i=1} S_i\le 2 e^{K^j}\le r^{1/d},    \quad \text{ if } j\in [j_0,m]\\
    \forall r\in [\gamma(m),u],&  \quad  \hat\tau_{r} \le 2 e^{K^{m+1}}\le r^{1/d}.
    \end{split}
\end{equation}
For the last inequality in each line, we have used $r^{1/d}\geq \gamma(j-1)^{1/d}\geq 2e^{K^{j}}$, which holds for all $j\geq 2$ if we choose $K\geq d$. Using the Markov property, we have
\begin{equation}
 \bbP(A_u)= \bbP\left( \hat \tau_{u/\gamma(m)}  \le e^{K^{m+1}}\right)  \prod_{i=1}^m \bbP\left( \hat \tau_{e^{K^{i+2}}}\le e^{K^i}\vee M \right)
\end{equation}
We are now ready to conclude. Let us start with item (iii). Assumption $\liminf_{N\to\infty}\frac{R_N}{\log N}=\infty$ and Propostion~\ref{surmulti} applied with $k=1$ imply that for all $i$ sufficiently large
\begin{align*}
\bbP\left( \hat \tau_{e^{K^{i+2}}}\le e^{K^i}\vee M \right)\geq e^{-(1+\frac 2d)K^{i+2}}e^{-C}\quad  \text{ and } \quad  \bbP\left( \hat \tau_{u/\gamma(m)}  \le e^{K^{m+1}}\right)
\ge   u^{-1-\frac{2}{d}} \gamma(m)^{1+\frac{2}{d}}e^{-C}.
\end{align*}
so that
$\P(A_u)\geq  c_K u^{-1-\frac{2}{d}}  e^{-C(m+1)}$ (the constant $c_K$ is here to take care of the small values of $i$).
Since $m(v,N)\leq C\frac{\log\log(N)}{\log K}$, the second factor is bounded by $\log^{-\frac1{100}}(N)$ if we choose $K$ sufficiently large.

\medskip

Now for item $(ii)$ we need to use the bound given by Proposition~\ref{RN_lower} which is $R_N(\eta)\ge c \log N/\log \log N$.
Using Proposition~\ref{surmulti} but this time with $k_i=iL$, $N_i=e^{K^i}/iL$ and $v_i=e^{K^{i+2}}$, we can check that for $L$ sufficiently large
 $$(\delta e^{R_N(\eta)})^k\geq e^{(c\frac{K^i}{i\log K}-\log(iL)+\log(\delta))iL}\geq e^{K^{i+2}}=v_i$$
In the same manner for $k_i=mL$ $N=e^{K^{m+1}}/iL$ and $v=u/\gamma(m)\le u$ we have
\begin{equation}
  (\delta e^{R_N(\eta)})^k\geq e^{(c\frac{K^{m+1}}{im\log K}-\log(iL)+\log(\delta))mL}\geq u
\end{equation}
This allows to conclude that for an adequate value of $C$ we have
\begin{equation}\tag*{\qedhere}
 \P(A_u)\geq   u^{-1-\frac{2}{d}}  e^{-C m^2 }.
\end{equation}
\end{proof}
\begin{remark}\label{interesting}
 Let us observe that while the statement if Lemma \ref{probdea2} requires $v\ge 1$, we merely used in the proof the fact that $vN^{d/2}\ge r_0$. From \eqref{yetanotherPZ} we may observe that
 that the above proof implies that for all $v\ge N^{-d/2}r_0$ we have
 \begin{equation}
\bbP\left( \exists (n,x)\in \lint 0,N\rint\times \lint -\sqrt{N},\sqrt{N} \rint^d\cap\Z_{\operatorname{even}}^{1+d}, \theta_{n,x} W^{\beta_c,\star}_{\infty} \ge vN^{d/2}\right) \ge  (1+ v^{1+\frac 2d} e^{C(\log\log N)^2})^{-1}.
\end{equation}
so that in particular we have with large probability (and for a different $C>0$)
\begin{equation}\label{lbdmax}
 \max_{(n,x)\in \bbB_N }\theta_{n,x} W^{\beta_c,\star}_{\infty}\ge  N^{d/2} e^{-C(\log \log N)^2}.
\end{equation}
By Theorem \ref{unitheor}, the above maximum is at most of order $N^{d/2}$.
\end{remark}

\section{Upper bounds via moment expansion}\label{free_upper}
The aim of this section is to prove the upper bounds on $\tf(p,\beta)$ dislayed in Theorem \ref{critinbeta} and Theorem \ref{thm_free}. Using Proposition \ref{comparisionprim}, this allows us to obtain the corresponding upper bound for the free energy in Theorem \ref{thm_free}.

\subsection{A moment expansion}
The main tool we use is a computation which allows to expand the expression of the moment of order $p$ around a fixed value of $\beta$.
 It is a refinement of \cite[Proposition~4.1]{L25b}: a sharper result, valid on a larger set of values for $p$, with a conceptually simpler proof.
\begin{proposition}\label{lemak}
	For any $q>1$, there exists $C_q>0$ such that, for all $\beta\in [0,\beta_c]$,
	$p\in [1,q]$, $u\in[0,1]$ and $p>1$,
	\begin{align}\label{enplasse}
		\frac{\E\left[(W^{\beta+u}_n)^p\right]}{\E\left[(W_{n}^{\beta})^p\right]}\leq 1+ \sum_{k\geq 1} (C u)^k\sum_{m_1<...<m_k\leq n}\prod_{j=1}^k \cK_\beta^{(p)}(m_j-m_{j-1}),
	\end{align}
	where we set $m_0=0$ and 
\begin{equation}\label{def_Kn}
 \cK_\beta^{(p)}(n):= \begin{cases}\sum_{x\in \bbZ^d} \bbE\left[ \hat W^{\beta}_n(x)^p  \right] &\text{ if } p\le 2\\
 \sum_{x\in \bbZ^d} \left(\E\left[(\hat W_n^\beta(x))^p\right]+\E\left[(\hat W_n^\beta(x))^2(W_{n-1}^\beta)^{p-2}\right]\right) &\text{ if } p> 2.
\end{cases}\end{equation}
\end{proposition}

The core idea for the proof of the above result is to replace $\beta$ by $\beta+u$ successively at each site and to control the cost. This is made possible by the following technical result

\begin{lemma}\label{drop_a}
Suppose that $X$ and $Y$ are non-negative random variables with $X\preceq_{cv} Y$. Then, for every $a,b\geq 0$ and  $p\in[1,2]$,
\begin{align*}
\E[(a+bY)^p]-\E[(a+bX)^p]\leq b^p(\E[Y^p]-\E[X^p]).
\end{align*}
For $p>2$ we have
\begin{align*}
\E[(a+bY)^p]-\E[(a+bX)^p]\leq 2^{(p-3)_+}\left(\frac{p(p-1)}{2}b^2 a^{p-2}(\E[Y^2]-\E[X^2])+b^p(\E[Y^p]-\E[X^p])\right).
\end{align*}
\end{lemma}

\begin{proof}
Let us set
\begin{align*}
r(p,\beta,u)&:=\frac{\E[\zeta_{\beta+u}^p]}{\E[\zeta_\beta^p]}-1=e^{\lambda(p(\beta+u))-\lambda(p\beta)-p(\lambda(\beta+u))-\lambda(\beta))}-1,\\
\tilde r(p,\beta,u)&:=\begin{cases}r(p,\beta,u)&\text{ if }p\leq 2\\2^{(p-3)_+}\max\left\{\E\left[\zeta_{\beta+u}^{1+(p-3)_+}\right]\frac{p(p-1)}2r(2,\beta,u)+r(p,\beta,u)\right\}&\text{ if }p>2\end{cases}.
\end{align*}
It is not difficult to check that  $\tilde r(p,\beta,u)\le Cu$ for $u\in [0,1]$, uniformly in $p\in[1,q]$ and $\beta\in[0,\beta_c]$.
We are going to prove that
\begin{align}\label{to_iterate}
\E\left[(W_n^{\beta+u})^p\right]\leq \E[(W_n^{\beta})^p]+\tilde r(p,\beta,u)\sum_{i=1}^n\E\left[(W_{n-i}^{\beta+u})^p\right]\cK_\beta^{(p)}(i).
\end{align}
The inequality \eqref{enplasse} then follows by iterating.
Let $(k_i,x_i)^K_{i=1}$ be the enumeration of the sites that can be visited by $(X_t)_{t=0}^n$ chosen to be increasing in lexicographical order.
We set
\begin{equation}
 \zeta^{(i)}(k,x):= \begin{cases}
                      e^{\beta \go_{k,x}-\gl(\beta)} &\text{ if } (k,x)\le (k_i,x_i),\\
                      e^{(\beta+u) \go_{k,x}-\gl(\beta+u)}   &\text{ if } (k,x)>(k_i,x_i).
                    \end{cases}
\end{equation}
We  let $W(i)$ be the mixed partition function constructed with weights $\zeta^{(i)}$
\begin{align*}
W(i)=E\left[\prod_{k=1}^n \zeta^{(i)}(k,X_{k})\right]
\end{align*}
Clearly $W(0)=W^{\beta+u}_n$ and $W(K)=W^\beta_n$, so by telescoping
\begin{align*}
\E\left[(W_n^{\beta+u})^p-(W_n^{\beta})^p\right]=\sum^K_{i=1} \E\left[W(i-1)^p-W(i)^p\right].
\end{align*}
For fixed $i\in \lint 1,K\rint$, we have
\begin{align*}
W(k-1)=A_i+B_i\zeta_{\beta+u}(k_i,x_i)\qquad\text{ and }W(k)=A_i+B_i\zeta_\beta(k_i,x_i),
\end{align*}
where $A_i$ and $B_i \zeta (k_i,x_i)$ are the respective contribution of the trajectory that do no visit the site $(k_i,x_i)$, resp. do visit it,
\begin{equation}\begin{split}
 A_i&:= E\left[\prod_{k=1}^n \zeta^{(i)}(k,X_{k})\ind_{\{ X_{k_i}\ne x_i\}}\right],\\
  B_i&:= E\left[\prod_{k\in \lint 1,n\rint\setminus \{ t_i\} }\zeta^{(i)}(k,X_{k})\ind_{\{ X_{k_i}= x_i\}}\right]=
  \frac{\hat W^\beta_{k_i}(x_i)}{\zeta_\beta(k_i,x_i)}\theta_{k_i,x_i}W^{\beta+u}_{n-k_i}
\end{split}\end{equation}
To conclude the proof we apply  Lemma~\ref{drop_a} for the conditional expectation
$\bbE\left[ \ \cdot \ | \ \sigma(\go_{k,x}\colon(k,x)\ne (k_i,x_i)) \right]$. Starting with the case $p\in [1,2]$ we obtain
\begin{align}
\E\left[W(i-1)^p -W(i)^p\right]
&\leq \E[B_i^p] \left(\E[\zeta_{\beta+u}^p]-\E[\zeta_\beta^p]\right)\\
&=\E\left[\left(\hat W_{k_i}^{\beta}(x_i)\right)^p\right]\E\left[\left(W_{n-k_i}^{\beta+u}\right)^p\right]r(p,\beta,\beta+u).
\end{align}
and taking the sum over $i\in \lint 1, K\rint$ yields \eqref{to_iterate}.
For $p>2$, Lemma~\ref{drop_a} yields
\begin{multline}
 \E\left[W(i-1)^p -W(i)^p \  | \ \sigma(\go_{k,x}\colon (k,x)\ne (k_i,x_i))\right]\\
\leq 2^{(p-3)_+}\left( \frac{p(p-1)}{2} B_i^2A^{p-2}_i \bbE\left[
\zeta^2_{\beta+u}- \zeta^2_{\beta}\right]+ B_i^p \bbE\left[
\zeta^p_{\beta+u}- \zeta^p_{\beta}\right]  \right).
\end{multline}
The mixed term $\E[A^{p-2}B^2]$ requires some more care and to conclude we need to show that
\begin{equation}\label{needtheno}
	\bbE\left[ B_i^2A^{p-2}_i\right]\le \frac{\bbE\left[ \zeta^{(p-2)\vee 1}_{\beta+u}\right]}{\bbE\left[   \zeta^2_{\beta}\right]}\E\left[\hat W^\beta_{k_i}(x)^2 (W_{k_i-1}^\beta)^{p-2}\right] \bbE\left[ (W^{\beta+u}_{n-k_i})^p\right].
\end{equation}
We note that
\begin{align*}
\E[A^{p-2}_iB^2_i|\cF_{k_i}]\leq\E[A^p_i|\cF_{k_i}]^{\frac{p-2}p}\E[B^p_i|\cF_{k_i}]^{\frac 2 p}=\E[A^p_i|\cF_{k_i}]^{\frac{p-2}p}\left(\frac{\hat W^{\beta}_{k_i}(x_i)}{\zeta_\beta(k_i,x_i)}\right)^2 \E\left[(W_{n-k_i}^{\beta+u})^p\right]^{ \frac 2 p}.
\end{align*}
Now, conditioned on $\cF_{k_i}$, $A$ is a linear combination of $(\theta_{k_i,z} W^{\beta+u}_{n-k_i})_{z\in \bbZ^d}$, hence we obtain using Jensen's inequality
\begin{align}
\E[A_i^p|\cF_{k_i}]&\le E\left[ \prod_{j=1}^{k_i} \zeta^{(i)}(j,X_j)\right]^p \E\left[(W_{n-k_i}^{\beta+u})^p\right]=:\tilde A^p_i \E\left[(W_{n-k_i}^{\beta+u})^p\right].
\end{align}
and hence that
\begin{equation}\label{prefinnale}
 \E[A_i^{p-2}B_i^2|\cF_{k_i}]\le \left(\frac{\hat W^{\beta}_{k_i}(x_i)}{\zeta_\beta(k_i,x_i)}\right)^2 \tilde A^{p-2}_i \E\left[(W_{n-k_i}^{\beta+u})^p\right].
\end{equation}
We will show that
\begin{equation}\label{finnale}
  \bbE\left[  \tilde A^{p-2}_i  \middle | \ \cF_{k_{i}-1} \right] \le
\bbE\left[ \zeta^{(p-2)\vee 1}_{\beta+u}\right](W_{k_i-1}^\beta)^{p-2}.
\end{equation}
Indeed, combining  \eqref{prefinnale} and \eqref{finnale} we have (since $\hat W^{\beta}_{k_i}(x_i)/ \zeta_\beta(k_i,x_i)$ is $\cF_{k_i-1}$ measurable),
\begin{align*}
	\bbE\left[  A_i^{p-2} B_i \ | \ \cF_{k_i-1}  \right]&
	\le \left(\frac{\hat W^{\beta}_{k_i}(x_i)}{\zeta_\beta(k_i,x_i)}\right)^2 (W_{k_i-1}^\beta)^{p-2} \bbE\left[ \zeta^{(p-2)\vee 1}_{\beta+u}\right]\E\left[(W_{n-k_i}^{\beta+u})^p\right].
\end{align*}
which allows to conclude the proof of \eqref{needtheno} by taking expectation.
To prove \eqref{finnale},  note that $\tilde A_i$
 is almost equal to $(W^{\beta}_{k_i})^p$
except for the fact that at time $k_i$ some of the $\zeta^{(i)}$
will be associated with temperature $\beta+u$.
When $p\le 3$, \eqref{finnale} is simply
Jensen for the conditional expectation. 
For $p\ge 3$, observing that $\tilde A_i/ W_{k_i-1}$ is a convex combinations of $\zeta^{(i)}(k_i,x)$ we can apply Jensen's inequality and obtain
\begin{equation}\tag*{\qedhere}
	  \bbE\left[   \tilde A_i^{p-2} \middle | \ \cF_{k_i-1}  \right] \le
   \max_{x}\E[\zeta^{(i)}(k_i,x)^{p-2}](W_{k_i-1}^\beta)^{p-2}.
\end{equation}
\end{proof}

\begin{proof}[Proof of Lemma \ref{drop_a}]
The claim is equivalent to $\E[f(X)]\leq \E[f(Y)]$ where
\begin{align*}
f(x)=\begin{cases}(bx)^p-(a+bx)^p&\text{ if }p\leq 2\\\frac{p(p-1)}{2}2^{(p-3)_+}a^{p-2}(bx)^2+2^{(p-3)_+}(bx)^p-(a+bx)^p&\text{ if }p>2\end{cases},
\end{align*}
so we are done if we can show that $f$ is convex. Indeed, we have
\begin{align*}
f''(x)=\begin{cases}p(p-1)b^2\left((b x)^{p-2} - (a + b x)^{p-2}\right)&\text{ if }p\leq 2\\
p(p-1)b^2\left(2^{(p-3)_+}(a^{p-2}+(b x)^{p-2}) - (a + b x)^{p-2}\right)&\text{ if }p>2\end{cases},
\end{align*}
For $p\leq 2$, $f''(x)\geq 0$ follows because $x^{p-2}$ is decreasing and $a+bx\geq bx$. For $p\in[2,3]$, $p-2\in[0,1]$ and $f''(x)\geq 0$ by subadditivity. For $p>3$, we use $(x+y)^{p-2}\leq 2^{p-3}(x^{p-2}+y^{p-2})$ to conclude.
\end{proof}

\subsection{Proof of the upper bound in Theorem~\ref{thm_free}}
Given $u$ sufficiently small and a fixed small $\delta>0$, we are going to prove that
 \begin{equation}\label{zesetup}
\bbE\left[ \left(W^{\beta_c+u}_n\right)^p \right]\le C \log n  \quad \text{ for } \quad  n= \exp\left(    \delta (u|\log u|)^{-1/3} \right) \text{ and } p=p_n= 1+\frac 2 d -\frac 1 {\log n}.
 \end{equation}
Using subadditivity of $(\bbE[(W^{\beta}_{m})^p ])_{m\ge 1}$, the above bound implies that
\begin{equation}\label{ertiou}
\tf(p,u)\le \frac{1}{n}\log \bbE\left[ \left(W^{\beta_c+u}_n\right)^p \right]\le  \frac{\log n}{n}.
\end{equation}
We then use Proposition \ref{comparisionprim} to conclude.
From Proposition \ref{lemak} we have (we replace the constraint $m_j\le n$ by $m_{j}-m_{j-1}\le n$ for every $j$)
\begin{equation}\label{trak2}
\frac{ \bbE\left[ \left(W^{\beta_c+u}_n\right)^p \right]}{\bbE\left[ \left(W^{\beta_c}_n\right)^p \right]}\le 1+\sum_{k=1}^\infty   \left(C u \sum_{m=1}^n \cK_{\beta_c}^{(p)}(m) \right)^k
\end{equation}
The choice we made for the value of $n$ in \eqref{zesetup} combined with Proposition \ref{bestpropz} yields that if $\delta $ is chosen sufficiently small
\begin{equation}\label{finaliz}
Cu \sum_{m=1}^n \cK_{\beta_c}^{(p)}(m)\le 1/2.
\end{equation}
Combined with  \eqref{trak2} and using Theorem~\ref{unitheor}
\begin{align*}
	\bbE\left[ \left(W^{\beta_c+u}_n\right)^p \right]\le 2 \bbE\left[ \left(W^{\beta_c}_n\right)^p \right] \le C \log  n.\tag*{\qed}
\end{align*}

\subsection{Proof of the lower bound in Proposition~\ref{intermediate}}
We set $p_n:=1+\frac 2d-\frac{1}{\log n}$.

The first step is to show convergence in probability for a suitable coupling between $W_n^{\beta_c}$ and $W_n^{\beta_n}$.
More precisely, for this proof only we let $\tilde W_n^{\beta_n}$ denote a variable with the same distribution as $W_n^{\beta_n}$ but such that $\bbE\left[\tilde W_n^{\beta_n} \ \middle| \ W_n^{\beta_c} \right]=W_n^{\beta_c}$ (the existence of such a coupling is the content of Strassen's theorem \cite[Theorem~3.A.4]{SS07}).
We are going to prove that under this martingale coupling, for any $M\ge 0$
\begin{equation}\label{toaprove}
 \lim_{n\to \infty} \bbE\left[|\tilde W_n^{\beta_n}- W_n^{\beta_c}|^{p_n}\ind_{W_n^{\beta_c}\le M}\right]=0.
\end{equation}
This implies that
$\tilde W_n^{\beta_n}$ converges in probability to  $W_\infty^{\beta_c}$.
We use the following inequality (valid for $a\in [0,M]$) with $a=W_n^{\beta_c}$ and $b= \tilde W_n^{\beta_n}- W_n^{\beta_c}$,
\begin{equation}
 (a+b)^p -a^p \ge p b a^{p-1}+ c_M \min(b^2,|b|^p).
\end{equation}
Due to the martingale property the term $p b a^{p-1}$ has conditional expectation zero and we obtain
\begin{multline}\label{pasfk}
	\bbE\left[\min\left(|\tilde W_n^{\beta_n}- W_n^{\beta_c}|^{p_n},
	(\tilde W_n^{\beta_n}- W_n^{\beta_c})^{2}\right)\ind_{W^{\beta_c}_n\leq M}\right]\\
\le C_M \E\left[\left( (\tilde W_n^{\beta_n})^{p_n}-(W_n^{\beta_c})^{p_n}\right)\ind_{W^{\beta_c}_n\leq M}\right]
\le C_M\E\left[(\tilde W_n^{\beta_n})^{p_n}-(W_n^{\beta_c})^{p_n}\right].
\end{multline}
Then setting 
$u_n= (\beta_n-\beta_c)$, the assumption on $\beta_n$   implies that
\begin{equation}\label{touziro}
\lim_{n\to \infty} u_n  \log (n)\sum_{m=1}^n \cK_{\beta_c}^{(p_n)}(m)=0
\end{equation}
Hence using \eqref{trak2} to estimate the r.h.s in \eqref{pasfk} we obtain that
\begin{equation}
 	\lim_{n\to \infty}\bbE\left[\min\left(|\tilde W_n^{\beta_n}- W_n^{\beta_c}|^{p_n},
	(\tilde W_n^{\beta_n}- W_n^{\beta_c})^{2}\right)\ind_{W^{\beta_c}_n\leq M}\right]=0,
\end{equation}
which is equivalent to \eqref{toaprove}.

\medskip

Next, we prove $W_n^{\beta_n}\to W_\infty^{\beta_c}$ for the usual coupling (both partition functions are realized from the same $\omega$).
Note that since the limit has expectation $1$, convergence in probability implies convergence in $L^1$ and we can thus content ourselves with a proof of the former.

For fixed $n$, $W_n^\beta$ is continuous in $\beta$, thus if $m_n\to \infty$ sufficiently slowly we have
\begin{equation}\label{firstpart}
	\lim_{n\to \infty}\bbE\left[ |W^{\beta_n}_{m_n}- W^{\beta_c}_{m_n}| \right]=0.
\end{equation}
One can check with soft arguments that any $m_n=o(\log n)$ works or use a diagonal argument.

Let $\varphi(x)= \frac{x^2}{2}\ind_{|x|\le 1}+ (|x|-\frac{1}{2})\ind_{|x|> 1} $
and $\varphi_M(x)=M^2\varphi(x/M)$.
To conclude we only need  show that $|W^{\beta_n}_{n}-W^{\beta_n}_{m_n}|$ converges to zero in probability or equivalently that for every $M-1> 1$,
\begin{equation}\label{truncaM}
\lim_{n\to \infty}\bbE\left[ \varphi\left(W^{\beta_n}_{n}-W^{\beta_n}_{m_n}\right) \ind_{\{W^{\beta_n}_{m_n} \le M-1\}}\right]=0.
\end{equation}
The function $y\mapsto \varphi(y-x)$    as well at its first derivative cancel at $x$, and its second derivative equals $\ind_{[x-1,x+1]}$.  When $|x|\le M-1$, the function $y\mapsto \varphi_M(y)-\varphi_M(x)-(y-x) \varphi'_M(x)$  has second derivative $\ind_{[-M,M]}\ge \ind_{[x-1,x+1]}$.
We have thus
\begin{align}\label{by_construction}
 \varphi(y-x)\ind_{\{ |x|\le M-1\}} \le \varphi_M(y)-\varphi_M(x)-(y-x) \varphi'_M(x).
\end{align}
Using the martingale property for $W^{\beta_n}_{n}-W^{\beta_n}_{m}$ to cancel the term involving $\varphi'_M(x)$, we have
\begin{equation}\label{spod}
 \bbE\left[ \varphi\left(W^{\beta_n}_{n}-W^{\beta_n}_{m}\right)
 \ind_{\{ |W^{\beta_n}_{m}|\le M-1\}}| \ \cF_m \right]\le  \bbE\left[  \varphi_M\left(W^{\beta_n}_{n}\right) -  \varphi_M\left(W^{\beta_n}_{m}\right) \ | \ \cF_m\right].
\end{equation}
We conclude the proof of \eqref{truncaM} by observing that for all $M\ge 1$
\begin{equation}
	\lim_{n\to \infty}\bbE\left[ \varphi_M( W^{\beta_n}_n)- \varphi_M( W^{\beta_n}_{m_n})\right]	= 0
 \end{equation}
 Indeed the quantity is nonnegative by \eqref{spod},  and we have by convex comparison (Lemma \ref{monoconvex}),
 \begin{equation}
 \bbE\left[ \varphi_M( W^{\beta_n}_n)- \varphi_M( W^{\beta_n}_{m_n})\right]\le
  \bbE\left[ \varphi_M( W^{\beta_n}_n)\right]-\bbE\left[ \varphi_M( W^{\beta}_{m_n})\right]
 \end{equation}
and  both terms in the r.h.s.\  converge to $\bbE[ \varphi_M( W^{\beta}_{\infty})]$
 (it follows from the converence in probability of $\tilde W^{\beta_n}_n$ and $W^{\beta}_{m_n}$ to $W^{\beta_c}_{\infty}$ combined with uniform integrability.

\qed

\subsection{Two other applications for Proposition \ref{lemak}}
\label{sec:2other}

We  first provide  an effective way to estimate the quantity $\sum_{n\le N}\cK_\beta^{(p)}(n)$ appearing in \eqref{trak2} in the case where $\beta\in (0,\beta_c)$. We then apply this bound to prove a part of Theorem~\ref{critinbeta}, and the Lipschitz continuity of $\p(\beta)$ (which is part of Proposition~\ref{strimono}).

\begin{lemma}\label{superlema}
Given $0<\beta_0<\beta_1<\beta_c$ and $p_1\in(1+\frac{2}{d},p^*(\beta_1))$, there exists a constant $C$ such that for all $\beta\in [\beta_0,\beta_1]$,´ $p\in [p_1,\p(\beta))$ and $N\in\N$
	\begin{align}\label{oiopif}
	\sum_{n\le N}\cK_\beta^{(p)}(n)\leq  C \bbE\left[ (W^{\beta,\star}_N)^p\right].
	\end{align}
	In particular we have
	\begin{equation}\label{veobt}
	\sum_{n\ge 1}\cK_\beta^{(p)}(n)\leq  C \bbE\left[ (W^{\beta,\star}_\infty)^p\right].
	\end{equation}

\end{lemma}

\begin{proof}[Proof of Lemma \ref{superlema}]
 We first  control the sum of $\bbE\left[\hat W^{\beta}_n(x)^{p}\right]$.
Let $A_i(n)=\{W_n^*\in [e^{i-1},e^{i})\}$ and fix $q\in(1+\frac 2d,p_1)$. For any $i\ge 1$
\begin{align*}
\sum_{n= 1}^N\sum_{x\in \bbZ^d} \E\left[\hat W_n^\beta(x)^p\1_{A_i(n)}\right]&\leq e^{i(p-q)}\sum_{n=1}^N \sum_{x\in \bbZ^d} \E\left[\1_{A_i(n)}\hat W_n^\beta(x)^{q}\right]\\
&\leq e^{ip}\E\left[ \sum_{k=0}^N\1_{\{
\tau_{e^{i-1}}= k\}}\sum_{n=k\vee 1}^{N} \sum_{x\in \bbZ^d} \E\left[\left(\frac{\hat W^{\beta}_n(x)}{W^{\beta}_k}\right)^{q} \ \middle |\ \cF_{k}\right]\right]\\
&\le e^{ip}  \bbP\left( \tau_{e^{i-1}}\le N\right)\sum_{m\ge 0} \sum_{x\in \bbZ^d} \E\left[\hat W^{\beta_1}_m(x)^{q}\right]
	\end{align*}
	In the last line we used Jensen's inequality and convex comparison.
	We then obtain the desired inequality -- $\sum_{n\leq N}\sum_x\E[\hat W_n^{\beta}(x)^p]\leq C\E[(W_n^{\beta,\star})^p]$ -- by summing over $i$
	(the sum over $m$ and $x$ is finite by Proposition \ref{localCLT}).
  Let us now deal with
	 $\E[\hat W_n(x)^2 W_n^{p-2}]$ when $p\ge 2$. By H\"older,
\begin{align*}
\E[\hat W_n(x)^2 W_n^{p-2}|\cF_{n-1}]&\leq \E[\hat W_n(x)^p|\cF_{n-1}]^{2/p}\E[W_n^{p}|\cF_{n-1}]^{(p-2)/p}\\
&\leq \E[\zeta_\beta^p] W_{n-1}(X_n=x)^2W_{n-1}^{p-2}.
\end{align*}
Moreover,
\begin{align*}
\E\left[(W_{n-1}^\beta)^{p-2}\sum_x W_{n-1}(X_n=x)^2\right]=\frac{1}{\operatorname{Var}[\zeta_\beta]}\E\left[W_{n-1}^{p-2} (W_n-W_{n-1})^2\right],
\end{align*}
thus
\begin{align*}
\sum_{n\leq N}\sum_x \E[W_n^{p-2}W_n(x)^2]&\leq \frac{\E[\zeta_\beta^p]}{\operatorname{Var}[\zeta_\beta]}\sum_{n\leq N}\E[W_{n-1}^{p-2}(W_n-W_{n-1})^2]\\
&\leq \frac{\E[\zeta_\beta^p]}{\operatorname{Var}[\zeta_\beta]}\E\left[(W_{N}^*)^{p-2}\sum_{n\leq N}(W_n-W_{n-1})^2\right]\\
&\leq \frac{\E[\zeta_\beta^p]}{\operatorname{Var}[\zeta_\beta]}\E\left[(W_{N}^*)^p\right]^{(p-2)/p}\E\left[\left(\sum_{n\leq N}(W_n-W_{n-1})^2\right)^{p/2}\right]^{2/p}\\
&\leq C_p\frac{\E[\zeta_\beta^p]}{\operatorname{Var}[\zeta_\beta]}\E\left[(W_{N}^*)^p\right],
\end{align*}
where the last inequality is the BDG-inequality. The claim follows from $\E[(W_\infty^*)^p]\leq \frac{C}{\p-p}$ uniformly over $\beta\in[\beta_0,\beta_1]$.
\end{proof}

\begin{proof}[Proof of the upper bound in Theorem~\ref{critinbeta}]

Let us introduce a notation for the bound on the partition function displayed in \eqref{enplasse}
\begin{equation}
\cZ^\beta_n(w):=
1+ \sum_{k\ge 1} \sum_{0<i_1<\dots<i_k\le n} w^{k} \prod_{j=1}^k\cK_\beta^{(p)}(i_{j}-i_{j-1}).
\end{equation}
As shown in \cite{L25b}, the exponential growth rate of $ \cZ^\beta_n(w)$ can be controlled by replicating the proof of \cite[Theorem 2.2]{GiacBook}. More precisely we have for any $w>0$ (see \cite[Equation (23)]{L25b})
\begin{equation}\label{dropp}
 \limsup_{n\to \infty} \frac{1}{n}  \log \cZ^\beta_n(w)\le \varphi(w) \quad \text{ where }  \quad \sum_{n\ge 1} e^{-n\varphi(w)}\cK_\beta^{(p)}(n)= \frac{1}{w}.
\end{equation}
From \eqref{enplasse} and \eqref{dropp} we deduce that
\begin{equation}\label{foiopic}
\tf(p,\beta_p+u)\le \varphi(Cu).
\end{equation}
To conclude we need to estimate $\varphi(w)$. Using \eqref{oiopif}, Theorem~\ref{criticalmomentheo} and summation by parts, we obtain
\begin{multline}
 \frac{1}{w}=\sum_{n\ge 1} e^{-n\varphi(w)}\cK_\beta^{(p)}(n)\le   C \varphi(w)\sum_{N\ge 1} e^{-N\varphi(w)} \bbE\left[  (W^{\beta,\star}_N)^p\right] \\ \le C'  \varphi(w) \sum_{N\ge 1} e^{-N\varphi(w)} N^{\kappa(p)\wedge 1}\le C'' \varphi(w)^{-\kappa(p)\wedge 1}.
\end{multline}
yielding $\varphi(w)\le w^{\frac{1}{\kappa(p)\wedge 1}}$ and we may conclude using \eqref{foiopic}.
\end{proof}

Let us conclude this section with the final application.
\begin{proposition}\label{neufcat}
Given $[\beta_0,\beta_1]\subset (0,\beta_c)$, there exists a constant $C>0$ such that if $\beta\in [\beta_0,\beta_1)$ and $u>0$ are such that $\beta+u\le \beta_1$, then
\begin{equation}
 p^*(\beta+u)\ge p^*(\beta)-Cu.
\end{equation}
Moreover, there exists $C>0$ such that for all $u>0$ small enough
\begin{align}\label{at_beta_c}
\p(\beta_c-u)\leq \p(\beta_c)+Cu^{1/3}|\log u|^{4/3}.
\end{align}

\end{proposition}

\begin{proof}
Take $q=\p(\beta_0)$. Applying Proposition~\ref{lemak} with $p=\p(\beta+u)$ gives, with $C=C_q$,
\begin{align*}
C u \sum_{n\ge 1}\cK_\beta^{(\p(\beta+u))}(n) \ge 1.
\end{align*}
Indeed, if the l.h.s.\ in the above equals $r<1$, \eqref{enplasse} gives 
\begin{align*}
\E\left[(W^{\beta+u}_n)^{\p(\beta+u)}\right]\leq \frac{\E\left[(W_n^\beta)^{\p(\beta+u)}\right]}{1-r}.
\end{align*}
Fatou together with Theorem~\ref{unitheor} imply that the l.h.s.\ diverges
(using $\E[(W^{\beta+u}_\infty)^{\p(\beta+u)}]=\infty$)
 and the strict monotonicity $\p(\beta+u)<\p(\beta)$ implies that the r.h.s.\ is bounded, yielding a contradiction.
%
On the other hand, combining  Theorem~\ref{unitheor} with Lemma~\ref{superlema}, for any $p_1\in(1+\frac 2d,p^*(\beta_1))$, we obtain that for every $\beta\in [ \beta_0,\beta_1]$ we have (for some other $C'>0$)
\begin{equation}
 \sum_{n\ge 1}\cK^{(p^*(\beta+u))}_\beta(n)\leq  \frac{C'}{p^*(\beta)-p^*(\beta+u)}.
\end{equation}
The combination of the two inequalities yield the desired result.

\medskip We now prove \eqref{at_beta_c}. Given $N\ge 1$  we let $p_N=1+\frac 2d-\frac 1{\log N}$.
 Given $u\in (0,\beta_c)$
by convex comparison and Proposition~\ref{bestpropz} we have
\begin{align*}
\sum_{n\leq N}\cK_{\beta_c-u}^{(p_N)}(n)\leq \sum_{n\leq N}\cK_{\beta_c}^{(p_N)}(n)\leq C(\log N)^3\log\log N.
\end{align*}
We apply the above to  $N=N_u:=e^{\delta (u|\log u|)^{-1/3}}$ where $\delta$ is chosen such that $Cu(\log N)^3\log\log N\le 1/2$. Then  Proposition~\ref{lemak} yields for $u\in (0,\beta_c-\beta_2)$
\begin{align}\label{grossecompa}
\bbE\left[(W_N^{\beta_c})^{p_N}\right]\leq \bbE\left[(W_N^{\beta_c-u})^{p_N}\right]\sum_{k=0}^\infty \left(Cu(\log N)^3\log\log N\right)^k\leq 2\bbE\left[(W_N^{\beta_c-u})^{p_N}\right].
\end{align}
By \eqref{slightly_below_pc} the l.h.s. of \eqref{grossecompa} is bounded from below by $\frac{c\log N}{\log\log N}$ and by Theorem~\ref{unitheor} the r.h.s. is bounded from above by $\frac{C}{\p(\beta_c-u)-p_N}$. By rearranging the inequality we obtain, as desired,
\begin{align*}
\p(\beta_c-u)\leq 1+\frac 2d-\frac{1}{\log N}+C'\frac{\log \log N}{\log N}\leq 1+\frac 2d+C''u^{1/3}|\log u|^{4/3}.\tag*{\qedhere}
\end{align*}
\end{proof}

\section{Lower bound for usual free energy (Gaussian case)}\label{free_lower}

\subsection{The overall strategy}

The idea is to apply an improved version of the finite volume criterion used in \cite{JL_ASENS} to prove that $\f(\beta)<0$ for all $\beta>\beta_c$. The following is taken from \cite{BCT25}:

\begin{lemma}\label{finite}
 There exists $\eta_0>0$ such that the following holds. If there exists $A_n\in\cF_n$ such that
\begin{align}\label{target}
	\bbP\left(\omega\in\ A_n\right)^{1/2}+\sup_{|x|\leq \sqrt n} \bbE\left[\theta_{0,x} W^{\beta}_n \ind_{A_n^c}\right]^{1/2}\leq \eta_0,
\end{align}
then we have  
\begin{align*}
	\forall k \ge 1, \quad 	 2\log \bbE\left[\sqrt{W_{nk}^\beta}\right]&\leq - k,\\
\f(\beta)&\le -\frac{1}{n}.
\end{align*}
\end{lemma}

The proof can be found in Appendix~\ref{app_finite}.
To prove the lower bound in Theorem~\ref{lyapcrit}, we  consider the above Lemma with $\beta=\beta_c+u_n$, for an adequate sequence of $(u_n)_{n\ge 1}$ tending to zero, and construct  $A_n$ satisfying \eqref{target} for $n$ sufficiently large
(we simply write $u$ in most of the proof).
This is also going to yield a proof of  \eqref{intermediate_lower}
in Proposition \ref{intermediate}.
The rigorous derivation of these two results will appear in the next subsection where $A_n$ is properly defined. Since the definition of $A_n$ is quite intricate,
we explain the motivations behind it in the remainder of this section. 

\medskip Let us first recall the strategy used  in \cite{JL_ASENS} to prove $\f(\beta)<0$ beyond $\beta_c$.
We  fix a scale $t\ll n$, and consider the partition functions $\theta_{r,x}W_{t}$ for $r\in [0,n-t]$ and $|x|\le R \sqrt{n}$. One possibility  is to consider the event
\begin{equation}\label{defa0}
A^0_n:=\bigcup_{r\in \lint 0,n-t\rint} \bigcup_{|x|\le R \sqrt{n}}\left\{ \theta_{r,x}W^{\beta_c+u}_{t}  \ge T    \right\}.
\end{equation}
for an adequate threshold $T$ which makes $A^0_n$ unlikely.
The issue with this approach is that we do not have a direct quantitative control on the tail distribution of $W^{\beta_c+u}_{t}$ (note for instance  that in the optimal tail bounds from \cite[Corollary~4.5]{JL_ASENS} the constant depends on the free energy $\f(\beta)$, which is the quantity we want to control in the first place). On the other hand, Proposition \ref{RN_lower} (and also Proposition \ref{keytrop} in the other direction) provides us precise information on the behavior at $\beta_c$, which we want to exploit.

\medskip

To make the critical partition function appear, we introduce a simple coupling which allows us to rewrite the partition function at inverse temperature $\beta_c+u$ as a product of two terms: a critical partition function and another partition function constructed using the critical polymer measure (instead of simple random walk)  and an independent environment. We set
\begin{align*}
	v=2\beta_cu+u^2
\end{align*}
and, enlarging the probability space, we let $\go^{(1)}$ and $\go^{(2)}$ be independent standard Gaussian environments satisfying
\begin{equation}
 (\beta_c+u) \ \go= \beta_c\go^{(1)}+ \sqrt{v}\go^{(2)}.
 \end{equation}
We write $\bbP=\bbP^{(1)}\otimes \bbP^{(2)}$ and with a little abuse of notation use $\bbP^{(1)}$ and $\bbE^{(1)}$ to denote conditional probability and expectation with respect to $\go^{(2)}$.
This decomposition of $\go$ allows us to write $W_n^{\beta_c+u}$ as
\begin{equation}\begin{split}\label{replacing}
	W_n^{\beta_c+u}&=E\left[e^{\beta_c\sum_{i=1}^n\omega^{(1)}_{i,X_i}-n\frac{\beta_c^2}{2}+\sqrt{v}\sum_{i=1}^n\omega^{(2)}_{i,X_i}-n\frac{v}2}\right]=W_n^{(1)} Z_n,\\
    \text{ where } \quad W_n^{(1)}&:=   E\left[e^{\beta_c\sum_{i=1}^n\omega^{(1)}_{i,X_i}-n\frac{\beta_c^2}{2}}\right], \quad
   \frac{\dd P^{(1)}_n}{\dd P} :=  \frac{e^{\beta_c\sum_{i=1}^n\omega^{(1)}_{i,X_i}-n\frac{\beta_c^2}{2}}}{W^{(1)}_n},\\ 
   Z_n&:= E^{(1)}_n \left[e^{\sqrt{v}\sum_{i=1}^n\omega^{(2)}_{i,X_i}-n\frac{v}{2}}\right].
   \end{split}
\end{equation}

 The important point is that $W^{(1)}_n\stackrel{(d)}{=} W^{\beta_c}_n$ and $P^{(1)}_n\stackrel{(d)}{=}P^{\beta_c,\go}_n$.
 Now we can be more precise about our event $A_n$: while it is not going to have a simple form similar to \eqref{defa0}, it is going to be of the same general form,
$$A_n:=\bigcup_{r\in 0,n-t} \bigcup_{|x|\le R \sqrt{n}} \theta^{-1}_{r,x}F_n,  $$
where $\theta_{r,x}$ denote the shift operator, and the event $F_n$ is one that only involves the environments $\omega^{(i)}$ in a small region of space and time to preserve some independence.
They key difference is that $F_n$ is 
a composite event that combines two rare properties for $\go^{(1)}$ and $\go^{(2)}$.

\medskip

The part involving $\go^{(1)}$ is the simplest to describe.
We want $W^{(1)}_t$ to be large, but additionally we also require that it has a rapid growth. The reason for including this constraint is that it allows us to control the decay of correlation for the events $(\theta^{-1}_{r,x}F_n)_{r\ge 1, x\in \bbZ^d}$ in the same way as in the proof of Lemma \ref{simplekey3}. For the part involving $\go^{(2)}$, the issue is that $Z_n$ is a partition function under the polymer measure $P_n^{(1)}$, which is hard to control. We need to find a simple variable that captures the main source of fluctation for $Z_n$.
A good candidate is 
\begin{equation}\label{defvarpi}
	\varpi_n:= \sum_{k=1}^n \sum_{x \in \Z^d} P^{(1)}_n(X_k=x) \omega^{(2)}_{k,x}.
\end{equation}
The quantity  $\varpi_n$ corresponds to the expectation (w.r.t. $P^{(1)}_n$) of the first term in the Wick expansion of $E^{(1)}_n [ e^{\sqrt{v}\sum_{i=1}^n\omega^{(2)}_{i,X_i}-n\frac{v}{2}}]$.
Its variance is given by
\begin{align*}
	H^{(1)}_n:= \sum_{j=1}^n P^{(1)}_n(X_j=x)^2,
\end{align*}
hence we may hope that the fluctuation of $\log Z_n$ are large when $H^{(1)}_n$ is large. This is corroborated by the following lemma.

\begin{lemma}\label{lert}
Setting  $\alpha_n(k,x):=P^{(1)}_n(X_k=x)$ and $\gamma_n(X):=\frac{\sum_{k=1}^n\alpha_n(k,X_k)}{H_n^{(1)}}$, we have
\begin{align}
	\E^{(2)}[Z_{n} | \ \varpi_n ] &= E_n^{(1)}\left[\exp\left(\sqrt{v}\gamma_n(X)\varpi_n - \frac{v}{2}\gamma_n(X)^2 H_n^{(1)}  \right)\right].\label{withgamman_first}
\end{align}
\end{lemma}

\begin{proof}
Using Fubini, the proof is reduced to showing that
\begin{equation}\label{fubreduce}
 \bbE^{(2)}\left[e^{\sqrt{v}\sum_{i=1}^n\omega^{(2)}_{i,X_i}-n\frac{v}{2}} \middle | \ \varpi_n \right]= \exp\left(\sqrt{v}\gamma_n(X)\varpi_n- \frac{v}{2}\gamma_n(X)^2 H_n^{(1)}  \right).
\end{equation}
For a fixed path $X$ we let $Y_X := \sum_{k=1}^n \omega^{(2)}_{k,X_k}$ and note that the vector $(Y_X, \varpi_n)$ is a centered bivariate Gaussian. An orthogonal decomposition yields
\begin{equation}
 Y_X=:  \frac{\E^{(2)}[Y_X\cdot \varpi_n]}{\bbE^{(2)}[\varpi_n^2]}  \varpi_n+ Y'_X
\end{equation}
where $Y'_X$ is a centered Gaussian independent of $\varpi_n$ with variance $n- \frac{\E^{(2)}[Y_X\cdot \varpi_n]^2}{\bbE^{(2)}[\varpi_n^2]}$. Thus
\begin{equation}
  \bbE^{(2)}\left[e^{\sqrt{v}\sum_{i=1}^n\omega^{(2)}_{i,X_i}-n\frac{v}{2}} \middle | \ \varpi_n \right]= \exp\left(\sqrt{v}\frac{\E^{(2)}[Y_X\cdot \varpi_n]}{\bbE^{(2)}[\varpi_n^2]} \varpi_n-
  \frac v2    \frac{\E^{(2)}[Y_X\cdot \varpi_n]^2}{\bbE^{(2)}[\varpi_n^2]}   \right).
\end{equation}
Since $\bbE^{(2)}[\varpi_n^2]=H^{(1)}_n$, to conclude the proof of \eqref{fubreduce} we only observe that
\begin{equation}
 \E^{(2)}[Y_X\cdot \varpi_n]
= \sum_{j,k=1}^n \sum_{y\in\bbZ^d} \alpha_n(j,y) \E^{(2)}[\omega^{(2)}_{k,X_k}\omega^{(2)}_{j,y}]
= \sum_{k=1}^n \alpha_n(k,X_k) = \gamma_n(X)H_n^{(1)}.\tag*{\qedhere}
\end{equation}
\end{proof}
We can now finish the explanation for the $\omega^{(2)}$-part of the event $F_n$. Since $\E^{(1)}_n[\gamma_n(X)]=1$, in spirit \eqref{withgamman_first} is similar to  $\exp(\sqrt{v}\varpi_n - \frac{v}{2} H_n^{(1)})$.
Thus, in addition to rapid growth for $W^{(1)}_k$ until time $t$, the event $F_n$ also requires that $H^{(1)}_n$ and $\varpi_n$ are large.
However, in practice the distribution of $\gamma_n(X)$ is difficult to evaluate and we need to perform a small modification: we introduce a restriction to space-time sites which are visited with high probability. This modification allows us to control better the distribution of $\gamma_n$ present in  \eqref{withgamman}.
We set thus
\begin{equation}\begin{split}
	\alpha_n^{(\eps)}(k,x)&:=P_n^{(1)}(X_k=x)\1_{\{P_n^{(1,A)}(X_k=x)\geq \eps\}},\\
                 \varpi_n^{(\eps)}&:=\sum_{k=1}^n\sum_{x\in \bbZ^d} \alpha_n^{(\eps)}(k,x) \go_{k,x},\\
                 H^{(1,\eps)}_n&= \sum_{k=1}^n\sum_{x\in \bbZ^d} 	\alpha_n^{(\eps)}(k,x)^2,\\
                 \gamma_n^{(\eps)}(X)&:=\frac{\sum_{k=1}^n  \alpha^{(\gep)}(k,X_k)}{H_n^{(1,\eps)}},  
                \end{split}
\end{equation}
where by convention $\gamma_n^{(\eps)}(X)  = 1$ if $H_n^{(1,\eps)}=0$. The specific value of $\eps$ we use in the proof is determined by Lemma~\ref{overlaplemma}. With the above definition we have    $E^{(1)}_n[ \gamma_n^{(\eps)}(X)]=1$ and $\gamma_n^{(\eps)}(X)\le \gep^{-1}$, thus
\begin{equation}\label{biggerthangep2}
 P^{(1)}_n\left(\gamma_n^{(\eps)}(X)\ge 1/2\right)\ge \frac{\gep}{2}.
\end{equation}

Note that Lemma \ref{lert} remains valid with this modification (with an unmodified proof).

\begin{lemma}\label{verbalert}
For any $A$ and $\gep>0$, we have
\begin{align}\label{withgamman}
	\E^{(2)}\left[Z_{n} \ \middle|\  \varpi_n^{(\gep)} \right] &= E_n^{(1)}\left[\exp\left(\sqrt{v}\gamma^{(\gep)}_n(X)\varpi_n^{(\gep)} - \frac{v}{2}\gamma^{(\gep)}_n(X)^2 H_n^{(1,\gep)}  \right)\right].
\end{align}
\end{lemma}

\subsection{Definition of $A_n$ and auxiliary results}

We need to specify a couple of parameters
\begin{equation}\begin{split}
u_n&:= \frac{K (\log \log n)^3}{\color{red}\log n},   \quad            R_n= \log n, \quad
 t= \sqrt{n}e^{-M(\log \log n)^2-\frac{\log n}{\color{red}3d \log \log n}}, \\ &r_1= t^{d}= n^{\frac d 2}
e^{-dM(\log \log n)^2-\frac{\log n}{\color{red}3 \log \log n}}, \quad
r_2= e^{\frac{\log n}{\color{red} 3\log \log n}}
\end{split}\end{equation}
Here $M$ is as in Lemma~\ref{simplekey3}(ii) and $K$ will be chosen sufficiently large in the proof of Lemma~\ref{sufficient1}. Let also $s_0$ be some fixed large parameter,
$\tilde Z:=\mathrm{argmax} \ \hat W_{\hat \tau_{r_1}}(\cdot)$ and set
\begin{equation}\label{def_An}\begin{split}
	F^{(0)}_n(m,z)&:=\left\{ \forall  s\in\left[s_0,  r_1\right],  \hat \tau^{(1)}_s\le s^{1/d} \ ; \ \hat \tau^{(1)}_{r_1}=m ; \tilde Z=z \right\},\\
	F^{(0)}_n&:=  \bigcup_{m=1}^{t}\bigcup_{z\in \bbZ^d}  F^{(0)}_n(m,z) =\left\{ \forall  s\in\left[s_0,  r_1\right],  \hat \tau^{(1)}_s\le s^{1/d} \right\},\\
	F^{(1)}_n&:= \left\{ W^{(1)}_{t}\ge r_2 \ ;  H^{(\gep,1)}_{t}\ge \zeta \frac{\log n}{\log \log n}\right\}, \\
	F^{(2)}_n&:=\left\{    \varpi^{(\eps)}_{t}\ge \frac{1}{2}\sqrt{v}  H^{(\gep,1)}_{t} \right\},\\
	F_n &:= \bigcup_{m=1}^{t}\bigcup_{z\in \bbZ^d}  F^{(0)}_n(m,z)\cap \theta_{m,z}^{-1} \left(F^{(1)}_n\cap F^{(2)}_n\right),\\
	A_n&:= \bigcup_{r=0}^{n-{2t}}\bigcup_{|x|\le (R+1)\sqrt{n}} \theta^{-1}_{r,x} (F_n).
\end{split}\end{equation}

In words, on the event $A_n$, there exists a starting point $(r,x)$ from which a subsequence of point-to-point partition function  increase rapidly to $r_1$ (this is the $F^{(0)}_n$ part). Furthermore the partition function starting from the space-time point where $r_1$ is reached for the first time reaches $r_2$ and
produce a large value for $H^{(\gep,1)}_{\tau_{r_2}}$ (this is the $F^{(1)}_n$ part). Finally, the shifted version of $\varpi^{(\gep)}$ starting from the same point is anomalously large for this system (this is $F^{(2)}_n$).

\medskip Let us try to provide some motivation for our choice of parameters.
First let us note that on the event $F_n$ we have
\begin{equation}\label{keye}
W^{(1),\star}_{2t}\ge r_1r_2=n^{d/2}e^{-dM (\log\log n)^2}.
\end{equation}
Remark \ref{interesting} (we ignore the effect of finite time horizon and $\star$) indicates that, for $M$ large, the threshold $T=r_1r_2$ is slightly below the typical value of
\begin{align*}
	\max_{r\le n-2t,\ |x|\le (R+1)\sqrt{n}} \theta_{r,x} W^{(1)}_{2t}.
\end{align*}
What makes the event $A_n$ unlikely under $\bbP$ is the additional requirement on $\go^{(2)}$ present in $F^{(2)}_n$
(in designing the event, we fixed the value of $r_1r_2$ before deciding on the relation between $r_1$ and $r_2$).
%

\medskip The event $F^{(0)}_n$ imposes rapid growth of the partition function, which (as illustrated by the proof of Lemma \ref{probdea2} item $(ii)$), is a useful to control correlation between the various translations of the event.
The choice $t=r^{1/d}_1$ stems from the fact that $t$ is the time horizon associated with the event $F^{(0)}_n$, and  we do not want to increase it when adding the extra constraint entering in $F_n$ (which is $\cF_{2t}$ measurable).

Finally $r_2$ is fixed so that the event $W^{(1)}_t\ge r_2$ is typical when $W^{(1),\star}_\infty\ge r_2$. Not constraining the growth to be fast in this second step helps in the evaluation of $H^{\gep,1}_{t}$ (as illustrated in Lemma \ref{overlaplemma} below).
More precisely the restriction $t\ge \exp((\log r_2)(\log \log r_2))$ in Lemma \ref{overlaplemma} is dictated by Proposition \ref{RN_lower}.

\medskip In view of Lemma \ref{finite} it will be sufficient to prove the two following statements, which we do in Section \ref{secsuf1} and \ref{secsuf2} respectively.
\begin{lemma}\label{sufficient1}
For $A_n$ defined as above we have
\begin{equation}\label{todo1}
\lim_{n\to \infty} \bbP(A_n)=0.
	\end{equation}
\end{lemma}
The second statement has a more involved proof and is elevated to the rank of proposition.
\begin{proposition}\label{sufficient2}
 For $A_n$ defined as above we have
\begin{equation}\label{todo2}
\liminf_{n\to \infty} \inf_{|x|\le \sqrt{N}}\bbE\left[ \theta_x W^{\beta_c+u}_n \ind_{A_n}\right]=1.
	\end{equation}

\end{proposition}

Let us now shortly expose how our main results can be derived from the above.
\begin{proof}[Proof of the lower bound in Theorem~\ref{thm_free} and of \eqref{intermediate_lower} in Proposition \ref{intermediate}]

Lemmas~\ref{finite} and \ref{sufficient1} together with Proposition \ref{sufficient2} yield that for $n$ sufficiently large  we have
$|\f(\beta+u_n)|\ge n^{-1}.$
The monotonicity of $\f$ and the value of $u_n$ are then sufficient to establish the desired lower bound for $\f(\beta+u)$.

\medskip

Now Lemma \ref{finite} (used with $k=n$) also implies that
\begin{equation}
\lim_{n\to \infty} \bbE\left[ \sqrt{ W^{\beta+u_n}_{n^2}} \right]=0.
\end{equation}
Now the monotonicity in $n$ and $u$ in the above implies that
\eqref{intermediate_lower} holds with $C=3K$.
\end{proof}

Let us discuss briefly the tools that we will use to prove Lemma \ref{sufficient1} and Proposition \ref{sufficient2}.
Theorem~\ref{unitheor} and Lemma \ref{simplekey3} item (ii) provides an upper bound on the probability of $F^{(0)}_n$.
To obtain a (sharp) lower bound on the probability of $F^{(1)}_n$ we need the following.

\begin{lemma}\label{overlaplemma}
For $\beta=\beta_c$ there exist $c>0$ {\color{red} and $\eps>0$} such that, for all $n\ge e^{(\log s)(\log\log s)}$
\begin{align*}
\P\left( H^{(\gep)}_{n}\geq c\log s \  ;  W^{\beta_c}_n\ge s \right)\geq c s^{-(1+\frac 2d)}.
\end{align*}
\end{lemma}
This states roughly that conditionally on reaching $s$, {\color{red}there is a positive probability that} $H^{(\gep)}_n$ is of order $\log s$. The proof is postponed to the next subsection.
Finally, to obtain a bound on the probability of $F^{(2)}_n$, we rely on the following rather direct consequence of Lemma \ref{verbalert}.
%

%

\begin{lemma}\label{calcs}
We have
	\begin{align}
		\P^{(2)}\left(\varpi^{(\eps)}_n\ge  \frac{1}{2}\sqrt vH_n^{(1,\eps)} \right)&\leq e^{-\frac 18vH_n^{(1,\eps)}},\label{upper}\\
		\E^{(2)}\left[Z_{n}\1_{\{\varpi_n^{(\eps)}\ge  \frac{1}{2}\sqrt vH_n^{(1,\eps)}\}}\right]&\geq \frac{\eps }{4}.\label{lower}
	\end{align}
\end{lemma}

\begin{proof}
First, \eqref{upper} is the standard Chernov bound, since $\varpi_n^{(\eps)}$ is (conditioned w.r.t.\ the realization of $\go^{(1)}$) a centered Gaussian with variance $H_n^{(1,\eps)}$. For \eqref{lower}, we use Lemma \ref{verbalert} to get
	\begin{align*}
		\E^{(2)}\left[Z_n \ind_{\{\varpi_n^{(\eps)}\ge  \frac{1}{2}\sqrt vH_n^{(1,\eps)}\}}\right]&=\E^{(2)}\left[\E^{(2)}\left[Z_n\middle|\varpi_n^{\eps)}\right] \ind_{\{\varpi_n^{(\eps)}\ge  \frac{1}{2}\sqrt vH_n^{(1,\eps)}\}} \right]\\
						      &=\E^{(2)}\left[E_n^{(1)}\left[e^{\sqrt{v}\gamma_n^{(\eps)}(X)\varpi_n^{(\eps)} - \frac{v}{2}\gamma_n^{(\eps)}(X)^2 H_n^{(1,\eps)}}\ind_{\{\varpi_n^{(\eps)}\ge  \frac{1}{2}\sqrt vH_n^{(1,\eps)}\}}\right]\right]\\
						      &=  E_n^{(1)}\left[\bbP^{(2)}\left(  \varpi_n^{(\eps)}\ge  \big(\frac 1 2 - \gamma^{(\gep)}_n(X)\big) \sqrt vH_n^{(1,\eps)} \right) \right]  \\
						 &\geq \frac{1}{2}P_n^{(1)}\left(\gamma_n^{(A,\eps)}(X)\geq \frac{1}{2}\right) \ge \gep/4.
	\end{align*}
	where the third equality is obtained using the Cameron Martin Formula (and Fubini), and the last inequality is a consequence of \eqref{biggerthangep2}.
\end{proof}

{\color{red}Let us close this section by mentioning that the crucial use of Gaussianity in this section is the decomposition \eqref{replacing} of $\omega$ into a critical part $\omega^{(1)}$ and a remainder $\omega^{(2)}$ whose partition function can be approximated. We believe that other uses of the Gaussianity assumption, such as orthogonal decomposition, Gaussian change of density or the specific form of the moment generating function and the size-bias (see Section~\ref{spreprezent}), are merely technical and can be generalized without too much effort.}


\subsection{Proof of Lemma \ref{overlaplemma}}
 By combining Propositions~\ref{surmulti} (or more precisely
 \eqref{sanstar}) for a large but finite value of $k$, and Proposition~\ref{RN_lower}, we obtain that for $n\ge e^{(\log s)(\log\log s)}$ we have
 \begin{equation}\label{labase}
 \P\left( W^{\beta_c}_n\ge s \right)\ge cs^{-(1+\frac 2d)}.
 \end{equation}
 We thus need to show that typically $H^{(\gep)}_{n}$ is of order $\log s$ conditionally on $W^{\beta_c,\star}_n\geq s$.
 The idea of the proof is simple. We fix $a>1$, let $\sigma_i:=\inf\{t\geq 0\colon W_t^{(1)}\geq a^i\}$ and make the following observation: {\color{red}for $m=\lfloor\log_a s\rfloor -2$,}
\begin{equation}\label{zineq}
 H^{(\gep)}_{n}\ge \gep^2
 \sum_{i=1}^m\1_{\{ \max_{x\in \bbZ^d} P^{\beta_c,\go}_{n}(X_{\sigma_i}=x)\ge \eps \ ; \  \sigma_i\neq \sigma_{i+1}\} }=: \gep^2 G_s
\end{equation}
We are going to show that for some choice of $a$ (sufficiently large) and $\gep$ (sufficiently small, both independent of $s$) we have
\begin{equation}\label{mhalf}
\P\left(  \max_{x\in \bbZ^d} P^{\beta_c,\go}_{n}(X_{\sigma_i}=x)\ge \eps \ ; \  \sigma_i\neq \sigma_{i+1}  \ \middle| \  W^{\beta_c}_n\ge s \right)\geq \frac 12,
\end{equation}
which implies $\bbE[ G_s  | \  W^{\beta_c}_n\ge s  ]\ge \frac m2$ and thus by Markov inequality (applied to the positive variable $m-G_s$)
\begin{equation}
 \bbP\left( G_s\ge  \frac{m}{4}   \ \middle| \  \tau_s\leq e^{(\log s)(\log\log s)} \right) \ge \frac{1}{3}.
\end{equation}
Combined with \eqref{labase} and \eqref{zineq} this implies that
\begin{equation}
 \bbP\left( H^{(\gep)}_{n}\ge  \frac{\gep^2}{4} m \ ; \ W^{\beta_c}_n\ge s  \right) \ge \frac{c}{3} s^{-(1+\frac 2 d)}.
\end{equation}
which is the desired result.
To prove \eqref{mhalf}, we show that given $\eta>0$ there exist $\eps>0$ and $a$ such that, for all $1\leq i\leq m$,
\begin{align}
\P\left(\sigma_i=\sigma_{i+1} ; \tau_s<\infty \right)&<\eta s^{-(1+\frac 2d)}\label{this},\\
\P\left( \max_{x\in \bbZ^d} P^{\beta_c,\go}_{n}(X_{\sigma_i}=x)<\eps \ ;  \ \sigma_i\neq \sigma_{i+1} \ ; \ W^{\beta_c}_n\ge s \right)&<\eta s^{-(1+\frac 2d)},\label{that}
\end{align}
We note that \eqref{mhalf} follows by using \eqref{labase} and fixing $\eta=c/4$.
Let us further observe that \eqref{this} follows from \cite[Proposition~2.3]{JL_CIMP}, so only \eqref{that} requires a proof.

\smallskip Let $q=\lfloor\frac{1}{2\eps}\rfloor$ and let $U$ be the $q$ sites where  $\hat W_{\sigma_i}(x)$ attains its largest values (with an arbitrary rule for breaking ties). Note that by construction we have
$$\max_{x\notin U}P^{\beta_c,\go}_{\sigma_i}(X_{\sigma_i}=x)\leq 3\eps.$$  On the other hand, if $\max_{x\in \bbZ^d} P^{\beta_c,\go}_{n}(X_{\sigma_i}=x)<\eps$ then
$$\sum_{x\in U}P^{\beta_c,\go}_{n}(X_{\sigma_i}=x)\leq |U|\eps\leq \frac 12,$$
which implies in turn that the contribution to $W_n$ of trajectories that do not goes through sites in $U$ is at least $W_{n}/2\ge s/2$.
As a summary of the above we have
\begin{multline}\label{incluzzion}
\left\{ \max_{x\in \bbZ^d} P^{\beta_c,\go}_{n}(X_{\sigma_i}=x)<\eps \ ;\  \sigma_i\neq \sigma_{i+1} \ ; \  W^{\beta_c}_n\ge s \right\} \\
\subseteq \left\{  \sigma_i<\infty  \ ; \
 \sup_{t\ge 0}\left(\sum_{x\in \bbZ^d }\nu_i(x) \theta_{\sigma_i,x} W_t\right)\ge \frac{s}{2 a^{i+1}} \right\}
\end{multline}
where  $\nu_i:=P_{\sigma_i}^{\beta_c}(X_{\sigma_i}=x)\1_{\{x\notin U\}}$.
Since $U$ and hence $\nu_i$ are $\cF_{\sigma_i}$ measurable, we have {\color{red}(using $\frac{s}{2a^{i+1}}> 2$)}
\begin{equation}\begin{split}
 \bbP\left( \sup_{t\ge 0}\left(\sum_{x\in \bbZ^d }\nu_i(x) \theta_{\sigma_i,x} W_t\right)\ge \frac{s}{2 a^{i+1}} \ \middle| \ \cF_{\sigma_i} \right) &
 \le \sup_{\nu\in\mathcal M_{\leq 1}(\Z^d)\colon\|\nu\|_\infty\leq 3\eps}\P\left(\sup_t W^{\beta_c,\nu}_t\geq \frac{s}{2a^{i+1}}\right)
 \\ & \le \gG(3\gep) 2^{1+\frac{2}{d}} a^{(i+1)(1+\frac{2}{d})} s^{-1-\frac{2}{d}},
\end{split}\end{equation}
where the function $\Gamma(\eps)\to 0$ as $\eps\downarrow 0$ is taken from Lemma~\ref{lruionp}.
Integrating the above on the event $\{\sigma_i<\infty\}$ and taking $\gep$ sufficiently small  we obtain that
\begin{equation}
     \bbP\left( \sup_{t\ge 0}\left(\sum_{x\in \bbZ^d }\nu_i(x) \theta_{\sigma_i,x} W_t\right)\ge \frac{s}{2 a^{i+1}} \ ; \  \sigma_i<\infty \right)
     \le C \gG(3\gep)a^{(1+\frac{2}{d})} s^{-1-\frac{2}{d}}\le \eta  s^{-1-\frac{2}{d}}.
\end{equation}
Considering \eqref{incluzzion}, this concludes the proof of  \eqref{that}.
\qed

\subsection{Proof of Lemma \ref{sufficient1}}\label{secsuf1}

 Using the union bound and translation invariance we have
\begin{align*}
	\bbP(A_n)\le \sum_{r=0}^{n-t}\sum_{|x|\le (R+1)\sqrt{n}} \bbP(F_n(r,x))\le  C_d  R_n^{d} n^{1+\frac{d}{2}}
	\bbP(F_n).
\end{align*}
Thus the proof of the lemma reduces to (recall the value of $R=R_n$) showing that
\begin{equation}\label{what_needs_to_happen}
 \lim_{n\to \infty} (\log n)^{d} n^{1+\frac{d}{2}} \bbP(F_n)=0.
\end{equation}

%
%

%
%

We have by disjoint union, independence and translation invariance
\begin{equation}\begin{split}\label{deccco}
 	\bbP(F_n)&= \sum_{m=1}^{{\color{red}t}}\sum_{z\in \bbZ^d} \bbP\left( F^{(0)}_n(m,z)\cap \theta_{m,z}^{-1} \left(F^{(1)}_n\cap F^{(2)}_n\right) \right)\\
 	&= \sum_{m=1}^{{\color{red}t}}\sum_{z\in \bbZ^d} \bbP\left( F^{(0)}_n(m,z)\right)\bbP\left(F^{(1)}_n\cap F^{(2)}_n\right)\\
 	&= \bbP\left( F^{(0)}_n\right)\bbP\left(F^{(1)}_n\cap F^{(2)}_n\right).
\end{split}\end{equation}
Using the tail bound from Theorem~\ref{unitheor}, we have
\begin{align}\label{ouf}
 	\bbP(F^{(0)}_n)&\leq \bbP\left(\hat \tau^{(1)}_{r_1}<\infty\right)\leq C r_1^{-1-\frac{2}{d}},\\
	\bbP(F^{(1)}_n)&\leq \bbP\left( \tau^{(1)}_{r_2}<\infty \right)\leq  C r_2^{-1-\frac{2}{d}}.
\end{align}
Finally, on the event $F^{(1)}_n$, using Lemma~\ref{calcs} we have (recall that $\bbP^{(2)}$ denote the conditional expectation w.r.t.\ $\sigma(\go^{(1)})$)
\begin{equation}\label{ouff}
 \bbP^{(2)}\left( F^{(2)}_n \right)\le e^{-\frac{1}{8}v H^{(1,\gep)}_n}\le  e^{-\frac{v \zeta }{8} \frac{\log n}{\log \log n}}
\end{equation}
Combining \eqref{deccco} with \eqref{ouf} and \eqref{ouff} we have
\begin{equation}\label{infat}
  \bbP(F_n)\le C {\color{red}(r_1r_2)^{-(1+\frac 2d)}}e^{-\frac{v \zeta }{8} \frac{\log n}{\log \log n}} \le C n^{{\color{red}-}(1+\frac{d}{2})} e^{{\color{red}((1+\frac d 2)M-\frac{1}4\beta_c K\zeta)}(\log\log n)^2}
\end{equation}
where the last inequality follows from our choice for $r=r_1r_2$ and $v=v_n$. {\color{red}Choosing $K$ large enough, we obtain \eqref{what_needs_to_happen}}.

\subsection{Proof of Proposition \ref{sufficient2}}\label{secsuf2}
The starting point is Corollary \ref{sizebcor},
and we are going to show that
\begin{equation}\label{quivtothelem}
\lim_{n\to \infty} \inf_{|x|\le \sqrt{n}} \bar P_x \otimes \bbP\left( \tilde \go \in A_n\right)=1
\end{equation}

Since the spine remains with a box of radius $R_n \sqrt{n}$ with high probability,
for $A_n$ to occur it is sufficient (up to a small error term) that $\theta_{r,x} W_n$ occurs for a point $r,x$ taken on the spine.
With this in mind, we   define the counter
\begin{equation}
    U_n:= \sum_{r=0}^{n-2t} \ind_{\{\theta_{r,\bar X_r}\tilde\go \in F_n\}}.
\end{equation}
We have
\begin{align*}
\{\tilde \go \in A_n\} &\supset \bigcup_{r=0}^{n-2t} \{\tilde\go \in F_n(r, \bar X_r)\} \cap \left\{ \max_{r\in \lint 0,n\rint}|\bar X_r|\le R_n\sqrt{n} \right\}= \{U_n> 0\} \cap \left\{ \max_{r\in \lint 0,n\rint}|\bar X_r|\le R_n\sqrt{n} \right\}.
\end{align*}
 The probability of $\max_{r\in \lint 0,n\rint}|\bar X_r|\le R_n\sqrt{n}$ tends to $1$ uniformly in $x$.
 To show that $\bar P_x \otimes \bbP\left( U_n>0\right)$ also tends to one we use the Paley-Zygmund inequality and show that
\begin{equation}\label{provePZ}
\lim_{n\to \infty}  \frac{\Var_{\bbP\otimes \bar P}\left[ U_n\right]}{\bbE\otimes  \bar E\left[ U_n\right]^2}=0.
\end{equation}
The proof of \eqref{quivtothelem} has thus been reduced to that of \eqref{provePZ}
(using translation invariance we have assumed that $x=0$ and dropped it from the notation).
More precisely we are going to show 
\begin{equation}\label{PZdetail}
\lim_{n\to \infty}\bbE\otimes  \bar E\left[ U_n\right]=\infty \quad
\text{ and } \quad  \limsup_{n\to \infty} \frac{ \Var_{\bbP\otimes \bar P}\left[ U_n\right]}{\bbE\otimes  \bar E\left[ U_n\right]}<\infty.
\end{equation}

\smallskip Let us compute the first two moments of $U_n$. We first observe that by translation invariance
\begin{equation}
 \bbE\otimes \bar E\left[ U_n\right] = (n-2t) \bbP\otimes \bar P\left(\tilde\go \in F_n\right).
 \end{equation}
 Then by partitioning the event and using  Corollary ~\ref{sizebcor}, we have (here $\beta=\beta_c+u_n$)
 \begin{equation}\begin{split}\label{ddddecomp}
	 \bbP\otimes \bar P\left(\tilde\go \in F_n\right) &=\sum_{m=1}^{{\color{red}t}}\sum_{z\in \bbZ^d} \bbP\otimes \bar P\left(\tilde\go \in F^{(0)}_n(m,z)\cap \theta_{m,z}^{-1} \left(F^{(1)}_n\cap F^{(2)}_n\right)\right)\\&=\sum_{m=1}^{{\color{red}t}}\sum_{z\in \bbZ^d} \bbE\left[ W^{\beta}_{m+{\color{red}t}} \ind_{F^{(0)}_n(m,z)\cap\theta_{m,z}^{-1} \left(F^{(1)}_n\cap F^{(2)}_n\right)}\right]
\end{split} \end{equation}
Using independence and translation invariance, we can factorize the expectation
\begin{equation}\begin{split}
	\bbE\left[ W^{\beta}_{m+{\color{red}t}} \ind_{F^{(0)}_n(m,z)\cap\theta_{m,z}^{-1} \left(F^{(1)}_n\cap F^{(2)}_n\right)}\right]
 &\ge  \bbE\left[ \hat W^{\beta}_{m}(z) \theta_{m,z} W^{\beta}_{\color{red}t} \ind_{F^{(0)}_n(m,z)\cap\theta_{m,z}^{-1} \left(F^{(1)}_n\cap F^{(2)}_n\right)}\right]\\
 &=  \bbE\left[ \hat W^{\beta}_{m}(z) \ind_{F^{(0)}_n(m,z)}\right] \bbE\left[ W^{\beta}_{\color{red}t} \ind_{F^{(1)}_n\cap F^{(2)}_n}\right].
 \end{split}
\end{equation}
Since $\bbE^{(2)}\left[ \hat W^{\beta}_{m}(z) \right]= \hat W^{(1)}_{m}(z)$  (where $\hat W^{(1)}_{m}(z)$ is the point-to-point analogue of $W^{(1)}_{m}$) and $F^{(0)}_n(m,z)$ is independent of  $\go^{(2)}$ we have
\begin{equation}
\bbE\left[ \hat W^{\beta}_{m}(z) \ind_{F^{(0)}_n(m,z)}\right]
=\bbE\left[ \hat W^{(1)}_{m}(z) \ind_{F^{(0)}_n(m,z)}\right]
\ge r_1  \bbP\left( F^{(0)}_n(m,z)\right).
\end{equation}
Then summing over $m$ and $z$ in \eqref{ddddecomp} we obtain
\begin{equation}
 \bbP\otimes \bar P\left(\tilde\go \in F_n\right)
 \ge r_1 \bbP( F^{(0)}_n) \bbE\left[ W^{\beta}_{\color{red}t} \ind_{F^{(1)}_n\cap F^{(2)}_n}\right].
\end{equation}
From Lemma \ref{simplekey3}(ii) we obtain that
\begin{equation}
 r_1\bbP( F^{(0)}_n)\ge (r_1)^{-\frac{2}{d}} e^{-M(\log \log n)^2}
\end{equation}
To estimate the second term, using the decomposition \eqref{replacing} and then Lemma \ref{calcs}, we obtain
\begin{equation}\begin{split}
	\bbE\left[ W^{\beta}_{\color{red}t} \ind_{F^{(1)}_n\cap F^{(2)}_n}\right]
 &= \bbE\left[ W^{(1)}_{\color{red}t} Z_{\color{red}t} \ind_{F^{(1)}_n\cap F^{(2)}_n}\right]\\ &=  \bbE\left[ W^{(1)}_{\color{red}t}\ind_{F^{(1)}_n}\bbE^{(2)}\left[ Z_{\color{red}t} \ind_{F^{(2)}_n}\right]\right]
 \ge \frac{\gep}{4}\bbE\left[ W^{(1)}_{\color{red}t}\ind_{F^{(1)}_n}\right].
\end{split}\end{equation}
Then, recalling that on $F^{(1)}_n$ we have $W^{(1)}_{\color{red}t} > r_2$ and using Lemma \ref{overlaplemma}, we get
\begin{equation}
	\bbE\left[W^{(1)}_{\color{red}t}\1_{F^{(1)}_n}\right]\ge r_2 \bbP( F^{(1)}_n)\ge cr_2^{-\frac{d}{2}}
\end{equation}
Altogether this yields, due to our choice of $r_1r_2$,
\begin{equation}\label{infut}
 \bbE\otimes \bar E[ U_n] \ge \frac n 2   \bbP\otimes \bar P\left(\tilde\go \in F_n\right)
 \ge  \frac{c\gep}{8} n  (r_1 r_2)^{-\frac{2}{d}} e^{-M(\log \log n)^2}=  \frac{c\gep}{8}  e^{M(\log \log n)^2}.
\end{equation}
This proves the first claim in \eqref{PZdetail}. The second part {\color{red}is similar to the proof of Lemma~\ref{probdea2}}. We first observe that
\begin{equation}
 \bbE\otimes \bar E\left[ U^2_n\right]\le  2\sum_{r=0}^{n-t}\sum_{r'=r}^{n-t}  \bbP\otimes \bar P\left(
 \theta_{r,X_r}\tilde\go \in F_n \ ; \  \theta_{r',\bar X_{r'}}\tilde \go \in F_n \right).
\end{equation}
For $s:= r'-r \ge 2{\color{red} t}$, the environments at $r$ and $r'$ are independent because the events only depend on the environment up to distance $2 {\color{red}t}$ ahead. Thus, these cross terms equal the square of the expectations and do not contribute to the variance. Hence we can bound the variance by restricting the sum to $r'-r<2{\color{red}t}$. Adding some extra terms for convenience we obtain
\begin{equation}\begin{split}
  \Var_{\bbP\otimes \hat\bbP\otimes \bar P}\left[ U_n\right]
  &\le 2\sum_{r=0}^{n}\sum_{s=0}^{2{\color{red}t}-1} \bbP\otimes \bar P\left(
 \theta_{r,\bar X_r}\tilde\go \in F_n \ ; \  \theta_{r+s,\bar X_{r+s}}\tilde \go \in F_n  \right)\\
 &\le  2n \sum_{s=0}^{2{\color{red}t}-1} \bbP\otimes \bar P\left(
 \tilde\go \in F_n \ ; \  \theta_{s,\bar X_{s}}\tilde \go \in F_n  \right)
\end{split}\end{equation}
We observe that $\tilde\go \in F_n$ implies by definition that $W_{s}^{(1),\star}\ge s^d$ for $s\ge s_0$.
Therefore using first independence, then Theorem~\ref{sizebth} and then Theorem~\ref{unitheor} we get
\begin{equation}\begin{split}
 \bbP\otimes \bar P\left(
 \tilde\go \in F_n \ \big| \ \theta_{s,\bar X_s} \tilde\go \in F_n \right)&\le  \bbP\otimes \bar P\left(
W_{s}^{(1),\star}\ge s^d\right)\\
& \le \bbE\left[W_{s}^{\beta_c+u} \mathbf{1}_{\{W_{s}^{(1),\star} \ge s^d\}} \right] \le C s^{-2}.
\end{split}\end{equation}
Since  $\bbP\otimes \bar P\left(\theta_{s,\bar X_s} \tilde\go \in F_n \right)=  \bbP \otimes \bar P \left( \tilde\go \in F_n \right)$, summing this conditional probability over $s$ yields something finite (we use the trivial bound $1$ for {\color{red}$s\leq s_0$}).
Overall we obtain
\begin{equation}
 \Var_{\bbP\otimes \hat\bbP\otimes \bar P}\left[ U_n\right]
\le C n   \bbP \otimes \bar P \left( \tilde\go \in F_n \right)\le 2 C  \bbE \otimes \bar E[U_n],
\end{equation}
concluding the proof of \eqref{PZdetail}. \qed

\section{Basic properties for $p^*(\beta)$ and $\beta_p$}\label{basic_p}

For completeness, let us state a theorem summarizing all known properties of $\p(\beta)$. {\color{red}For this section, we drop our standing assumption $\beta_c<\infty$ unless it is stated explicitly.}
\begin{theorem}\label{basic}
 The following hold in dimensions $d\geq 3$.
 \begin{itemize}
   \item [(i)] We have $p^*(\beta)<\infty$ for all $\beta>0$,  $\lim_{\beta \downarrow 0} p^*(\beta)=\infty$, and there exists $C>0$ such that
     \begin{equation}\label{smbeta}
      \forall \beta\in [0,1], \quad  \frac{1}{C\beta} \le p^*(\beta) \le  \frac{C}{\beta^{1+\frac{d}{2}}} 
     \end{equation}
   \item [(ii)]  {\color{red}If $\beta_c<\infty$}, we have $p^*(\beta_c)=1+\frac{2}{d}.$
    \item [(iii)]If $\beta\in(0,\infty)$ then for all $q>p^*(\beta)$, we have $\tf(q,\beta)>0$. 
  \item [(iv)] If $p>1$, then for all $\beta>\beta_p$, $\tf(p,\beta)>0$. 
  \item [(v)] The function $\beta \mapsto p^*(\beta)$ is strictly decreasing on $(0,\beta_c]$. {\color{red}It is Lipschitz continuous in compact subsets of $(0,\beta_c)$ and at $\beta_c$ there exists $C>0$ such that
  \begin{align*}
  \p(\beta_c-u)\leq \p(\beta_c)+Cu^{1/3}|\log u|^{4/3}\qquad\text{ for }u\in[0,\beta_c-\beta_2].
  \end{align*}}
  \item [(vi)] {\color{red}If $\beta_c<\infty$}, the function $p \mapsto \beta_p$ is continuous and strictly decreasing on $[1+\frac{2}{d},\infty)$
  \item [(vii)] For all $\beta\in [0,\beta_c]{\color{red}\setminus\{\infty\}}$ and $p\ge 1+\frac{2}{d}$ {\color{red}such that $\beta_p<\infty$}, we have
   \begin{equation}
    p^*(\beta_p)=p \quad \text{ and } \quad  \beta_{p^*(\beta)}=\beta.
   \end{equation}
    In particular, $\beta_{1+\frac{2}{d}}=\beta_c$.
 \end{itemize}
 \end{theorem}

{\color{red}These properties have been proved in other places or follow from Proposition~\ref{strimono}. We give a detailed account in Section~\ref{proof_properties}.}

 \subsection{Convex ordering}\label{convexord}

Given two random variables in $Z_1$ and $Z_2$ in $L^1$, we say that $Z_2$ convexly dominates $Z_1$ and write
$Z_1 {\preccurlyeq}_\mathrm{(conv)} Z_2$ if
\begin{equation}\label{defconvorder}
 \bbE\left[ \varphi(Z_1) \right] \le \bbE\left[ \varphi(Z_2)\right]
\end{equation}
for all convex functions $\varphi: \bbR\to \bbR$ (in particular, we have $\bbE[Z_1]=\bbE[Z_2]$ from taking $\varphi(x)=x$ and $\varphi(x)=-x$). The terminology is slightly improper since ${\preccurlyeq}_\mathrm{(conv)}$ defines a partial order on probability distributions rather than on $L^1$. Approximating $\varphi$ by functions which are piecewise affine, one can check (see \cite[Theorem 3.A.1]{SS07}) that if $\bbE[Z_1]=\bbE[Z_2]$ then \eqref{defconvorder} is equivalent to the following  
\begin{equation}\label{onlypospart}
\forall a \in \bbR, \quad  \bbE\left[ (Z_1-a)_+ \right]\le  \bbE\left[ (Z_2-a)_+ \right],
\end{equation}
Setting $\zeta_{\beta}:= e^{\beta \go_{1,0}-\gl(\beta)}$, we observe the following.
\begin{lemma}[{\cite[Corollary 1.2]{Hirsch2011}}]\label{monoconvex}
 The sequence $(\zeta_{\beta})_{\beta\ge 0}$ is increasing for the convex order.
 As a consequence, the sequence
 $(W^{\beta}_n)_{\beta\ge 0}$ is increasing for the convex order.
\end{lemma}
The following result displays a rather abstract but  useful coupling that will be used to prove the strict monotonicity of $\p(\beta)$. {\color{red}Intuitively, it provides some quantitative control for the convex comparison in the previous lemma.}
\begin{lemma}\label{practicalcoupling}
 Let $\zeta$ and $\zeta'$ be two nonidentically distributed variables such that $\zeta{\preccurlyeq}_\mathrm{(conv)} \zeta'$.
 There exists a closed interval $I\subset (0,\infty)$ and $\gep>0$ such that
 \begin{itemize}
  \item [(i)] $\bbP(\zeta\in I)>0$.
  \item [(ii)]    $\zeta \left( 1+\gep Y\ind_{\{\zeta\in I\}}\right){\preccurlyeq}_\mathrm{(conv)}\zeta'$ where is a symmetric Bernoulli variable, $\bbP(Y=\pm 1)=1/2$, which is independent of $\zeta$.
 \end{itemize}

\end{lemma}

\subsection{Monotonicity of $p^*(\beta)$}
%
For a better exposition we replace the multiplicative weight $(e^{\beta\go_{k,x}-\gl(\beta)})_{k\ge 1,x\in \bbZ^d}$ by $\zeta:=(\zeta(k,x))_{k\ge 1,x\in \bbZ^d}$. We assume that the $\zeta(k,x)$s are i.i.d.\ nonnegative, satisfy $\bbE[\zeta(1,0)]=1$ and possess moment of all orders and define the partition function associated to $\zeta$ by setting
\begin{equation}
 W_n(\zeta)=E \left[ \prod_{k=1}^n \zeta_{k,X_k} \right] 
\end{equation}
We set $p^*(\zeta):=\inf\{ p\ge 1 \colon \sup_{p\ge 0}\bbE\left[ W_n(\zeta)^p\right]=\infty \}$.
It is an easy task to check that {\color{red}convex order for the environment is inherited by the corresponding partition functions}.

\begin{proposition}\label{monosimple}
 If $\zeta$ and $\zeta'$ are two i.i.d.\ environment such that $\zeta_{1,0}\preccurlyeq_\mathrm{(conv)} \zeta'_{1,0}$ then for every $n$ we have $W_n(\zeta)\preccurlyeq_\mathrm{(conv)} W_n(\zeta')$. In particular we have 
 $p^*(\zeta)\ge p^*(\zeta')$. 
\end{proposition}

{\color{red}With the help of Lemma~\ref{practicalcoupling}, we can upgrade this to a strict inequality for the critical exponents.}

\begin{theorem}\label{trac}
Let $\zeta$ and $\zeta'$ are two i.i.d.\ environment such that $\zeta_{1,0}\preccurlyeq_\mathrm{(conv)} \zeta'_{1,0}$, and such the two distributions are not identical. If  $p^*(\zeta)>1$ then $p^*(\zeta)>p^*(\zeta')$. As a consequence, $\beta\mapsto p^*(\beta)$ is strictly decreasing in $\beta\in (0,\beta_c]$.

\end{theorem}

The proof of the result which is rather technical is postponed to Appendix~\ref{appendix_p}.

\subsection{Proof of Theorem~\ref{basic}}\label{proof_properties}

Let us start with item $(i)$. Of course it is sufficient to show that \eqref{smbeta} holds. 
For this we start with the following expression for integer moments: for $p\in \bbN$,
\begin{equation}
\bbE\left[ (W^\beta_n)^p\right]= E^{\otimes p}\left[ e^{\sum^n_{j=1}U_{\beta}(X^{(1)}_j,\dots,X^{(p)}_j)}\right]
\end{equation}
where
\begin{equation}
 U_{\beta}(x_1,\dots,x_p):= \sum_{y\in \bbZ^d} \gl\left(\beta \sum_{i=1}^p \delta_y(x_i) \right)  - p\gl (\beta).
\end{equation}
{\color{red}For the upper bound in \eqref{smbeta}, we broadly follow the strategy from \cite{Coyle1998}.} It is enough to show that $\beta_p \le \hat \beta p^{{\color{red}-}\frac{2}{d+2}}$ for $p$ sufficiently large and $\hat \beta$ fixed. 
To get a lower bound for $\bbE[ (W^\beta_n)^p]$ when $\beta=\hat \beta p^{-\frac{2}{d+2}}$, we may restrict ourselves to trajectories of $X^{(1)},\dots,X^{(k)}$ remaining in $[-M,M]^d$ where $M$ is chosen so that $2M+1= p^{\frac{1}{d+2}}$ (we neglect the effect of integer rounding for a smoother presentation).
Note that if $x_1,\dots,x_k\in [-M,M]^d$  for $\hat \beta$ fixed and $p$ sufficiently large we have
\begin{equation}\begin{split}
  U_{\beta}(x_1,\dots,x_k)&\ge  (2M+1)^d \gl\left( \frac{p\beta}{(2M+1)^d}\right)-p\gl(\beta),\\
  &= p^{\frac{d}{d+2}} \gl(\hat \beta)- p \gl (\hat \beta p^{-\frac{2}{d+2}})\ge \frac{1}{2}p^{\frac{d}{d+2}} \gl(\hat \beta).
\end{split}\end{equation}
The first inequality above is simply Jensen for $\gl$ and the last one follows from the fact that $\gl(u)\stackrel{u\to 0}{\sim} u^2/2$ (recall \eqref{normalized}) makes the second term negligible with respect to the first one.
As a consequence we have
\begin{multline}
 E^{\otimes p}\left[ e^{\sum^n_{j=1}U_{\beta}(X^{(1)}_j,\dots,X^{(p)}_j)}\ind_{\{\forall (i,j)\in \lint 1,p \rint\times \lint 0,n\rint, \  |X^{(i)}_{j}|\le M\}}\right]\\\ge P\left( \max_{j\in \lint 0,n \rint} \ |X_j|\le M \right)^p \exp\left(\frac{n}{2} p^{\frac{d}{d+2}} \gl(\hat \beta)\right).
\end{multline}
Now for $n$ sufficiently large we have 
\begin{equation}
 P\left( \max_{j\in \lint 0,n \rint} \ |X_j|\le M \right)\ge e^{-\frac{c n}{M^2}}
\end{equation}
and hence $\bbE[ (W^\beta_n)^p]$ diverges exponentially in $n$ if $\gl(\hat \beta) p^\frac{d}{d+2}\ge  \frac{c p}{M^2}$. {\color{red}Recalling our choice $2M+1=p^{\frac{1}{d+2}}$, this inequality is satisfied  } for $\hat \beta$ sufficiently large.

\medskip

To prove the lower bound in \eqref{smbeta}, we show that $\beta_p\ge \hat \beta p^{-1}$ for some  $\hat \beta\le 1$. For $\beta=\hat \beta p^{-1}$, we have 
 
$$  U_{\beta}(x_1,\dots,x_k)\le 2C p^{-2} \sum_{1\le i<j\le k} \hat \beta^2 \ind_{\{x_i=x_j\}}.  $$
where $C:=\max_{u\in [0,1]}  u^{-2}\gl(u)<\infty$ (using again \eqref{normalized}).
Using H\"older's inequality we obtain that 
\begin{equation}
 \bbE[ (W^\beta_n)^p]\le E^{\otimes 2}\left[ e^{ \frac{C\hat \beta^2 p(p-1)}{ p^2} \sum^n_{j=1} \ind_{\{X^{(1)}_j=X^{(2)}_j\}} }\right]
\end{equation}
from which we can conclude that  $\beta_p\le \hat \beta p^{-1}$ if $\hat \beta\le 1$ and
$$ e^{C\hat \beta^2} P\left[\exists n\ge 1, X^{(1)}_{n}=X^{(2)}_n \right]<1.$$

\smallskip Item $(ii)$ is \cite[Corollary 2.3]{JL_ASENS} {\color{red}and \cite[Proposition~2.6]{JL_ORB}}.

\smallskip As for item $(iii)$, for $\beta>\beta_c$ we have $\f(\beta)<0$ and thus $\tf(p,\beta)>0$ for every $p>1$ by Proposition~\ref{comparisionprim}. If $\beta\in (0,\beta_c]\setminus\{\infty\}$, we have from \cite[Corollary~2.11(i) {\color{red}and Corollary~2.14}]{JL_CIMP} that $\tf(p,\beta)>0$ if and only if $p>p^*(\beta)$. Item $(iv)$ follows from item $(iii)$ and item $(v)$, which implies that  $\beta>\beta_p\iff p>p^*(\beta)$.

\smallskip We conclude with items $(v)$--$(vii)$. The strict monotonicity of $\beta \mapsto p^*(\beta)$ is Theorem~\ref{trac} and {\color{red}the continuity properties are proved in Proposition~\ref{neufcat}.
The claim $\lim_{\beta\downarrow 0}\p(\beta)=\infty$ from item $(i)$ then implies that $p^*(\beta)$ is a bijection and the definition of $\beta_p$ {\color{red}together with strict monotonicity} implies that $p^*(\beta_p)=p$ {\color{red}for $p\geq 1+\frac 2d$ and $\beta_p<\infty$.}}


\medskip

\appendix

\section{Convexity of the Lyapunov exponent}\label{appendix_lyapunov}

\begin{lemma}\label{lyapunov_convex}
The Lyapunuov exponent $\tf(p,\beta)$ is convex in each argument.
\end{lemma}

\begin{proof}
Convexity in $p$ is a direct consequence of H\"older's inequality while convexity in $\beta$ follows from the following identity:
\begin{equation}\begin{split}
 \partial^2_{\beta} \log \bbE\left[ (e^{n\gl(\beta)}W^\beta_n )^p \right]&=
  p\frac{\bbE\left[ E^{\beta,\go}_n\left[H^{\go}_n(X)^2\right](W^{\beta}_n)^{p}\right]}{\bbE\left[(W^\beta_n)^p\right]} + p(p-1)
   \frac{\bbE\left[ E^{\beta,\go}_n\left[H^{\go}_n(X)\right]^2(W^{\beta}_n)^{p}\right]}{\bbE\left[(W^\beta_n)^p\right]}\\
   &\quad \quad \quad -p^2\left(\frac{\bbE\left[ E^{\beta,\go}_n\left[H^{\go}_n(X)\right](W^{\beta}_n)^{p}\right]}{\bbE\left[\left(W^{\beta}_n\right)^p\right]} \right)^2\\
   &=
 p\tilde \bbE^{\beta,p}_{n} \left[ \mathrm{Var}_{E^{\beta}_n}(H^{\go}_n(X))\right]+ p^2\mathrm{Var}_{\tilde \bbP^{\beta,p}_{n}} \left[ E^{\beta}_n\left[ H^{\go}_n \right]\right]\ge 0
 \end{split}
\end{equation}
where $\dd \tilde \bbP^{\beta,p}_{n}=\frac{(W^{\go}_n)^{p}}{\bbE[(W^{\go}_n)^{p}]} \dd \bbP$ is the environment measure tilted by the partition function to the power $p$.\end{proof}

\section{Proofs for the tail and overlap estimates from Sections~\ref{sec_tail}--\ref{sec_overlap}}\label{app_unif}

\subsection{Proof of Proposition \ref{momentover}}
When $\esssup \go=M<\infty$, we may chose
$C(\beta,q)= e^{(\beta M-\gl(\beta))q}$, so in the following can assume that the environment is unbounded.

\medskip

One of the  key steps of the proof is to observe that doubling the partition function in a single step is costly if the measure $P^{\beta,\go}_{n-1}(X_{n}\in \cdot)$ is delocalized.
This is proved in \cite[Lemma 3.1]{JL_CIMP} but for the sake of completeness we display here an alternative (shorter) proof which makes it easy to keeps track of the dependence in $\beta$.
If $r\ge 2$ is an integer, $(\alpha_i)_{i\ge 1}$ is a sequence of nonnegative numbers with $\|\alpha\|_1= \sum \alpha_i\le 1$ and $(Y_i)_{i\ge 1}$ are i.i.d.\ random variables distributed as $\zeta_{\beta}:=e^{\beta \go_{1,0}-\gl(\beta)}$, then using Markov for the moment of order $2r$ we obtain
\begin{equation}
 \bbP\left( \sum_{i\ge 1} \alpha_i Y_i \ge 2 \right)\le
  \bbP\left( \sum_{i\ge 1} \alpha_i Y_i -\|\alpha\|_1 \ge 1 \right)\le \bbE\left[ \Big( \sum_{i\ge 1} \alpha_i \bar Y_i \Big)^{2r} \right]\le \bbE\left[ \Big( \sum_{i\ge 1} \alpha_i Y''_i \Big)^{2r} \right]
\end{equation}
where $\bar Y_i=Y_i-1$ and $Y''_i= Y_i-Y'_i$, for $(Y'_i)_{i\ge1}$ an independent copy of the sequence $(Y_i)_{i\ge1}$.
{\color{red}The last inequality is Jensen's inequality.} Now, expanding the sum above and applying H\"older gives
\begin{equation}
\bbE\left[ \Big( \sum_{i\ge 1} \alpha_i \bar Y_i \Big)^{2r} \right] = \sum_{ (d_i)_i \colon  \sum d_i= r} \ \prod_{i\ge 1} \alpha^{2d_i}_i \bbE\left[ (Y''_1)^{2d_i}\right]\le  \bbE\left[ (Y''_1)^{2r}\right] \sum_{ (d_i) \colon  \sum d_i= r} \ \prod_{i\ge 1} \alpha^{2d_i}_i
\end{equation}
Using the crude bound   $\bbE\left[ (Y''_1)^{2r}\right]\le 2^{2r}
\bbE\left[ (Y_1)^{2r}\right]$ we obtain
\begin{equation}\label{replacing2}
  \bbP\bigg( \sum_{i\ge 1} \alpha_i Y_i \ge 2 \bigg)\le 2^{2r}
  {\color{red}\bbE\left[ \zeta_{\beta}^{2r}\right]}\Big(\sum_{i\ge 1}  \alpha^2_i\Big)^{r}
  \le  2^{2r}
\bbE\left[ \zeta_{\beta}^{2r}\right]\| \alpha\|^r_{\infty}.
\end{equation}
The above result is then applied to $r(\beta)=\lceil 4\log (1/\kappa(\beta))\rceil$
with $\kappa(\beta):= \bbP(\zeta_{\beta}\ge 4d)\le 1/(4d)$. 
Following the proof of \cite[Proposition~2.3]{JL_CIMP}, with \eqref{replacing2} replacing \cite[Lemma~3.1]{JL_CIMP} and using $2^{-r/2}\kappa^{-1}\ge \kappa$, we obtain that \eqref{laboorne} holds with
\begin{equation}
 C(\beta,q)=\left( 2^q + \bbE[\zeta^{2q}_{\beta}]^{1/2}\bbE\left[\zeta_{\beta}^{2r}\right]^{1/2} 2^{5r/2}   \right).
\end{equation}
The local boundedness in $q$ is immediate to check. For that in $\beta$, we  observe that since $\go$ is unbounded for every $\beta\in [\beta_1,\beta_2]$ we have
\begin{equation}
\kappa(\beta)\ge \bbP\left( \omega\geq 0\ ; \ e^{\beta_1 \go-\gl(\beta_2)} \ge 4d \right)>0
\end{equation}
and thus $r(\beta)$ is bounded from above.
\qed

\subsection{Proof of Theorem~\ref{unitheor}}
{\color{red}Note first that \eqref{estimoment} follows by integrating \eqref{unitheor_upper}.} 
Next, we check that it is enough to consider $\mu=\delta_{0}$ in \eqref{unitheor_upper}. If $C_{\beta}\geq 1$ is such that $\P(W^{\beta,\star}_\infty\geq u)\leq C_\beta u^{-\p(\beta)}$ for all $u>1$, then setting $\varphi(t)=(t-\frac u2)_+$ we get
\begin{align*}
\P(W^{\beta,\mu,\star}_\infty\geq u)\leq \frac 2u\E[\varphi(W^{\beta,\mu,\star}_\infty)]\leq \frac 2u\E[\varphi(W^{\beta,\star}_\infty)]=\frac 2u\int_{\frac u2}^\infty \P(W^{\beta,\star}_\infty\geq t)\dd t\leq \frac {2^{\color{red}\p(\beta)}C_\beta}{\p(\beta)-1} u^{-\p(\beta)}.
\end{align*}
It is thus enough to argue that $C_\beta$ can be chosen uniformly for $\beta\in[\beta_0,\beta_c]$.

\smallskip The proof following exactly the same plan as in \cite{JL_CIMP}, so we only sketch the parts that are {\color{red}not} identical. The theorem follows from the combination of the following six inequalities.
 \begin{align}
  \bbP( W^{\beta}_\infty\ge u)&\le  \bbP( W^{\beta,\star}_\infty\ge u)\label{eq1}\tag{eq-1},\\
  \bbP( \hat W^{\beta,\star}_\infty\ge u)&\le  \bbP( W^{\beta,\star}_\infty\ge u),\label{eq2}\tag{eq-2}\\
  \bbP( W^{\beta,\star}_\infty\ge 2u) &\ \le\ C\bbP( W^\beta_\infty\ge u) ,\label{eq3}\tag{eq-3}\\  \bbP( \hat W^{\beta,\star}_\infty\ge u)&\le u^{-p^*(\beta)},\label{eq4}\tag{eq-4}\\
  u^{-p^*(\beta)} &\le C \ \bbP( W^{\beta,\star}_\infty\ge u),\label{eq5}\tag{eq-5}\\
  \bbP( W^{\beta,\star}_\infty\ge Cu)&\le C \   \bbP( \hat W^{\beta,\star}_\infty\ge u)\tag{eq-6}\label{eq6}
\end{align}
More precisely, \eqref{eq2} and \eqref{eq6} show that $W^{\beta,\star}_\infty$ and $\hat W^{\beta,\star}_\infty$ have comparable tails, \eqref{eq4} and \eqref{eq5} that the asymptotic behavior is $u^{-p^*(\beta)}$ for these two quantities and \eqref{eq1} and \eqref{eq3} ensures that $W^{\beta}_\infty$ also has the same tail behavior. Lines \eqref{eq1} and \eqref{eq2} are trivial.
Inequality \eqref{eq3} is a particular case of  Lemma \ref{zoulilem}.
Equation \eqref{eq4} does not come with a constant and we refer to \cite[Lemma~4.1]{JL_CIMP}. For the other {\color{red}two} inequalities we need to check that the constant $C$ can be chosen uniform in $\beta\in [\beta_0,\beta_c]$.

\medskip

For \eqref{eq5}, observe that using Jensen  we have (see \cite[Equation (3.24)]{JL_CIMP} for details) for any $p\ge 1$ and $n\ge 1$
\begin{equation}
 \bbE[(W_n)^p]\le {\color{red}u}^p + \bbE[(W_n)^p] \bbE\left[ (W_{\tau_u})^p \ind_{\tau_u<\infty}\right].
\end{equation}
{\color{red}Setting $p=\p$ and dividing by $\bbE[(W_n)^\p]$ gives (since $\bbE[(W_n^\beta)^{\p(\beta)}]\to\infty$ by \cite[Corollary~2.14]{JL_CIMP})}
\begin{equation}
 \bbE\left[ (W^{\beta}_{\tau_u})^{p^*(\beta)} \ind_{\{\tau_u<\infty\}}\right]{\color{red}\ge}\ 1.
\end{equation}
Thus
\begin{equation}
 \bbP\left(\tau_u<\infty\right) \bbE\left[ (W^{\beta}_{\tau_u})^{p^*(\beta)} \ \middle| \ \tau_u<\infty \right] {\color{red}\ge}\ 1.
\end{equation}
and combining Proposition~\ref{momentover} with \eqref{laboorneb} allows us to conclude.
Finally, \eqref{eq6} follows from the following  version of \cite[Proposition 4.3]{JL_CIMP} where the constants $\delta$ and $K$ are uniform in $\beta$.

\begin{proposition}\label{uniprop}
Given $\beta_0>0$,  there exist $\delta>0$ and $K$ and  such that for all $\beta\in [\beta_0,\beta_c]$ there exists a set $\mathcal U$ such that

 \begin{equation}\label{unieqref}
  \forall u\in \mathcal U, \quad \bbP\left(\max_{x\in \bbZ^d} \mu_{\tau_u}(x)\ge \delta \ \middle| \ \tau_u<\infty \right)\ge \delta.
 \end{equation}
and the maximal multiplicative spacing in $\mathcal U$ is smaller than $K$:
\begin{align*}
\color{red}[u,Ku]\cap\mathcal U\neq\emptyset\qquad\text{for all }u\geq 1.
\end{align*}
\end{proposition}

Indeed, to obtain \eqref{eq6}, for all $u\in \mathcal U$ we have
\begin{equation}
 \bbP\left( \hat W^{\beta,\star}_{\infty}\ge \delta u \right)\ge \delta \bbP\left(  W^{\beta,\star}_{\infty}\ge  u  \right).
\end{equation}
{\color{red}For general $v\geq 1$, due to the multiplicative spacing we can find $u\in\mathcal U$ such that $\delta u\in [v,Kv]$, and thus
\begin{align*}
\P\left(\hat W^{\beta,\star}_\infty\geq v\right)\geq \P\left(\hat W^{\beta,\star}_\infty\geq \delta u\right)\ge \delta \bbP\left(  W^{\beta,\star}_{\infty}\ge  u  \right)\ge \delta \bbP\left(  W^{\beta,\star}_{\infty}\ge \frac{Kv}{\delta}  \right).
\end{align*}}

\begin{proof}[Proof of Proposition \ref{uniprop}]
The proof follows closely that of \cite[Proposition~4.3]{JL_CIMP}, but we keep track of the constants and check that they can be chosen uniformly in $\beta\in [\beta_0,\beta_c]$. We take $q=2 p^*(\beta_0)$, such that $q>\p(\beta)$ for all $\beta\in [\beta_0,\beta_c]$, and set
$D=3\times 2^{2q}  \sup_{\beta\in [\beta_0,\beta_c]} C(\beta,2q)$ where $C(\beta,2q)$ comes from Proposition \ref{momentover}. 

\smallskip Lemma~\ref{lruionp} then provides us with a uniform version of  \cite[Lemma~4.8]{JL_CIMP}, that is to say
\begin{equation}
 \lim_{\eta\to 0} \sup_{\beta\in [0,\beta_c]}\sup_{\mu\in \cM_1 \colon \|\mu\|_{\infty}\le \eta} \bbP\left( W^{\beta,\star,\mu}_\infty \ge 2   \right)=0.
\end{equation}
Following the rest of proof of \cite[Proposition 4.3]{JL_CIMP}, we end up having to choose $\delta$  such that
 $$ \max\left\{\delta, \gG(\delta)\right\}\le D^{-q}/6$$
with $\gG$ from Lemma \ref{lruionp} and then $K= D^{k_0}$, where $k_0$ is such that
\begin{equation}
 D^{(k_0-1) p^*(\beta_0)}\ge \delta^{-p^*(\beta_0)-1}\sup_{\beta\in [\beta_0,\beta_c]}C(\beta,p^*(\beta)).
\end{equation}
This establishes a choice of $\delta$ and $K$ such that  \eqref{unieqref} is valid for all $\beta\in[\beta_0,\beta_c]$.
\end{proof}

\subsection{Proof of Lemma~\ref{lruionp}}
 We essentially reproduce here the proof of  \cite[Lemma~4.8]{JL_CIMP} and use convex comparison to show that the case $\beta=\beta_c$ is extremal. Using Doobs martingale inequality and convex comparisons, we obtain
\begin{equation}\label{compapa1}
\bbP(\tau_2<\infty)\le
 \bbP\left( \sup_{n\ge 0} (W^{\beta,\mu}_n-1) \ge 1   \right) \le \bbE\left[  (W^{\beta,\mu}_\infty-1)_+ \right]\le \bbE\left[  (W^{\beta_c,\mu}_\infty-1)_+ \right].
\end{equation}
Then we observe that  for any $n\in\bbN$ we have
\begin{equation}\begin{split}\label{kkff}
 \bbE\left[  (W^{\beta_c,\mu}_\infty-1)_+ \right]&\le   \bbE\left[  (W^{\beta_c,\mu}_n-1)_+ \right]+  \bbE\left[  |W^{\beta_c,\mu}_\infty-W^{\beta_c,\mu}_n | \right]\\
 &\le \bbE\left[  (W^{\beta_c,\mu}_n-1)^2 \right]^{1/2}+ \bbE\left[  |W^{\beta_c}_\infty-W^{\beta_c}_n |_+ \right]
\end{split}\end{equation}
where in the second line we used Cauchy Schwarz for the first term and Jensen's inequality (and translation invariance) for the second.
The second term can be made small by chosing $n$ large.
To control the first term, we use the trivial inequalities
\begin{align*}
  \bbE\left[  \theta_x W^{\beta_c}_n \theta_y W^{\beta_c}_n -1\right]  &=0  &&\text{ if } |x-y|> 2n,\\
         \bbE\left[  \theta_x W^{\beta_c}_n \theta_y W^{\beta_c,\mu}_n -1\right]                                 \le \bbE\left[  (W^{\beta_c}_n)^2\right] &\le e^{n[ \gl(2\beta_c)-2\gl(\beta_c)]}  &&\text{ if } |x-y|\le 2n.
\end{align*}
Setting $\bar \gl:= \gl(2\beta_c)-2\gl(\beta_c)$ we obtain
\begin{equation}\label{kkll}
 \bbE\left[  (W^{\beta_c,\mu}_n-1)^2 \right]\le   e^{n \bar \gl}\sum_{x,y} \mu(x)\mu(y)\ind_{\{ |x-y|\le 2n\}}
 \le (4n+1)^d e^{n \bar \gl}\|\mu\|_{\infty}.
\end{equation}
Assuming that $\|\mu\|_{\infty}=\eta$ and setting $n_{\eta}:=\sup\{ n\ge 1\colon (4n+1)^d e^{n \bar \gl}\le \eta^{-1/2} \}$, we deduce from \eqref{kkff} and \eqref{kkll} that
\begin{equation}
\bbE\left[  (W^{\beta_c,\mu}_\infty-1)_+ \right]
\le \eta^{1/4}+ \bbE\left[  |W^{\beta_c}_\infty-W^{\beta_c}_{n_\eta} |_+ \right]=: \gG(\eta).
\end{equation}
The fact that $\gG$ converges to zero follows from $L^1$ convergence of $W^{\beta_c}_n$, which yields the desired conclusion due to \eqref{compapa1}.
\qed

\subsection{Proof of Lemma \ref{inispreadlem}}

Since $\bbE[|W_\infty^{\beta,\mu,\star}-1|]$ is increasing in $\beta$ (see Lemma \ref{monoconvex}), we may assume without loss of generality that $\beta_0\ge \beta_2$ and that $\beta=\beta_0$ (we drop the superscript $\beta$ in the remainder of the proof to simplify the notation). We set $p=\frac{p^*(\beta)+p_c}{2}\in (p_c,2)$ and we are going to prove a bound on  $\bbE\left[ |W^{\beta,\mu}_\infty-1|^p \right]$
(we can then replace $p$ by $1$ using  Jensen).
Using BDG inequality and subadditivity ($p/2\le 1$),
\begin{equation}\label{bdgsubbadd}
 \bbE\left[ |W^{\beta,\mu,\star}_\infty-1|^p \right]\le C \sum_{n\ge 0}  \sum_{x\in\bbZ^d}\bbE\left[ \hat W^{\beta,\mu}_n(x)^p\right].
\end{equation}
We observe that  $\hat W_n(x-y)=0$ when $|x-y|\ge n$. Using Jensen's inequality for $\mu$ restricted to $\{y : |x-y|\le n\}$ we   obtain
\begin{equation}\begin{split}
\sum_{x\in\bbZ^d}\bbE\left[ \hat W^{\mu}_n(x)^p\right]&= \sum_{x\in\bbZ^d} \bbE\left[ \left(\sum_{y\in\bbZ^d}\mu(y)\ind_{\{|x-y|\le n\}} \theta_y \hat W^{\mu}_n(x-y)\right)^p \right]
\\ &\le \sum_{x\in\bbZ^d}  \mu\left(\{ y : |x-y|\le n)\}\right)^{p-1}\sum_{y\in\bbZ^d} \mu(y)\bbE\left[   \hat W^{\mu}_n(x-y)^p \right]
\end{split}\end{equation}
We use the simple bound
\begin{equation}
\mu(\{ y : |x-y|\le n\})\le \min\left((2n+1)^d\|\mu\|_{\infty},1\right)
\end{equation}
and  Proposition~\ref{localCLT} to bound the moment of the partition function. After summing we obtain
\begin{equation}
 \sum_{x\in\bbZ^d}\bbE\left[ \hat W^{\mu}_n(x)^p\right]\le C  \min\left((2n+1)^d\|\mu\|_{\infty},1\right)^{p-1}  n^{-\frac{d}{2}(p-1)}.
\end{equation}
Considering \eqref{bdgsubbadd}, this yields, after summing over $n$ and splitting at $N=\|\mu\|_\infty^{-1/d}$,
\begin{equation}
 \bbE\left[ |W^{\beta,\mu,\star}_\infty-1|^p \right]\le C\|\mu\|_\infty^{p-1}\sum_{n\leq N} n^{\frac d2(p-1)}+C\sum_{n>N} n^{-\frac d2(p-1)}\leq C \|\mu\|^{\frac{p-1}{2}-\frac 1d}_{\infty}
\end{equation}
which concludes the proof of \eqref{inispread} with $p\eta= \frac{p-1}{2}-\frac{1}{d}>0$.

\medskip Set $\eps=\frac \eta 2$. For \eqref{conziquenz}, we are going to \
show that for $\delta\leq\delta_0$ small enough and all $k$ such that  $ (1+\delta^{\gep})^{2k}\le 2$,
\begin{equation}\label{rewiuo}
	\bbP\left(\tau^{\mu}_{(1+\delta^{\gep})^{2k}} \le \hat \tau_\delta\ ; \ \tau^{\mu}_{(1+\delta^{\gep})^{2k}}<\infty\right)\le  e^{-k}+\delta^K/2.
\end{equation}
Applying \eqref{rewiuo} for $k=\delta^{-\gep/3}$ yields \eqref{conziquenz}. Note that \eqref{inispread} yields that for $\delta_0$ sufficiently small, for any $\nu\in \cM_1$ with $\| \nu\|_{\infty}\le \delta$, we have
\begin{equation}\label{from_inispread}
 \bbP\left(  \tau^{\nu}_{1+\delta^{\gep}}< \infty   \right) \le \frac{1}{e}.
\end{equation}
We will prove \eqref{rewiuo} by iterating this bound.
Given a positive measure $\mu$ with $\|\mu\|_1\le 1$, we set $\sigma_0=\tau^{\mu}_1$ (we have $\sigma_0>0$ if  $\|\mu\|_1< 1$) and for $i\ge 1$
\begin{equation}
 \sigma_i:= \inf\left\{n \ge \sigma_{i-1}, W^{\mu}_{n}\ge (1+\delta^{\gep}) W^{\mu}_{\sigma_{i-1}}  \right\}.
\end{equation}
 We observe that in order to reach $(1+\delta^{\gep})^{2k}$ either $\sigma_k$ must be finite or one of the $\sigma_{i}$s with $i\in \lint 0,k-1\rint$ must overshoot its target by a factor $(1+\delta^{\gep})$, that is,
\begin{equation}\label{dsds}
 W^{\mu}_{\sigma_0}> (1+\delta^{\gep})  \quad  \text{ or }  \quad
 \exists i\in \lint 1,k-1\rint,  \quad W^{\mu}_{\sigma_i}\ge (1+\delta^{\gep})^2W^{\mu}_{\sigma_{i-1}}.
\end{equation}

The latter implies a significant jump just before $\sigma_i$, that is
\begin{align*}
W^{\mu}_{\sigma_i}-W^{\mu}_{\sigma_i-1} \ge W^{\mu}_{ \sigma_{i-1}}(1+\delta^\gep)^2-W^{\mu}_{\sigma_i-1}\geq W^{\mu}_{\sigma_{i-1}}(1+\delta^\gep)\delta^\gep\geq \delta^{\gep}.
\end{align*}
 We have used that $W^{\mu}_{\sigma_{i-1}}\geq 1$ and $W^{\mu}_{\sigma_i-1}<(1+\delta^\gep)W^{\mu}_{\sigma_{i-1}}$ by definition. 
 Note that considering the smallest $i\in \lint 1,k-1\rint$ satisfying the condition in \eqref{dsds}, we have 
\begin{equation}
W^{\mu}_{\sigma_i-1}\le(1+\delta^\gep)W^{\mu}_{\sigma_{i-1}}
\le (1+\delta^{\gep})^{2i-1} W^{\mu}_{\sigma_0}\le (1+\delta^{\gep})^{2i}\le 2.
\end{equation}
Of course the first possibility in \eqref{dsds} implies  $W^{\mu}_{\sigma_0}-  W^{\mu}_{\sigma_0-1}\ge \delta^{\gep}$ and $W_{\sigma_0-1}\le 2$.
Hence 
\begin{multline}
	\left\{  \tau^{\mu}_{(1+\delta^{\gep})^{2k}} \le \hat \tau_\delta\ ; \ \tau^{\mu}_{(1+\delta^{\gep})^{2k}}<\infty \right\}\\
	\subseteq \left\{ \exists  i\in\lint 0, k-1\rint,\  \sigma_i\in [1,\infty) \  ; \ W^{\mu}_{\sigma_i}- W^{\mu}_{ \sigma_{i}-1}\ge \delta^\gep \ ; \ \|\hat W^{\mu}_{\sigma_{i}-1}\|_{\infty}\le \delta \ ; \ W^{\mu}_{\sigma_i-1}\leq 2\right\}\\
  \cup \left\{ \sigma_k<\infty \ ; \ \forall i\in\lint 0,k-1\rint,\ \|\hat W^{\mu}_{\sigma_i}\|_{\infty}\le \delta\right\}.
\end{multline}
From Markov property and iterating \eqref{from_inispread} with $\nu_i:=\hat W^{\mu}_{\sigma_i}(\cdot)/ W^{\mu}_{\sigma_i}$, using that $\|\nu_i\|_{\infty}\le (1+\delta^{\gep})^{-i} \|\hat W^{\mu}_{\sigma_i}\|_{\infty}\leq \delta$ on $\{\sigma_i<\infty,\|\hat W^{\mu}_{\sigma_i}\|_\infty\leq \delta\}$,
we have
\begin{equation}
 \bbP\left( \sigma_k<\infty \ ; \ \forall i\in\lint 0,k-1\rint,\ \|\hat W^{\mu}_{\sigma_i}\|_{\infty}\le \delta\right)\le e^{-k}.
\end{equation}
To conclude we need to show that the probability of the first event decays faster than any power of $\delta$.
 By a union bound,
\begin{multline}\label{triiip}
\bbP\left(\exists  i\in\lint 0, k\rint,\  \sigma_i\in [1,\infty)  \ ; \  W^{\mu}_{\sigma_i}- W^{\mu}_{ \sigma_{i}-1}\ge \delta^\gep \ ; \ \|\hat W^{\mu}_{\sigma_{i}-1}\|_{\infty}\le \delta  \ ; \ W^{\mu}_{\sigma_i-1}\leq 2\right) \\ \le
  \sum_{n\ge 0}\bbP\left( W^{\mu}_{n+1}-W^{\mu}_{n}\ge \delta^{\gep} \ ; \  \|\hat W^{\mu}_n\|_{\infty}\le \delta \ ; \ W^{\mu}_n\le 2 \right).
\end{multline}
To control the sum in \eqref{triiip}, we use a different bound for small and large values of $n$. For large $n$,
using BDG inequality and subbaditity like in \eqref{bdgsubbadd} and then Proposition \ref{localCLT}, we have, for $p$ as chosen above,
\begin{equation}
 \bbE\left[ |W^{\mu}_{n+1}-W^{\mu}_{n}|^p \right]\le C \sum_{x\in \bbZ^d}
 \bbE\left[ \hat W^{\mu}_{n}(x)^p \right]\le C n^{\frac{d}{2}(1-p)}
\end{equation}
and thus
\begin{equation}\label{truuup}
 \bbP\left( W^{\mu}_{n+1}-W^{\mu}_{n}\ge \delta^{\gep}\right)\le C\delta^{-\gep p} n^{\frac{d}{2}(1-p)}.
\end{equation}
This bound is summable in $n$ and can be used to control the tail of the sum. We still need somto handle the small values of $n$.
If   $\|\hat W^{\mu}_n\|_{\infty}\le \delta$ and  $W_n\le 2$ we have,  for example by using the BDG inequality again,
\begin{equation}
 \bbE\left[ (W^{\mu}_{n+1}-W^{\mu}_{n})^{2m}  \ | \ \cF_n \right]\le
 C_m \left(\sum_{x\in \bbZ^d}   \hat W^\mu_n(x)^2   \right)^m
\le   C_m (2\delta)^m.
 \end{equation}
In particular we have
\begin{equation}\label{traaap}
\bbP\left( W^{\mu}_{n+1}-W^{\mu}_{n}\ge \delta^{\gep} \ ; \  \|\hat W^{\mu}_n\|_{\infty}\le \delta \ ; \ W^{\mu}_n\le 2 \right)\le C_m \delta^{m(1-2\gep)}.
\end{equation}
Setting $N=\delta^{-\frac{2\left(m(1-2\gep)+\gep p\right)}{d(p-1)}}$ and splitting the sum in \eqref{triiip} depending on $n\leq N$ and $n>N$, using \eqref{truuup} for the latter and \eqref{traaap} for the first case, we get
\begin{equation}
 \bbP\left(\exists i\le k,\  W^{\mu}_{\sigma_i}- W^{\mu}_{ \sigma_{i}-1}\ge \delta^\gep \ ; \ \|\hat W^{\mu}_{\sigma_{i}-1}\|_{\infty}\le \delta \ ; \ W^{\mu}_{\sigma_i-1}\leq 2 \right)\le C_m \delta^{m(1-2\gep)(1-\frac{2}{d(p-1)})-\frac{2\gep p}{d(p-1)}}.
\end{equation}
The exponent on the right can be made arbitrarily large by taking $m$ large and this concludes the proof of \eqref{rewiuo}
\qed

\section{Some convenient Gaussian convexity}

We provide here, via a simple computation, the proof of the convexity of a certain functional related to $\tf(p,\beta)$.
This estimate is required in the proof of Proposition \ref{onemoreprop} (which is necessary for the lower bound part in Theorem \ref{critinbeta}). 
\begin{proposition}\label{prop_convex}
Set $\bar \tf_n(p,\beta):=\frac 1 n \log\ \bbE[ (W^{\beta}_n)^p].$ The function
 $(\beta,u)\mapsto (u-1)\bar \tf_n(\frac{u}{u-1},\beta)$ defined on $[0,\infty)\times(1,\infty)$ is convex.
 As a consequence,
 \begin{itemize}
  \item  [(a)] $(\beta,u)\mapsto  (u-1) \tf(\frac{u}{u-1},\beta)$ is convex.
  \item  [(b)] $\beta\mapsto \frac{p^*(\beta)}{p^*(\beta)-1}$ defined on $[0,\beta_c]$ is convex.
 \end{itemize}

\end{proposition}
{\color{red}Note that convexity of $\beta\mapsto \frac{\p(\beta)}{\p(\beta)-1}$ on $[0,\beta_c]$ implies that $\p(\beta)$ is left and right differentiable and that both derivatives are bounded away from zero and infinity in the interior of $(0,\beta_c)$. In particular, there exists $c>0$ such that
	\begin{align}\label{non_trivial_slope}
		\p(\beta_c-u)\geq \p(\beta_c)+cu\qquad\text{ for all }u\in[0,\beta_c].
	\end{align}

	}This argument offers a direct short proof for the strict monotonicity (alternative to that presented in Appendix~\ref{appendix_p}) and Lipschitz property (proved as Proposition~\ref{neufcat}) for $\beta\mapsto p^*(\beta)$. {\color{red}Moreover, convexity and evaluating $\frac{\p(\beta)}{\p(\beta)-1}$ at $0$, $\beta_2$ and $\beta_c$ gives an interesting bound:
\begin{align*}
\beta_c\leq \frac d2\beta_2.
\end{align*}
}

\begin{proof}
We start with the consequences. Item $(a)$ is obtained by taking limits. For $(b)$ we set
\begin{equation}
  u^*(\beta)= \frac{p^*(\beta)}{p^*(\beta)-1} \quad \text{ and } \quad \tg(u,\beta)=  (u-1)\tf\left(\frac{u}{u-1},\beta\right).\label{def_G}
\end{equation}
{\color{red}We first check convexity in $(0,\beta_c]$.} Let $\beta=\gl \beta_1+(1-\gl)\beta_2$ and $u_0:=\gl u^*(\beta_1)+ (1-\gl)u^*(\beta_2)$  for $\gl\in(0,1)$. By convexity of $\tg$ we have
\begin{equation}
 \tg( u_0,\beta)\le  \gl \tg\left( u^*(\beta_1),\beta_1 \right)+  (1-\gl) \tg\left( u^*(\beta_2),\beta_2 \right)=0.
\end{equation}
Since {\color{red}$p\mapsto \tf(p,\beta)$ is convex and $\tf(1,\beta)=0$,} $u\mapsto \tg(u,\beta)$ is nonincreasing on $(1,\infty)$. {\color{red}Moreover, by Theorem~\ref{basic}(iii), $\tg(u,\beta)>0$ for $1<u<u^*(\beta)$} and thus $u^*(\beta)\le u_0$ (which is the required convexity). {\color{red}Extending the convexity to $0$ requires the limit $\lim_{\beta\downarrow 0}u^*(\beta)$ to exist, and indeed by Theorem~\ref{basic}(i) we have $u^*(\beta)\to 1=u^*(0)$.}

\medskip

Now let us move to the main result. We consider again $\beta=\gl \beta_1+(1-\gl)\beta_2$ with $\gl\in (0,1)$ and further set
$$ \alpha:=\frac{\gl u_1}{u}=1- \frac{(1-\gl)u_2}{u} \in (0,1)$$
Using the size-biazed representation we have
\begin{equation}
 \bbE\left[ (W^{\beta}_n)^{\frac{u}{u-1}}\right]=  \bar E\bbE\left[   (W^{\beta,\beta^2}_n)^{\frac{1}{u-1}}\right]
\end{equation}
Now from H\"older's inequality we have  $W^{\beta,\beta^2}_n \le  \left(W^{\beta,\beta\beta_1}_n\right)^{\gl} \left(W^{\beta,\beta\beta_2}_n\right)^{1-\gl}.$
Combining this with H\"older's inequality under $\bar P\otimes \bbP$ (first inequality) and the the spine representation given by Corollary \ref{sizebcor}, we have
\begin{equation}\begin{split}
 \bar E\bbE\left[   (W^{\beta,\beta^2}_n)^{\frac{1}{u-1}}\right]&\le \bar E \bbE\left[  \left(W^{\beta,\beta\beta_1}_n\right)^{\frac{\gl}{\alpha(u-1)}}  \right]^{\alpha}
  \bar E \bbE\left[  \left(W^{\beta,\beta\beta_2}_n\right)^{\frac{1-\gl}{(1-\alpha)(u-1)}}  \right]^{1-\alpha}\\
 &=  \bbE\left[ W^{\beta_1}_n \left(W^{\beta}_n\right)^{\frac{u}{u_1(u-1)}}  \right]^{\alpha}
\bbE\left[  W^{\beta_2}_n  \left(W^{\beta}_n\right)^{\frac{u}{u_2(u-1)}}  \right]^{1-\alpha}.
\end{split}\end{equation}
Then using H\"older's inequality again we have
\begin{equation}
 \bbE\left[ W^{\beta_i}_n \left(W^{\beta}_n\right)^{\frac{u}{u_i(u-1)}}  \right]\le  \bbE\left[ \left(W^{\beta_i}_n\right)^{\frac{u_i}{u_i-1}}\right]^{\frac{u_i-1}{u_i}} \bbE\left[\left(W^{\beta}_n\right)^{\frac{u}{(u-1)}}  \right]^{\frac{1}{u_i}}
\end{equation}
This yields altogether
\begin{equation}
  \bbE\left[ (W^{\beta}_n)^{\frac{u}{u-1}}\right]\le  \bbE\left[ \left(W^{\beta_1}_n\right)^{\frac{u_1}{u_1-1}}\right]^{\frac{\alpha(u_1-1)}{u_1}}
  \bbE\left[ \left(W^{\beta_2}_n\right)^{\frac{u_2}{u_2-1}}\right]^{\frac{(1-\alpha)(u_2-1)}{u_2}}\bbE\left[\left(W^{\beta}_n\right)^{\frac{u}{(u-1)}}  \right]^{\frac{\alpha}{u_1}+ \frac{1-\alpha}{u_2}}
\end{equation}
or after simplification (replacing $\alpha$ by its value and taking   $\bbE\left[ (W^{\beta}_n)^{\frac{u}{u-1}}\right]$ to the r.h.s.)
\begin{equation}
   \bbE\left[ (W^{\beta}_n)^{\frac{u}{u-1}}\right]^{\frac{u-1}{u}}\le \bbE\left[ \left(W^{\beta_1}_n\right)^{\frac{u_1}{u_1-1}}\right]^{\frac{\gl(u_1-1)}{u}}
  \bbE\left[ \left(W^{\beta_2}_n\right)^{\frac{u_2}{u_2-1}}\right]^{\frac{(1-\gl)(u_2-1)}{u}},
\end{equation}
which is the required estimate.\end{proof}

\section{Strict monotonicity of $p^*$}\label{appendix_p}

\subsection{Proving Lemma \ref{practicalcoupling}}
Our assumptions on $\zeta$ and $\zeta'$ imply that $$a\mapsto \bbE[(\zeta'-a)_+]-\bbE[(\zeta-a)_+]$$ is continuous, nonnegative, equals zero on $(-\infty,0]$ and tends to zero at $+\infty$, and is strictly positive for some $a>0$. We let $a_0$ be the smallest $a$ where the function attains its maximum,
$$a_0=\min \mathrm{argmax}_a \left\{\bbE[(\zeta'-a)_+]-\bbE[(\zeta-a)_+]\right\}.$$ 
Note that $a_0>0$ by continuity and we have for any $\delta>0$
 \begin{equation}
  \bbP\left( \zeta\in [a_0-\delta, a_0+\delta] \right)>0,
 \end{equation}
Indeed if not, $a\mapsto \bbE[(\zeta-a)_+]$ we would be affine on $[a_0-\delta, a_0+\delta]$ or more precisely
\begin{equation}
 \forall a\in  [a_0-\delta, a_0+\delta] \colon\quad \bbE[(\zeta-a)_+]=\bbE[(\zeta-a_0)_+]+(a_0-a)\bbP[\zeta\ge a_0].
\end{equation}
{\color{red}Since $a\mapsto \bbE[(\zeta'-a)_+]$ is convex,} $a\mapsto \left(\bbE[(\zeta'-a)_+]-\bbE[(\zeta-a)_+]\right)$ would be convex as well on the interval $[a_0-\delta, a_0+\delta]$, contradicting the definition of $a_0$.

\medskip

We consider now  $I=[a_0-\gep,a_0+\gep]$. We are going to show that if $\gep$ is chosen sufficiently small
\begin{equation}\label{toprove}
 \forall a\in \bbR, \quad \bbE[(\zeta \left( 1+\gep Y\ind_{\{\zeta\in I\}}\right)-a)_+]\le \bbE[(\zeta'-a)_+]
 \end{equation}
Note that if either $a\le (1-\gep)(a_0-\gep)$ or $a\ge (1+\gep)(a_0+\gep)$ we have 
\begin{equation}
 \bbE[(\zeta \left( 1+\gep Y\ind_{\{\zeta\in I\}}\right)-a)_+]\le  \bbE[(\zeta -a)_+].
\end{equation}
{\color{red}Indeed, since $\zeta(1+\eps Y)\in[(1-\eps)(a_0-\eps),(1+\eps)(a_0+\eps)$ on $\zeta\in I$, $x\mapsto (x-a)_+$ is affine over the range of values the perturbation $Y$ has an effect, hence
\begin{align*}
\E\left[(\zeta \left( 1+\gep Y\ind_{\{\zeta\in I\}}\right)-a)_+\ \middle|\ \zeta\right]=(\zeta-a)_+.
\end{align*}}Thus \eqref{toprove} for these values of $a$ is an immediate consequence of the assumption $\zeta\preccurlyeq_{\mathrm{conv}}\zeta'$.
On the other hand for 
$a\in  [(1-\gep)(a_0-\gep),(1+\gep)(a_0+\gep)]$ we have, using $(x+y)_+\leq x_++y_+$,
\begin{equation}\begin{split}
  \bbE[(\zeta \left( 1+\gep Y\ind_{\{\zeta\in I\}}\right)-a)_+]&\le  \bbE[(\zeta -a)_+]+ \bbE[\zeta \gep Y_+\ind_{\{\zeta\in I\}}]\\ &\le  \bbE[(\zeta -a)_+]+ \gep(a_0+\gep).
\end{split}\end{equation}
Hence \eqref{toprove} hold for every $a$ if
\begin{equation}
 \min_{a \in  [(1-\gep)(a_0-\gep),(1+\gep)(a_0+\gep)]}  \left(\bbE[(\zeta'-a)_+-\bbE[(\zeta-a)_+]\right)\ge \gep(a_0+\gep).
\end{equation}
That this latter inequality is satisfied for $\gep$ sufficiently small follows from the fact that, by definition, $\bbE[(\zeta'-a_0)_+-\bbE[(\zeta-a_0)_+]>0$. \qed

\subsection{Proof of Theorem~\ref{trac}}

By combining Proposition \ref{monosimple} with Lemma \ref{practicalcoupling}, we see that it is sufficient for our purpose to show the results when 
\begin{align*}
\zeta'(k,x):= \zeta(k,x)(1+\gep {\color{red}Y(k,x)}\ind_{I}(\zeta(k,x))
\end{align*} with $\bbP(\zeta(1,0)\in I)>0$ and $Y(k,x)$ are symmetric Bernoulli variables which are  independent of $\zeta(k,x)$.
In this proof we let $\bbP$ denote the distribution of $\zeta$ and $\bbP_Y$ that of $Y$.

\medskip

We let $P^{\zeta}_n$ denote the polymer measure associated with the partition function $W_n(\zeta)$, and set 
\begin{equation}
\alpha_n(k,x):= P^{\zeta}_n(X_k=x)\ind_{\zeta(k,x)\in I}  \quad \text{ and }  \quad \|\alpha_n\|^2_2:= \sum_{k=1}^n \alpha_n(k,x)^2.
\end{equation}
The theorem is going to be deduced from the two following technical lemmas.
The first one quantifies the increase of the moments when replacing $\zeta$ by $\zeta'$ in terms of $\alpha_n$.
\begin{lemma}\label{B1}
{\color{red}Given $q>1$}, there exists $c_q>0$ such that
\begin{equation}
  \bbE_Y\left[  W_n(\zeta')^q \right]\ge  W_n(\zeta)^q e^{c_q \gep^2 \|\alpha_n\|^2_2}.
\end{equation}
\end{lemma}
The second result -- very similar in spirit (and proof) to Lemma \ref{overlaplemma} -- establishes that  $\|\alpha_n\|^2_2$ is likely to be large whenever $W_n(\zeta)$ is large.
\begin{lemma}\label{B2}
There exists $\delta>0$ such that 
\begin{equation}
 \varliminf_{n\to \infty} \bbE\left[  \|\alpha_n\|^2_2  \ | \ W_n(\zeta)\ge u \right]\ge \delta \log u.
\end{equation}
\end{lemma}

\begin{proof}[Proof of Theorem~\ref{trac}]
Take $q>1$. Using Lemma \ref{B1}, then Jensen's inequality and Lemma \ref{B2} we obtain that  for $n$ sufficiently large 
 \begin{equation}\label{primbond}
  \bbE\otimes\bbE_Y\left[  W_n(\zeta')^q   \ \middle|  \ W_n(\zeta)\ge u \right]\ge \bbE\left[  W_n(\zeta)^q e^{\gep^2 \|\alpha_n\|^2_2} \ \middle| \  W_n(\zeta)\ge u \right]\ge \frac{1}{2} u^{q+c_q \delta \gep^2}.
 \end{equation}
On the other hand Theorem~\ref{unitheor} implies that for $u\geq 1$, $v>0$ and $n\ge n_0(u)$ sufficiently large  we have
\begin{equation}
 \bbP\otimes \bbP_Y\left( W_n(\zeta')\ge v \ \middle| \ W_n(\zeta)>u    \right) \le \min (1 ,C u^{p^*(\zeta)} v^{-p^*(\zeta')}).
\end{equation}
Integrating over $v\in(0,\infty)$ after multiplying by  $v^{q-1}$, this yields that for $q\in (1,p^*(\zeta'))$ we have
\begin{equation}\label{deuzbond}
 \bbE\otimes \bbE_Y\left[ (W_n(\zeta'))_+^{q} \ | \ W_n(\zeta)>u    \right] \le q\int^{\infty}_0 \min(1, C u^{p^*(\zeta)} v^{-p^*(\zeta')})v^{q-1} \dd v \le C'_q u^{\frac{q p^*(\zeta)}{p^*(\zeta')}}.
\end{equation}
Combining this with \eqref{primbond} and taking $u\to \infty$ implies that $p^*(\zeta')<p^*(\zeta)$.
\end{proof}

\medskip

%

\subsection{Proof of Lemma \ref{B1}}

We use the H\"older's inequality. For any nonnegative function $g$,
\begin{equation}\label{holder_change}
 \bbE_Y\left[ W_n(\zeta')^q \right]\ge \bbE_Y\left[g(Y)  W_n(\zeta') \right]^q \bbE_Y\left[g(Y)^{\frac{q}{q-1}} \right]^{1-q}.
\end{equation}
The point is then to apply this inequality for a function $g$ that increases the expectation of  $W_n(\zeta')$.
For a fixed parater $\gamma\in (0,1)$, we set $$g(Y):=\prod^n_{k=1}\prod_{x\in\bbZ^d} \left(1+\gamma \alpha_n(k,x)Y(k,x)\right)$$
We let $\tilde \bbP_Y= g(Y)\dd \bbP_Y$. Under $\tilde \bbP_Y$ the variables $Y$ are independent, take value in $\{-1,1\}$  and
$\tilde\bbE_Y[Y(k,x)]=\gamma\alpha_n(k,x)\ind_{\{k\le n\}}$.
As a result we have (we use $1+x\ge e^{x/2}$ for $x\in [0,1)$ in the third line)
\begin{equation}\begin{split}\label{4steps}
  \bbE_Y\left[g(Y)  W_n(\zeta') \right]&= W_n(\zeta) \tilde \bbE_Y\left[ E^{\zeta}_n\left[ \prod^n_{k=1}(1+\gep Y(k,X_k) \ind_{I}(\zeta(k,X_k)))\right] \right]\\
  &=W_n(\zeta) E^{\zeta}_n\left[\prod^n_{k=1}\left( 1+\gamma \gep \alpha_n(k,X_k)\right)\right]\\
  &\ge W_n(\zeta) E^{\zeta}_n\left[ e^{\frac{\gamma \gep}{2}\sum^n_{k=1}\alpha_n(k,X_k)}\right]\ge  W_n(\zeta) e^{\frac{\gamma \gep}{2}\|\alpha_n\|^2_2  }
\end{split}\end{equation}

where the last inequality in \eqref{4steps} is simply Jensen.
On the other hand, {\color{red} using
\begin{align*}
\frac 12(1+u)^r+\frac 12(1-u)^r\leq \frac{e^{ur}+e^{-ur}}2=\cosh(ru)\leq e^{(ru)^2/2}
\end{align*}
for any $u,r>0$,} we have
\begin{equation}\label{other_term}
\bbE_Y\left[g(Y)^{\frac{q}{q-1}} \right]= \prod_{k=1}^n\prod_{x\in \bbZ^d}\left[ \frac{1}{2}(1-\gamma \alpha_n(k,x))^{\frac q {q-1}}+ \frac{1}{2}(1+\gamma \alpha_n(k,x))^{\frac q {q-1}} \right]
\le e^{C_q \gamma^2\|\alpha_n\|^2_2 }.
\end{equation}
Combining \eqref{holder_change}, \eqref{4steps} and \eqref{other_term} and optimizing over $\gamma$ we obtain
\begin{align*}
\bbE_Y\left[ W_n(\zeta')^q \right]\geq W_n(\zeta)^qe^{\frac{q^2\gep^2}{16C_q(q-1)}\|\alpha_n\|^2_2  }.
\end{align*}

\subsection{Proof of Lemma \ref{B2}}
Recall that $\hat\tau_v=\inf\{n\colon \max_x\hat W_n(x)\geq v\}$. We will show that there exist $M>0$ and $\delta>0$ (depending on $\beta$) such that for all {\color{red}$1< v\leq u$},
\begin{equation}\label{lepetilem}
 \liminf_{n\to \infty} \bbE\left[ \sum_{x\in \bbZ^d} \alpha_n(\hat\tau_v+1,x)^2 \ind_{\{\hat\tau_v< \min(n, {\color{red}\hat\tau}_{Mv})\}} \ind_{\{W^{\zeta}_n>u\}} \right] \ge \delta u^{-p^*}
\end{equation}
Summing the above over $v=M^j$ for $j=1,\dots, k$ with $k= \log u/\log M$ (note that the condition $\hat\tau_v< \min(n, {\color{red}\hat\tau}_{Mv})$ implies that no overcounting takes place) we obtain that
\begin{equation}
 \liminf_{n\to \infty} \bbE\left[ \|\alpha_{n}\|^2_2    \ind_{\{W^{\zeta}_n>u\}}   \right]   \ge  c (\log u) u^{-p^*} 
\end{equation}
and hence, using Theorem~\ref{unitheor},
\begin{equation}
  \liminf_{n\to \infty} \bbE\left[ \|\alpha_{n}\|^2_2    \  \middle| \ W^{\zeta}_n>u  \right]  \ge c'(\log u) .
\end{equation}

\begin{proof}[Proof of \eqref{lepetilem}]
We are going to prove that there exists $\eta>0$ such that
 \begin{equation}\label{aprouve}
 \liminf_{n\to \infty} \bbP\left( \hat \tau_{v}<n \  ;   \ \zeta(\hat\tau_v+1,Z_v+{\bf e}_1)\in I  \ ; \   \theta_{\hat\tau_v+1,Z_v+{\bf e}_1}  W^{\zeta}_{n-\hat\tau_v-1} > \frac{2du}{av} \right)\ge 2\eta u^{-p^*},
 \end{equation}
where $a=\inf I>0$ and $Z_v=\operatorname{argmax}_x\hat W_{\hat\tau_v}(x)$. Before providing its proof let us show how \eqref{aprouve} implies \eqref{lepetilem}. By Theorem~\ref{unitheor}, we can choose $M$ large enough that
 \begin{equation}
   \bbP\left[ W^{\zeta}_n\ge Mu \right]\le \eta u^{-p^*}.
\end{equation}
Thus the following event has probability at least $\eta u^{-\p}$ {\color{red}after taking an $\liminf_{n\to\infty}$}:
$$\left\{ W^{\zeta}_n< Mu \  ; \  {\color{red}\hat\tau_v}<n \  ;   \ \zeta(\hat\tau_v+1,Z_v+{\bf e}_1)\in I \ ;\ \theta_{\hat\tau_v+1,Z_v+{\bf e}_1}  W^{\zeta}_{n-\hat\tau_v-1} > \frac{2d u}{av}\right\}   $$
Moreover, on the above event we have
\begin{equation}\label{tropp}
\hat \tau_{v}<\hat \tau_{Mv}, \quad  W^{\zeta}_n>u \quad \text{ and } \quad  P^{\zeta}_n(X_{\hat\tau_v+1}=Z_v+{\bf e}_1)\ge \frac{1}{M}.
\end{equation}
To check the two first items we note that
\begin{equation}\label{jwkqlc}
Mu> W^{\zeta}_n\ge \hat W^{\zeta}_{\hat\tau_v}(Z_v) \frac{1}{2d} \zeta(\hat\tau_v+1,Z_v+{\bf e}_1) \theta_{\hat\tau_v+1,Z_v+{\bf e}_1}  W^{\zeta}_{n-\hat\tau_v-1}>  \hat W^{\zeta}_{\hat\tau_v}(Z_v)  \frac{u}{v} \ge u.
\end{equation}
This yields the second item in \eqref{tropp} and also implies that
$\hat W^{\zeta}_{\hat\tau_v}(Z_v)< Mv$ which is the first item (recall that $Z_v$ is defined as the maximizer of $\hat W_{\hat\tau_v}(\cdot)$).
Finally we also deduce from \eqref{jwkqlc} that
\begin{equation}
 P^{\zeta}_n(X_{\hat\tau_v+1}=Z_v+{\bf e}_1)\ge  \frac{\hat W^{\zeta}_{\hat\tau_v}(Z_v) \frac{1}{2d} \zeta(\hat\tau_v+1,Z_v+{\bf e}_1) \theta_{\hat\tau_v+1,Z_v+{\bf e}_1}  W^{\zeta}_{n-\hat\tau_v-1}}{W^{\zeta}_n}
 \ge \frac{1}{M}.
\end{equation}
Let us now prove \eqref{aprouve}.
Using  first Fatou and then the strong Markov property (at $\hat\tau_v+1$ and $\hat\tau_v$) we have
\begin{equation}\begin{split}
 &\liminf_{n\to \infty} \bbP\left( \hat \tau_{v}<n \  ;   \ \zeta(\hat\tau_v+1,Z_v+{\bf e}_1)\in I\ ; \ \theta_{\hat\tau_v+1,Z_v+{\bf e}_1}  W^{\zeta}_{n-\hat\tau_v-1} > \frac{2du}{av} \right)\\
 &\ge  \bbP\left( \hat \tau_{v}<\infty \  ;   \ \zeta(\hat\tau_v+1,Z_v+{\bf e}_1)\in I\ ; \ \theta_{\hat\tau_v+1,Z_v+{\bf e}_1}  W^{\zeta}_\infty > \frac{2du}{av} \right)\\
 &=\bbP\left( \hat \tau_{v}<\infty\right) \bbP\left( \zeta(1,0)\in I \right) \bbP\left( W^{\zeta}_\infty > \frac{2du}{av}\right)\\
 &\ge c  \bbP\left( \zeta(1,0)\in I \right)   \left(\frac{2du}{a}\right)^{-p^*}
\end{split}\end{equation}
where in the last line we used using Theorem~\ref{unitheor}
to estimate $\bbP\left( \hat \tau_{v}<\infty\right)$ and
$\bbP\left( W^{\zeta}_\infty > \frac{2du}{av}\right)$.
This yields \eqref{aprouve}
\end{proof}

\section{Proof of Lemma \ref{finite}}\label{app_finite}
To simplify the notation, we also assume that $\sqrt n$ is an integer. For sets $A_1,...,A_m\subseteq\bbZ^d$, let
\begin{align*}
	W^\beta_{mn}(A_1,\dots,A_m)&:=E\left[e^{\beta \sum_{i=1}^{mn}\omega_{i,X_i}-nm\lambda(\beta)}\1_{X_{in}\in A_i \forall i=1,\dots,m}\right],\\
\mu_{mn}^{(A_1,\dots,A_m)}(x)&:=\frac{W_{mn}^\beta(A_1,\dots,A_m\cap\{x\})}{W_{mn}^\beta(A_1,\dots,A_m)},
\end{align*}
denote the partition function restricted to a skeleton $A_1,\dots,A_m$ and the corresponding endpoint distribution. Let $B_{n,z}=2\sqrt{n} z+( -\sqrt n,\sqrt n]^d$ and note that we have the decomposition
\begin{align*}
	W_{nm}^\beta=\sum_{y_1,\dots,y_m} W_{mn}^\beta\left(B_{n,y_1},\dots,B_{n,y_m}\right)
\end{align*}
and by subadditivity we can bound
\begin{align}\label{lasom}
	\E\left[(W_{mn}^\beta)^{1/2}\right]\leq \sum_{y_1,\dots,y_m}\bbE\left[W_{mn}^\beta\left(B_{n,y_1},\dots,B_{n,y_m}\right)^{1/2}\right]
\end{align}
We can prove via a direct  induction that
\begin{equation}\label{immrecc}
 \bbE\left[W_{mn}^\beta\left(B_{n,y_1},\dots,B_{n,y_m}\right)^{1/2}\right]\le \prod_{i=1}^m \max_{\mu \in \cM_1(B_{0,n})} \bbE\left[ W^{\beta,\mu}_n(B_{n,y_i-y_{i-1}})^{1/2} \right].
\end{equation}
where $\cM_1(B_{0,n})$ are the set of probability on $\bbZ^d$ that give full support to $B_{0,n}$.
Indeed
\begin{align}
 & \bbE\left[W_{mn}^\beta\left(B_{n,y_1},\dots,B_{n,y_m}\right)^{1/2} \ \middle| \ \cF_{n(m-1)} \right]\\
  &= W_{(m-1)n}^\beta\left(B_{n,y_1},\dots,B_{n,y_{m-1}}\right)^{1/2} \bbE\left[  E_{\nu}\left[ e^{\sum_{k=1}^n \beta \go_{k+(m-1)n} -n\gl(\beta)}\ind_{X_n\in B_{n,y_m}}     \right]^{1/2}  \ \middle| \ \cF_{n(m-1)} \right]\\
  &\leq W_{(m-1)n}^\beta\left(B_{n,y_1},\dots,B_{n,y_{m-1}}\right)^{1/2}\max_{\mu \in \cM_1(B_{0,n})} \bbE\left[ W^{\beta,\mu}_n(B_{n,y_m-y_{m-1}})^{1/2} \right],
\end{align}
where $\nu= \mu_{(m-1)n}^{(B_{n,y_1},\dots,B_{n,y_{m-1}})}$ is a
$\cF_{n(m-1)}$-measurable probability measure. 
Now from \eqref{lasom} and \eqref{immrecc} it follows that
\begin{equation}
 	\E[(W_{mn}^\beta)^{1/2}]\le  \left(\sum_{z\in \bbZ^d} \max_{\mu \in \cM_1(B_{0,n})} \bbE\left[ W^{\beta,\mu}_n(B_{n,z})^{1/2} \right]\right)^m.
\end{equation}
and it is sufficient to show that
\begin{equation}
  \sum_{z\in \bbZ^d} \max_{\mu \in \cM_1(B_{0,n})} \bbE\left[ W^{\beta,\mu}_n(B_{n,z})^{1/2} \right] \le e^{-1/2}.
\end{equation}
Given a large $R$ we use the following bound
\begin{equation}
 \bbE\left[ W^{\beta,\mu}_n(B_{n,z})^{1/2} \right] \le \begin{cases}\bbE\left[ (W^{\beta,\mu}_n)^{1/2} \right]  \quad &\text{ if } |z|_{\infty}\le R,\\
P_{\mu}(X_n \in B_{n,z})^{1/2}  \quad &\text{ if }   |z|_{\infty}> R
                                                     \end{cases}
\end{equation}
and we obtain that

\begin{multline}
 \sum_{z\in \bbZ^d} \max_{\mu \in \cM_1(B_{0,n})} \bbE\left[ W^{\beta,\mu}_n(B_{n,z})^{1/2} \right]\\
 \le (2R+1)^d  \max_{\mu \in \cM_1(B_{0,n})}  \bbE\left[ (W^{\beta,\mu}_n)^{1/2} \right]  + \sum_{|z|>R} P\left( |X_n|\ge (2|z|-1)\sqrt{n} \right)^{1/2}.
\end{multline}
The second term can be made smaller than $\frac 12e^{-1/2}$ by taking $R$ large.
As for the first one
\begin{align*}
 \bbE\left[\left(W_n^{\beta,\mu}\right)^{1/2}\right]
    &=\bbE\left[\left(W_n^{\beta,\mu}\right)^{1/2}\1_{A_n}\right]+\bbE\left[\left(W_n^{\beta,\mu}\right)^{1/2}\1_{A_n^c}\right]\\
   &\leq \P(A_n)^{1/2}+\bbE\left[W_n^{\beta,\mu}\1_{A_n^c}\right]^{1/2},
\end{align*}
where the second inequality uses H\"older and Jensen. The claim then follows by taking a applying \eqref{target} with $\eta<\frac{e^{-1/2}}{2(2R+1)^d}$.

{\color{red}\subsection*{Statement on AI usage}AI was used in the final stages of the writing for proofreading.}

{\color{red}\subsection*{Acknowledgements} We are grateful to Naotaka Kajino for helpful comments about the proof of Theorem~\ref{basic}(i). S.J. was supported by JSPS Grant-in-Aid for Scientific Research 23K12984 and 25K00911. {H.L. was supported by a productivity grant from CNPq, a CNE grant from FAPERj and by funding from the European Union’s Horizon Europe
research and innovation programme under the Marie Skłodowska-Curie grant agreement No 101197621.
}}

\bibliographystyle{plain}
\bibliography{ref.bib}

\begin{thebibliography}{10}

\bibitem{AKQ14}
Tom Alberts, Konstantin Khanin, and Jeremy Quastel.
\newblock The intermediate disorder regime for directed polymers in dimension {$1+1$}.
\newblock {\em Ann. Probab.}, 42(3):1212--1256, 2014.

\bibitem{AY15}
Kenneth~S. Alexander and G\"okhan Y\i ld\i~r\i m.
\newblock Directed polymers in a random environment with a defect line.
\newblock {\em Electron. J. Probab.}, 20:no. 6, 20, 2015.

\bibitem{BCT25}
Quentin Berger, Francesco Caravenna, and Nicola Turchi.
\newblock Strong disorder for stochastic heat flow and 2d directed polymers.
\newblock {\em arXiv preprint arXiv:2508.02478}, 2025.

\bibitem{BN26}
Quentin Berger and Shuta Nakajima.
\newblock Sharp behavior of the free energy for the two-dimensional directed polymer model, 2026.
\newblock arXiv:2605.30707.

\bibitem{BT10}
Quentin Berger and Fabio~L. Toninelli.
\newblock On the critical point of the random walk pinning model in dimension d=3.
\newblock {\em Electronic J. Probab.}, 15:654--683, 2010.

\bibitem{Bir04}
Matthias Birkner.
\newblock A condition for weak disorder for directed polymers in random environment.
\newblock {\em Electron. Comm. Probab.}, 9:22--25, 2004.

\bibitem{BS10}
Matthias Birkner and Rongfeng Sun.
\newblock Annealed vs quenched critical points for a random walk pinning model.
\newblock {\em Ann. Inst. Henri Poincar{\'e}, Probab. Stat.}, 46(2):414--441, 2010.

\bibitem{BS11}
Matthias Birkner and Rongfeng Sun.
\newblock Disorder relevance for the random walk pinning model in dimension 3.
\newblock {\em Ann. Inst. Henri Poincar{\'e}, Probab. Stat.}, 47(1):259--293, 2011.

\bibitem{B89}
Erwin Bolthausen.
\newblock A note on the diffusion of directed polymers in a random environment.
\newblock {\em Comm. Math. Phys.}, 123(4):529--534, 1989.

\bibitem{CSZ17}
Francesco Caravenna, Rongfeng Sun, and Nikos Zygouras.
\newblock Universality in marginally relevant disordered systems.
\newblock {\em Ann. Appl. Probab.}, 27(5):3050--3112, 2017.

\bibitem{CSZ23}
Francesco Caravenna, Rongfeng Sun, and Nikos Zygouras.
\newblock The critical 2d stochastic heat flow.
\newblock {\em Invent. Math.}, 233(1):325--460, 2023.

\bibitem{CH02}
Philippe Carmona and Yueyun Hu.
\newblock On the partition function of a directed polymer in a {G}aussian random environment.
\newblock {\em Probab. Theory Related Fields}, 124(3):431--457, 2002.

\bibitem{Com17}
Francis Comets.
\newblock {\em Directed Polymers in Random Environments}, volume 2175 of {\em Ecole d'Et{\'e} de probabilit{\'e}s de {S}aint-{F}lour}.
\newblock Springer International Publishing, 2017.

\bibitem{CSY03}
Francis Comets, Tokuzo Shiga, and Nobuo Yoshida.
\newblock Directed polymers in a random environment: path localization and strong disorder.
\newblock {\em Bernoulli}, 9(4):705--723, 2003.

\bibitem{CV06}
Francis Comets and Vincent Vargas.
\newblock Majorizing multiplicative cascades for directed polymers in random media.
\newblock {\em ALEA Lat. Am. J. Probab. Math. Stat.}, 2:267--277, 2006.

\bibitem{CY06}
Francis Comets and Nobuo Yoshida.
\newblock Directed polymers in random environment are diffusive at weak disorder.
\newblock {\em Ann. Probab.}, 34(5):1746--1770, 2006.

\bibitem{Coyle1998}
Lester~N. Coyle.
\newblock Infinite moments of the partition function for random walks in a random potential.
\newblock {\em Journal of Mathematical Physics}, 39(4):2019^^e2^^80^^932034, April 1998.

\bibitem{DLP99}
V{\'i}ctor De~la Pe{\~n}a and Evarist Gin{\'e}.
\newblock {\em Decoupling: From Dependence to Independence}.
\newblock Probability and Its Applications. Springer-Verlag, New York, 1999.

\bibitem{GiacBook}
Giambattista Giacomin.
\newblock {\em Random polymer models}.
\newblock Imperial College Press, London, 2007.

\bibitem{Hirsch2011}
Francis Hirsch, Christophe Profeta, Bernard Roynette, and Marc Yor.
\newblock {\em Peacocks and Associated Martingales, with Explicit Constructions}.
\newblock Springer Milan, 2011.

\bibitem{J20}
Stefan Junk.
\newblock New characterization of the weak disorder phase of directed polymers in bounded random environments.
\newblock {\em Comm. Math. Phys.}, 389(2):1087--1097, 2022.

\bibitem{J22}
Stefan Junk.
\newblock Fluctuations of partition functions of directed polymers in weak disorder beyond the {L}2-phase.
\newblock {\em Ann. Probab.}, 53(2):--, 2025.

\bibitem{J_JEMS}
Stefan Junk.
\newblock Local limit theorem for directed polymers beyond the $l^{2}$-phase.
\newblock {\em Journal of the European Mathematical Society}, May 2025.

\bibitem{JL_ASENS}
Stefan {Junk} and Hubert {Lacoin}.
\newblock {Strong disorder and very strong disorder are equivalent for directed polymers}.
\newblock {\em arXiv e-prints}, page arXiv:2402.02562, February 2024.
\newblock to appear in \emph{Ann. Sci. Ec. Norm. Super.}

\bibitem{JL_CIMP}
Stefan Junk and Hubert Lacoin.
\newblock The tail distribution of the partition function for directed polymers in the weak disorder phase.
\newblock {\em Comm. Math. Phys.}, 406(3):Paper No. 48, 31, 2025.

\bibitem{JL_ORB}
Stefan Junk and Hubert Lacoin.
\newblock Coincidence of critical points for directed polymers for general environments and random walks.
\newblock {\em Orbita Mathematicae}, 3(1):89--125, April 2026.

\bibitem{JL_26}
Stefan Junk and Hubert Lacoin.
\newblock Local limit theorem for directed polymers in a random environment in the full weak disorder regime.
\newblock 2026.
\newblock arXiv:2611.02998.

\bibitem{L10}
Hubert Lacoin.
\newblock New bounds for the free energy of directed polymers in dimension {$1+1$} and {$1+2$}.
\newblock {\em Comm. Math. Phys.}, 294(2):471--503, 2010.

\bibitem{L25}
Hubert Lacoin.
\newblock A short proof of diffusivity for the directed polymers in the weak disorder phase.
\newblock {\em Electron. Commun. Probab.}, 30:--, 2025.

\bibitem{L25b}
Hubert {Lacoin}.
\newblock {The localization transition for the directed polymer in a random environment is smooth}.
\newblock {\em arXiv e-prints}, page arXiv:2505.13382, May 2025.

\bibitem{LW09}
Quansheng Liu and Fr\'ed\'erique Watbled.
\newblock Exponential inequalities for martingales and asymptotic properties of the free energy of directed polymers in a random environment.
\newblock {\em Stochastic Process. Appl.}, 119(10):3101--3132, 2009.

\bibitem{N19}
Makoto Nakashima.
\newblock Free energy of directed polymers in random environment in {$1+1$}-dimension at high temperature.
\newblock {\em Electron. J. Probab.}, 24:Paper No. 50, 43, 2019.

\bibitem{SS07}
Moshe Shaked and J~George Shanthikumar.
\newblock {\em Stochastic orders}.
\newblock Springer Science \& Business Media, 2007.

\bibitem{S95}
Yakov~G. Sinai.
\newblock A remark concerning random walks with random potentials.
\newblock {\em Fund. Math.}, 147(2):173--180, 1995.

\end{thebibliography}

\end{document}